\newif\iffigs\figstrue
\documentclass[10pt,a4paper]{article}
\usepackage{latexsym,amssymb,lscape,graphics,setspace}
\usepackage{amsmath}
\usepackage{graphicx}        
\usepackage{longtable}
\usepackage{multirow}
\usepackage{booktabs}
\usepackage{multirow}
\usepackage{color}
\usepackage{slashed,epsfig}
\usepackage{amsfonts}
\usepackage{cite}
\usepackage{verbatim}
\usepackage{colortbl}
\usepackage[table]{xcolor}
\usepackage{hyperref}       
\usepackage{array}
\usepackage{fancyhdr}
\usepackage{tikz}
\usepackage{multicol}
\usepackage{lscape}
\usepackage{colordvi}
\graphicspath{{images/}}

\newcommand{\mathsym}[1]{{}}

\newtheorem{definizione}{Definition}[section]

\newcommand{\bd}{\begin{definizione}}
\newcommand{\ed}{\end{definizione}}

\def\IC{\relax\,\hbox{$\inbar\kern-.3em{\rm C}$}}
\def\IG{\relax\,\hbox{$\inbar\kern-.3em{\rm G}$}}
\def\IB{\relax{\rm I\kern-.18em B}}
\def\ID{\relax{\rm I\kern-.18em D}}
\def\IL{\relax{\rm I\kern-.18em L}}
\def\IF{\relax{\rm I\kern-.18em F}}
\def\IH{\relax{\rm I\kern-.18em H}}
\def\II{\relax{\rm I\kern-.17em I}}
\def\IN{\relax{\rm I\kern-.18em N}}
\def\IP{\relax{\rm I\kern-.18em P}}
\def\IQ{\relax\,\hbox{$\inbar\kern-.3em{\rm Q}$}}
\def\bfzero{\relax\,\hbox{$\inbar\kern-.3em{\rm 0}$}}
\def\IK{\relax{\rm I\kern-.18em K}}
\def\IG{\relax\,\hbox{$\inbar\kern-.3em{\rm G}$}}
 \font\cmss=cmss10 \font\cmsss=cmss10 at 7pt
\def\IR{\relax{\rm I\kern-.18em R}}
\def\ZZ{\relax\ifmmode\mathchoice
{\hbox{\cmss Z\kern-.4em Z}}{\hbox{\cmss Z\kern-.4em Z}}
{\lower.9pt\hbox{\cmsss Z\kern-.4em Z}} {\lower1.2pt\hbox{\cmsss
Z\kern-.4em Z}}\else{\cmss Z\kern-.4em Z}\fi}
\def\bfone{\relax{\rm 1\kern-.35em 1}}

\def\inbar{\vrule height1.5ex width.4pt depth0pt}
\def\bfzero{\relax{\rm I\kern-.18em 0}}
\def\bfone{\relax{\rm 1\kern-.35em 1}}

\DeclareFontFamily{U}{rsf}{} \DeclareFontShape{U}{rsf}{m}{n}{
  <5> <6> rsfs5 <7> <8> <9> rsfs7 <10-> rsfs10}{}
\DeclareMathAlphabet\Scr{U}{rsf}{m}{n}

\newcommand{\Sp}{\mathop{\rm {}Sp}}

\newcommand{\ft}[2]{{\textstyle\frac{#1}{#2}}}
\def\tilde{\widetilde}

\def\1bar{1\hskip -.275cm -}
\def\2bar{2\hskip -.275cm -}
\def\3bar{3\hskip -.275cm -}

\newsavebox{\uuunit}
\sbox{\uuunit}
{\setlength{\unitlength}{0.825em}
\begin{picture}(0.6,0.7)
\thinlines
\put(0,0){\line(1,0){0.5}}
\put(0.15,0){\line(0,1){0.7}}
\put(0.35,0){\line(0,1){0.8}}
\multiput(0.3,0.8)(-0.04,-0.02){10}{\rule{0.5pt}{0.5pt}}
\end {picture}}

\makeatletter \@addtoreset{equation}{section} \makeatother

\def\bfone{\relax{\rm 1\kern-.35em 1}}

\def\bfone{\relax{\rm 1\kern-.35em 1}}
\font\cmss=cmss10 \font\cmsss=cmss10 at 7pt

\newcommand{\so}{\mathfrak{so}}

\newcommand{\sym}{\mathfrak{sp}}
\newcommand{\slal}{\mathfrak{sl}}

\begin{document}
\begin{titlepage}
\begin{center}
\vskip 0.2cm
{{\large {\sc The Theory of Tits-Satake Convolutional \\ Cartan-Hadamard Neural Networks}\\
}
 \vskip 1cm {\sc Pietro Fr\'e\,$^{a,b}$} \vskip 0.5cm
\smallskip
{\sl \small \frenchspacing ${}^a\,$ {\tt Emeritus Professor of}  Dipartimento di Fisica, 
Universit\`a di Torino, Via P. Giuria 1, I-10125 Torino, Italy \\[2pt]
${}^{b}\,${\tt Senior Consultant of } Additati\&Partners Consulting s.r.l, 
Via Filippo Pacini 36, I-51100 Pistoia, Italy \\[2pt]
E-mail:  {\tt pietro.fre@unito.it } }}
\begin{abstract}
In this paper resuming ideas originally sketched in a one year old paper in collaboration with co-authors, I introduce a new C-TS CaHNN paradigm for convolutional neural networks. The key points of the paradigm are three: a) the layers of the networks are Calabi Vesentini non-compact symmetric spaces
$\mathrm{SO(2,3+2J)/SO(2)\times SO(3+2J)}$ regarded as the total spaces of a tower of vector bundles over a common base manifold that is the sub Tits Satake submanifold $\mathcal{M}_{\mathrm{subTS}} =\mathrm{SO(2,2)/SO(2\times SO(2)}$, b) there exists a unique canonical map of a square lattice with all its crystallographic symmetries into $\mathcal{M}_{\mathrm{subTS}}$, c) the latter property allows to define the convolution operation on the subTS fibers that are uniquely identified in terms of a normal subgroup of the CV solvable Lie group. The next layers of the network after the first have representations of spin J of the Paint Group and the tensor product decomposition of J representations is the principal token in designing network architectures. All the needed algebraic structures involved in the explicit realization of such network architectures are already developed in a dedicated Mathematica Package mentioned and illustrated in the paper yet not available for distribution. 
\end{abstract}
\vfill
\end{center}
\noindent \parbox{175mm}{\hrulefill}
\par
${}^\dagger$ P.G. Fr\'e acknowledges support by the Company \textit{Additati\&Partners 
Consulting s.r.l} during the development of 
the present research.\\
\\[5pt]
\end{titlepage}
{\small \tableofcontents} \noindent {}
\newpage
\section{Introduction}
The present paper is a new episode in the development of a general research plan, started about three  years ago (fall of 2023) and first publicly announced in March 2025 by means of the foundational paper \cite{pgtstheory},  previous most relevant episodes published in the recent months being  the following ones: \cite{geotermico,secondtemperature,terzatemperatura,homononsymmetric}. The aim of such a research programme is the geometrical refoundation of Artificial Intelligence on the basis of Cartan-Hadamard Neural Networks (\textbf{CaHNNs}), mathematically precisely defined in \cite{preciso} (2026), that follows previous attempts at such a definition presented in \cite{TSnaviga} and leveraging on the foundational paper \cite{pgtstheory}, (June-July 2025). 
In particular in \cite{TSnaviga} the long time goal of the Project, namely  the complete suppression of \textit{point-wise activation functions}, spotted as the main source of all inconveniences, and the strict logical argument that uniquely leads to the \textit{Cartan-Hadamard Solvable Lie Group paradigm} were not yet systematically formulated and exposed as it is done istead in \cite{preciso}, although they were somehow advanced as a proposal. Indeed, as advocated in \cite{preciso},
the  use of \textit{point-wise activation functions},  together with the allied inappropriate use of \textit{flat Euclidian manifolds} as models of the layers, constitute the root of all inconveniences of Conventional Neural Networks such as \textit{the lack of interpretability} of the learned parameters, \textit{the resilience to covariance} and \textit{the absence of clear cut guiding principles} for architecture design.
\par
In \cite{preciso} the duely updated and mathematically perfectioned general scheme,  originally put forward in \cite{TSnaviga}, is introduced where  the distinctive and defining property of \textbf{CaHNNs} is the following: \textit{the necessary non linearity device that replaces the activation functions in the maps between layers is provided by the exponential map from a solvable Lie algebra to its corresponding solvable Lie group}. This obviously requires that each $i$-th layer of the net should be at the same time a  Riemanniann space $(\mathcal{M}_i,g_i)$ endowed with its own metric $g_i$, in order to have geodesics whose lengths provide possible distances between $\mathcal{M}_i$ points,  and a Lie group $\mathcal{S}_i$, necessarily defining its own Lie algebra $\boldsymbol{\mathfrak{s}}_i$. A priori this seems a tight and improbable constraint with very few solutions, yet the combination of four relevant facts that were recalled in the introductory section of \cite{homononsymmetric} opens a road leading to a rich and well organized landscape of 
infinite solutions. We refer the reader to \cite{homononsymmetric} and most prominently to \cite{preciso}, for such recollection of arguments.
\par
On the basis of the latter, the conclusion was reached that the most appropriate mathematical modelling of Neural Network layers is provided by non-compact symmetric spaces $\mathrm{U/H}$  and, in particular, that a convenient, yet not exclusive, architecture setup is provided by layers all belonging to the same Tits Satake Universality class. This led to the conception of $r=1,2,..$ CaHNNs, resulting from labeling the Network with the number of non compact Cartan generators that, in a Tits Satake Universality class, is common to all members of the class.  A first attempt at the explicit construction of an $r=1$ CaNN was presented in \cite{naviga}. It was not yet a \textbf{true CaHNN}, since the suppression of point-wise activation functions was not spelled out as the main motivation, that was instead substituted with a generic appeal to Hyperbolic Learning, as a tool to encode exponentially growing tree structures, appeal mediated from the previous work of \cite{francesi1,francesi2} that in no way displays a CaHNN vision.  Furthermore   the construction of \cite{naviga} did not attempt at any use of the geometric features of Cartan Hadamard Neural Networks on Tits Satake towers: for instance the Paint Group properties of the data representation on the layers,  or the encoding of other geometrical indicators. The latter, instead, as advocated  in  previous publications relative to this project, are the main bonus on the road to interpretability of learned parameters. Such  issues were postponed to $r>1$ CaHNNs whose explicit construction had to be done, but it was not done and only now it is on its way through the work of a different set of authors \cite{r2paperone} with respect to those of\cite{TSnaviga,naviga}. 
\par
In the perspective of summer 2025, after the completion of paper \cite{tassellandum} that significantly enlarged the mathematical setup laid down in \cite{pgtstheory}, $r=2$ CaHNNs simply appeared as the next case after $r=1$, yet the conspicuous developments on Geometric Thermodynamics\cite{gianno1,gianno2,lychaginlecture,ludaed,ludaed2,Lychagin_2020,Kushner_2020},
\cite{Ruppeiner_2010,Ruppeiner_2012,Ruppeiner_2012b,Ruppeiner_2013,ruppoRdiag,Ruppeiner_2020}
and Gibbs distributions {\`a} la Souriau \cite{souriaub1,souriaub2,barbarpapad4,
marlentropia,caldobarbaresco,barbaresco2,barbaresco3,marlegibbs,barbarpapad1,barbarpapad2,barbarpapad3,nebbo}
that were obtained in \cite{geotermico,secondtemperature,terzatemperatura} changed that perspective completely:  $r=2$ CaHNNs, rather than a next case, seem now a fixed terminal point. Indeed if we want to combine the vision of \textit{supervised Neural Networks} with the vision of \textit{unsupervised ones with reinforcement}, which requires natural Gibbs-like probability distributions defined over the layers and compatible with their geometric structure, then the latter had better to be K\"ahler manifolds, as discussed at length in \cite{geotermico,secondtemperature,terzatemperatura}.  If moreover we stick to the convenient architectural setup where the layers belong all to the same Tits Satake tower, then the only  infinite Tits Satake  Universality class of K\"ahler symmetric spaces is the Calabi-Vesentini one, namely:
\begin{equation}\label{Cvmanigoldi}
  \mathcal{M}_{CV}^{[2,p]}\,  \equiv \, \frac{\mathrm{SO(2,2+p)}}{\mathrm{SO(2)\times SO(2+p)}} 
\end{equation}
\par
From the point of view of metric equivalence, the Supergravity heritage that is crucial for the CaHNNs \cite{preciso,pgtstheory}, the CV manifolds (\ref{Cvmanigoldi}) are the following solvable Lie groups 
\begin{equation}\label{solsub}
  \mathcal{S}_{[2,2+p]} \, \subset \, \mathrm{SO(2,2+p)}
\end{equation}
whose dimension is equal to that of the symmetric space $\mathcal{M}^{[2,p]}_{CV}$ and whose solvable Lie algebra $Solv_{[2,2+p]}$,  is best described by
the corresponding Maurer Cartan equations. Indeed by introducing  a Paint index  running in the fundamental vector representation of the Paint Group:
\begin{equation}\label{gruppopittura}
  \mathrm{G_{Paint}} \, = \, \mathrm{SO(p)}
\end{equation}
 the MC equations have a simple, general, Paint-invariant form, holding true for the entire TS universality class,  that is the following one:
\begin{equation}\label{maurocartus}
Solv_{[2,2+p]} \Leftrightarrow\left\{\begin{array}{lcl}
 \mathrm{d}e^1 & = & 0 \\
 \mathrm{d}e^2 & = & 0 \\
 \mathrm{d}e^3+\frac{1}{2} (2 e^{1}\wedge e^{3}-2 e^{2}\wedge e^{3}) & = & 0 \\
 \mathrm{d}e^4+\frac{1}{2} \left(2 e^{1}\wedge e^{4}+2 e^{2}\wedge e^{4}\right)&=& 
 \frac{1}{\sqrt{2}}\sum^{p}_{i=1} \, e^{5,i}\wedge e^{6,i} \\
 \mathrm{d}e^{5,i}+\frac{1}{2} \left(2 e^{1}\wedge e^{5,i}+\sqrt{2} e^{3}\wedge e^{6,i}\right) & = & 0 \\
 \mathrm{d}e^{6,i}+e^{2}\wedge e^{6,i} & = & 0 \\
\end{array}\right.
\end{equation}
\subsection{The topic of this paper: $r=2$ convolutional CaHNNs}
\label{tipodato}
Reconnecting to the previous paper \cite{tassellandum} I report almost verbatim a discussion appearing in that paper that clarifies what is the mathematical abstract
characterization of a \textit{convolutional neural network} distinguishing it from
a \textit{simple one}. Such a distinction applies both to conventional neural networks and to CaHNNs. 
\par
\textbf{Tits Satake Convolutional Cartan Hadamard Neural Networks} address the type of problem like that of classifying pictures, which is essentially defined by the following abstract features: 
\begin{enumerate}
\item Each datum of both the training set and, later, of the unknown set to be classified by the trained network,  is in the form of 
    a pair $(q,\mathbf{v})$ where $q\in \mathcal{M}$ is a point in a manifold $\mathcal{M}$ while $\mathbf{v} \in \mathrm{F}$ is some vector in a vector space or a point in another manifold. This is a very important point to be clarified \textit{vis-\`a-vis} to the machine learning community. When we work in the continuum there is no confusion about the dimensionality of data. Each individual datum is an array of numbers that are supposed to provide the coordinates of a point in  a differentiable manifold. When  each datum is a pair of two arrays of numbers like above $(q,\mathbf{v})$, no mixing is allowed between what comes as first and what comes as second array, since the whole thing is supposed to be a point in the \textbf{description of a function} or of \textbf{a fiber-bundle section}. There are two clear and undisputable dimensions. The dimension of the first array $q$ which is the number of arguments of the function and the dimension of the second array $\mathbf{v}$, which is the number of components of the function $f$  (the \textit{features} in ML parlance). The first array $q$ constitutes the argument $x$ of the function $f$, the second array of numbers provides instead the value of $f$ at  $x$.  The \textbf{existence of a function} correlating the data is the main presupposition of \textbf{supervised learning}! The function is the \textbf{hidden law} that we aim at discovering through the learning procedure, which must be no more than a sophisticated interpolation setup for the unknown function $f$. If one gives up the aim of discovering a hidden law in the form of a functional relation between the first and the second array of numbers composing each datum, then a finite number of data can be mapped to differentiable manifolds in a free way where the dimensionalities of the latter become optional. In such cases either there are no hidden functional laws to be discovered and the mapping of data to hyperbolic manifolds is a mere  representation token, or the hidden laws are consciously ignored and one constructs algorithms that deliberately renounce at enlightening them. The dimensionality of the manifolds to which data are mapped looses any intrinsic meaning for the very good reason that data themselves either do not have any clear cut dimensionality in their structure, or are deprived of it by decree of the algorithm builder. 
  \item The \textit{allowed} $q$.s are not randomly chosen, rather they belong to an orderly set, typically a \textbf{grid} or a \textbf{lattice} in the manifold 
      $\mathcal{M}$, while the vectors $\mathbf{v}$ can assume quite different values at the same $q$ in different data. 
  \item There is the supposition that in each datum some kind of hidden law approximately guides the distribution of $\mathbf{v}$ values at 
      various $q$.s.  Every datum has its own law, yet the various laws fall into similarity classes, that is the main goal of the geometric 
      neural network to define and study at the end of the training.
\end{enumerate}    
This typology recalls the \textbf{conception of a fiber bundle}. The manifold $\mathcal{M}$  
is the base manifold and the second entry $\mathbf{v}$ fixes a point in the fiber $\mathrm{F}$, whether 
it is a vector space or another kind of manifold. Hence, \textbf{each datum is typically the discretization of a 
section $\mathfrak{s}$ of the bundle}. The \textit{hidden law} behind each datum is such a section, and \textit{learning} should mean determining, 
at least approximately, \textit{the shape of such a section}. Any geometrical characterization of the section is of interest. 
In fact the distribution of data into classes might find an intrinsic interpretation if some geometrical attribute of the sections of one class differs in a significant way from the attributes of sections in the other classes.
\par
The strategies to investigate such class differences are to be studied, yet what is certain is that an intrinsic characterization of bundle 
sections via harmonic expansion is certainly a favorable instrument in such a direction. Similarly, in a \textbf{Covariant Convolutional Neural 
Network} putting into normal form the convolutional maps from one layer to the next one is synergic with the intrinsic characterization of the 
bundle sections after their redistribution into classes is achieved. 
\par
As I will explain in subsection \ref{CaHNNexplain}, after a historical recollection of previous approaches to a geometrical decoding of CNN in terms of fiber bundles, that are reviewed in subsection \ref{riformula}, the investigation of any type of symmetry one would like to consider is systematically allowed in the setup provided by the CaHNNs paradigm based on Group Theory.
\subsection{Fiber-bundles and the characterization of convolutions in previous work on the geometrical reformulation of CNNs}
\label{riformula}
In the last 10 years, since the  2015 paper \cite{bronsteinwishfirst} that first introduced the idea that Neural Networks layers might be interpreted as Riemannian Manifolds, with particular focus on the case of convolutional networks \cite{CNNinvent}, a rich scientific literature has been published, presenting various attempts and approaches at a geometrical construction of CNNs of which I quote
hereby   \cite{cohen2016group,cohen2020generalthe,Aronsson2022,kondor2018genera,kondor2018clebsch,learningso3equivariant}
a small sample, since it is particularly relevant for my following argumentations. 
\par
In such a literature a largely shared vision emerged, that envisages the layers of convolutional neural networks as a collection of different \textbf{vector bundles}:
\begin{equation}\label{projectiongen}
  \mathbb{E}_{\rho} \, \stackrel{\pi_\rho}{\longrightarrow} \, \mathcal{M}_{base}
\end{equation}
that have the same base-manifold $\mathcal{M}_{base}$ and are associated with a \textbf{principal bundle}:
\begin{equation}\label{prinzipalny}
  \mathbb{P} \, \stackrel{\pi}{\longrightarrow} \, \mathcal{M}_{base}
\end{equation}
with the same structural Lie group $\mathrm{G_{struc}}$, defined by: 
 \begin{equation}\label{Gstrucdef}
   \forall q\in \mathcal{M}_{base} \quad = \quad \pi^{-1}\left(q\right)\, = \, \mathrm{G}_{[q]} \, = \, \phi_{group}\left[\mathrm{G_{struc}}\right]  
 \end{equation}
where $\phi_{group}$ denotes an isomorphism of groups\footnote{For a comprehensive, yet relatively concise and pedagogical introduction to fiber-bundle and Lie Group theory, including homogeneous and symmetric spaces see my book \cite{fre2023book}}. The structural Lie group $\mathrm{G_{struc}}$ has been  chosen in various ways, mostly being compact or a (semi)-direct product of compact and non-compact groups. The standard fibers of the vector bundles $ \mathbb{E}_{\rho}$, defined by
\begin{equation}\label{standardfibra}
   \forall q\in \mathcal{M}_{base} \quad = \quad \pi^{-1}_\rho\left(q\right)\, = \, \mathbb{F}_{\rho}(q) \, = \, \phi_{vec}\left[\mathbb{F}^{\mathrm{stand}}_\rho\right]  
\end{equation}
where $\phi_{vec}$ denotes an isomorphism of vector spaces, have been chosen, as it fits the definition of associated vector bundles, equal to the carrier spaces of a collection of linear representations of the compact structural group  $\mathrm{G_{struc}^{comp}}$:
\begin{equation}\label{crampolo}
  \rho \quad : \quad \mathrm{G_{struc}^{com}} \, \longrightarrow \,
  \mathrm{Hom}\left(\mathbb{F}^{\mathrm{stand}}_\rho \, , \, \mathbb{F}^{\mathrm{stand}}_\rho\right)
\end{equation}
The role of the non compact component of the structural group, extremely important for the neural network algorithm, was instead treated in various ad hoc ways without a clear cut mathematical positioning inside fiber-bundle mathematical theory.
\par
In all the approaches reported in the literature,  the structural group,  was required to have a non trivial action on the base manifold $\mathcal{M}_{base}$ (actually being an isometry group of the latter) and the data (always discrete for computational reasons, not for conceptual ones) were inserted as a discretized bundle section. 
\par
This happened since the most common, successful and appreciated use of CNNs has been its application to the pattern recognition task for two dimensional images, namely their distribution into categorical classes, and  any image can be mathematically described as a section of a bundle:
\begin{equation}\label{imagus}
  \mathcal{I} \, \stackrel{\pi_{ph}}{\longrightarrow} \, SQ \subset \mathbb{R}^2
\end{equation}
that admits a bounded simply connected portion $SQ$ (typically a rectangular shaped polygon) of the euclidian plane as base manifold and the vector space $\mathbb{V}^{[3]}\, = \, \mathbb{R}^3$ as standard fiber.
The $3$-dimensional  point: 
\begin{equation}\label{2dfibertta}
   \forall q\in SQ\subset \mathbb{R}^2 \quad : \quad \boldsymbol{\mathit{f}}(q) \, \in \, \mathbb{V}^{[3]}_{q} \, \equiv \ \pi_{ph}^{-1}(q) \, = \, \phi_{vec}(\mathbb{R}^3) \quad ; \quad \left(\phi_{vec}\, = \, \text{isomorphism of vector spaces}\right )
\end{equation}
in the fiber above each point of the base $p\in SQ$ is what is currently named a  pixel in the computer treatment of images:  it is just an array of three numbers $\{r,g,b\}$ providing the RGB-digital representation of colors. Conceptually in any open chart of the base-manifold the section:
\begin{eqnarray}\label{caputto}
  \boldsymbol{\mathit{f}} &\quad : \quad  & SQ \longrightarrow \mathcal{I} \nonumber\\
  \forall q\in SQ  &\quad : \quad  & \pi_{ph}\left[\boldsymbol{\mathit{f}}(q)\right] \, = \, q
\end{eqnarray}
reduces to $\boldsymbol{\mathit{f}}(q) \, = \, \boldsymbol{\mathit{f}}(x,y)$ namely to a \textbf{3-vector valued continuous function} of the two  euclidian coordinates $\left\{x,y\right\}$, that label the  points of  $ SQ \subset \mathbb{R}^2$. Computationally, the number of points $\left\{x,y\right\}$ where the fiber-section $\boldsymbol{\mathit{f}}$ is measured and recorded by the measuring apparatus (the photo-camera) is finite and typically such points are geometrically arranged as the vertices of a finite portion:
\begin{equation}\label{finitelat}
  \Lambda_{fin} \, = \, \Lambda_{reg} \bigcap SQ
\end{equation}
of some regular planar lattice $\Lambda_{reg}$  (mostly the square lattice $\Lambda_{sq}$).   An entire image is therefore reduced to an $m\times n$ matrix, whose entries are the values of the bundle section in the measured points of $SQ$:
 \begin{equation}\label{matrona}
   \boldsymbol{\mathrm{d}\mathit{f}} \, = \, 
   \left(
     \begin{array}{cccc}
       \mathrm{d}\mathit{f}(1,1) & \mathrm{d}\mathit{f}(1,2) & \cdots &  \mathrm{d}\mathit{f}(1,n) \\
       \mathrm{d}\mathit{f}(2,1) & \mathrm{d}\mathit{f}(2,2) & \cdots & \mathrm{d}\mathit{f}(2,n) \\
       \vdots & \cdots & \cdots & \vdots \\
       \mathrm{d}\mathit{f}(m,1) & \mathrm{d}\mathit{f}(m,2) & \cdots & \mathrm{d}\mathit{f}(m,n) \\
     \end{array}
   \right)
 \end{equation}
where $\boldsymbol{\mathrm{d}\mathit{f}}$ means the discretized 
bundle section.
\par
Hence the total space $\mathcal{I}$ of the  bundle that hosts pictures as discretized bundle sections, bundle  which is frequently  trivial also globally, is locally isomorph to the direct product of the base space with the vector fiber: $\mathcal{I}\, \sim_{loc} \, SQ\times \mathbb{V}^{[3]}$. Henceforth the most interesting structural group considered in the above quoted literature has always been the Euclidian group $\mathrm{IO(2)}$ or any relevant one of its discrete subgroups. Indeed the action of $\mathrm{G_{struc}} \subset \mathrm{IO(2)}$ on the base $SQ$ had to be lifted to the fibers in order to analyse the picture structure. This led  to definition of convolution as presented for instance in \cite{kondor2018genera}.
 \par
 Given the discrete subset of points $\boldsymbol{\chi} \subset SQ $ where the pixels, or their analogues in other situations, are located, namely $\boldsymbol{\chi}  \, = \, \Lambda_{fin}$, the authors of \cite{kondor2018genera}  considered what they named the \textit{functions} (or \textit{features} or ocasionally \textit{activations}\footnote{In the neurophysiological disguise of mathematics — which has important and dignified historical origins \cite{mcculloch_logical_1943,cimicerosa} but is currently nonsensical and yet is quite persistent in ML literature — the \textbf{basis vectors} of a vector space, or of an open chart of a differentiable manifold, are still named \textbf{neurons}, the components of a vector along such basis vectors are alternatively named \textbf{activations} of the corresponding neurons or \textbf{features} and whatever true function, section of a bundle or tensor is anyhow invariably named function.}) $\boldsymbol{\mathit{f}}$ that is just another name for the discretized section of the bundle carefully discussed above (\ref{imagus}). Indeed recalling the general definition of a section of a fiber-bundle $\mathbb{E}\,\stackrel{\pi}{\longrightarrow}\,\mathcal{M}_{base}$:
 \begin{alignat}{6}\label{sezionefastello}
 &\forall U\,\subset \mathcal{M}_{base}& \quad ; \quad &  \boldsymbol{s} \quad  : \quad  U \, \longrightarrow \, \mathbb{E} \nonumber\\
 &\forall q \in U  & \quad ; \quad & \pi[\boldsymbol{s}(q)] \, = \, q  
 \end{alignat}
 which associates a point $\boldsymbol{s}(q)$ in the fiber over $q$ to each point $q$ of the base manifold, the authors  of \cite{kondor2018genera} considered the convolution of two sections $\boldsymbol{s}_1$ and $\boldsymbol{s}_2$ of a vector
 bundle (\ref{projectiongen}) as given by a section of the vector bundle
\begin{equation}\label{rotondocross}
  \mathbb{E}_{\rho\bigotimes\rho} \stackrel{\pi}{\longrightarrow} \, \mathcal{M}_{base}
\end{equation}
that has, as standard fiber: 
\begin{equation}\label{rotondfiber}
  \mathbb{F}^{\mathrm{stand}}_{\rho \bigotimes\rho} \, = \,
  \mathbb{F}^{\mathrm{stand}}_\rho \otimes \mathbb{F}^{\mathrm{stand}}_\rho
\end{equation}
the tensor product of the standard fiber $\mathbb{F}^{\mathrm{stand}}_\rho$ with itself. Clearly the new fiber bundle has the same structural group and its fibers transform in the tensor product representation. 
The section expressing the convolution\footnote{The reader is alerted to the fact that those above and the next following ones of the present paper are, not formulae that appear in the original papers \cite{kondor2018genera,kondor2018clebsch,learningso3equivariant}, yet they correspond to what appeared to me the only possible way of giving a clear cut meaning, in standard mathematical parlance, to eq.s (1),(3),(4) of \cite{kondor2018genera} or to eq.s(3),(4) of \cite{learningso3equivariant}.}:
\begin{eqnarray}\label{convolvotappo}
  (\boldsymbol{s}_1\star \boldsymbol{s}_2) &\quad : \quad &  \mathcal{M}_{base} \, \longrightarrow \, \mathbb{E}_{\rho\bigotimes\rho}\nonumber\\
  \forall q \in \mathcal{M}_{base}&\quad : \quad& \pi\left[(\boldsymbol{s}_1\star \boldsymbol{s}_2)(q)\right]
\end{eqnarray}
is locally defined as follows
 \begin{equation}\label{tarlocco}
(\boldsymbol{s}_1\star \boldsymbol{s}_2)(q) \, \equiv \,   \sum_{g\in \mathrm{G_{struc}}} \boldsymbol{s}_1(g[q])\, \otimes \, \boldsymbol{s}_2(q) 
 \end{equation}
 where the summation denotes a true summation in case of a finite group $\mathrm{G_{struc}}$ or a truncated infinite summation in the case of a discrete infinite group $\mathrm{G_{struc}}$, the truncation being imposed by the fact that the section $\boldsymbol{s}_1(q)$ vanishes outside a bounded region of the base manifold. Finally in the case of a continuous group $\mathrm{G_{struc}}$ the summation means integral: once again if $\mathrm{G_{struc}}$ is compact the integral is necessarily convergent, while if $\mathrm{G_{struc}}$ is non compact, as it happens with translation groups, the integral is convergent because of the vanishing of the integrand outside of a bounded domain.
 \par 
Typically if $\rho$ is some irreducible representation of the structural group $\mathrm{G_{struc}}$ its tensor product is not irreducible, yet it can be decomposed into irreducible representations using standard algebraic lore concerning the considered structural group, so that one has:
\begin{equation}\label{baruffa1}
  \mathbb{E}_{\rho\bigotimes\rho} \, = \, \bigoplus_{i=1,\dots,q} \mathfrak{C}_{\rho,\rho}^{\rho_i} \mathbb{E}_{\rho^i}
\end{equation}
where $\rho^i$ denotes the finite set of $k$ irreps  contributing to the tensor product of $\rho$ with itself and $\mathfrak{C}_{\rho,\rho}^{\rho_i}$ are the relevant Clebsch Gordan coefficients. Accordingly the convolution (\ref{tarlocco}) becomes
\begin{equation}\label{madagasco}
  (\boldsymbol{s}_1\star \boldsymbol{s}_2)(q) \, = \, 
  \bigoplus_{i=1,\dots,k} \mathfrak{C}_{\rho,\rho}^{\rho_i}
  (\boldsymbol{s}_1\star \boldsymbol{s}_2)_{\rho^i}(q) 
\end{equation}
\par
The relevant point in the above general notion of convolution is that in convolutional neural networks, if the section $\boldsymbol{s}_1(q)=\boldsymbol{\mathit{f}}(q)$ is identified with the \textbf{input section} representing, as in eq.(\ref{caputto}), the \textit{image} to be analyzed, then the second section $\boldsymbol{s}_2(q)\, = \, \boldsymbol{h}(q)$ is the \textbf{filter}, namely a set of numbers filling the components of a vector in the $\rho$-representation that are initially randomly assigned to each point of the base manifold and that have to be learned via the network processing. In this way the tensor product section (\ref{tarlocco}) becomes the definition of the second layer at the linear level $\boldsymbol{\hat{f}}_2(q)$, prior to the application of the point-wise non linearities that are indispensable in the conventional neural networks:
\begin{equation}\label{occolrat}
\boldsymbol{\hat{f}}_2(q) \, = \, (\boldsymbol{f}_1\star \boldsymbol{h})(q) \, \equiv \,   \sum_{g\in \mathrm{G}} \boldsymbol{\mathit{f}}_1(g[q])\, \otimes \, \boldsymbol{h}_1(q) 
 \end{equation}
Indeed, as specified in \textbf{Definition 1} of \cite{kondor2018genera} the actual definition of the next layer is given by:
\begin{equation}\label{balordo}
\boldsymbol{{f}}_2(q) \, = \, \sigma\left[\boldsymbol{\hat{f}}_2(q)\right] \, = \, \sigma\left[ (\boldsymbol{f}_1\star \boldsymbol{h})(q) \right]\,
 \end{equation}
 where $\sigma$ is the point-wise non-linear activation function preferred by the architecture builder. In the sequel I will explain how the Cartan-Hadamard Networks remove  the need of the step (\ref{balordo}); actually they forbid it and provide instead the necessary non linearity mechanism with appropriate isometry transformations. 
\par
What I want to stress, in agreement with the authors of  \cite{kondor2018genera}, is that, apart from the $\sigma$ activation function, the convolution (\ref{occolrat}) plus the tensor product decomposition of equation (\ref{madagasco}),  provide a very general setup to construct a linear map from a section of the bundle $\mathbb{E}_{\rho_i}$ to a section of another vector bundle $\mathbb{E}_{\rho_j}$ on the same base manifold $\mathcal{M}_{base}$ and with the same structural group 
$\mathrm{G_{struc}}$: the only requirement for the existence of such a map is that the irrep $\rho_j$ be contained in the tensor square of $\rho_i$, which is a very mild and amply satisfied constraint. With this proviso the formula (\ref{balordo}) generalizes to all layer maps and one can write: \begin{equation}\label{sbalorditivo}
\boldsymbol{\hat{f}}_{\ell+1}(q) \, = \, (\boldsymbol{f}_{\ell}\star \boldsymbol{h}_{\ell})(q)
\end{equation}
where $\ell$ enumerates the layers of the convolutional network.
\par
Essentially for the analysis of images, the discrete subgroup $\mathrm{G_\Lambda} \subset \mathrm{IO(2)}$ that has been implicitly considered in the existing literature  is $\mathrm{G_\Lambda} \, = \, \mathfrak{P} \ltimes \Lambda$, namely the semidirect product of a regular lattice $\Lambda \, \sim \, \mathbb{Z} \times \mathbb{Z}$ with an elliptic finite subgroup
$\mathfrak{P} \subset \mathrm{O(2)}$ that is a symmetry of $\Lambda$ \footnote{For a friendly, yet rigorous explanation of the classification of planar lattices and their point and space groups see my book \cite{fre2023book}}. The general idea of discretization of a continuous geometrical setup  is implicitly encoded in approaches like that of paper \cite{kondor2018genera} although not explicitly spelled out in standard mathematical language. Anyhow the kind of fiber-bundles behind all these attempts at a geometrical interpretation of the convolution operation are of the type defined in eq.s (\ref{imagus},\ref{2dfibertta},\ref{caputto}) so that the total space of the vector bundle,  prior to discretization, is simply $\mathbb{R}^3$ endowed with the euclidian metric. The need of the \textit{geometry and interpretability disrupting} \textbf{point-wise activation functions} (see eq.(\ref{balordo})) arises from the use, as enviromental space for all constructions,  of the only flat Cartan-Hadamard Riemannian Manifold, namely the euclidian $\mathbb{E}^n \sim \mathbb{R}^n$ space.
\subsubsection{Spherical CNN.s and CNN on Homogeneous  Spaces}
A significant mathematical improvement for the convolutional neural networks occurred, once again for immediate practical application needs and not for a general systematic mathematical rethinking of the neural network intrinsic structure, with the so named spherical CNNs (see for instance the already quoted \cite{kondor2018clebsch,learningso3equivariant} and many others). The occasion was provided by the application to pattern recognition of figures painted on a spherical surface. In this case  the authors of \cite{kondor2018clebsch} remarked that a discretization of the spherical surface is difficult and this implied a serious conflict with the unavoidable implementation of the point-wise activation functions. I quote their own words:
\textit{The key idea in Spherical CNNs is to generalize convolutions using the machinery of noncommutative harmonic analysis: employing a type of generalized SO(3) Fourier transform. Spherical CNNs transform the
image to a sequence of matrices, and compute the spherical analog of convolution in Fourier space.
This beautiful construction guarantees equivariance, and the resulting network attains state of the art
results on several benchmark datasets.}
\par
\textit{One potential drawback of Spherical CNNs of the form so far proposed, however, is that the nonlinear
transform in each layer still needs to be computed in $\underline{\text{real space}}$. Consequently, each layer of the network involves a forward and a backward SO(3) Fourier transform, which is relatively costly, and
is a source of numerical errors, especially since the sphere and the rotation group do not admit any
regular discretization similar to the square grid for Euclidean space.}
\par
\dots
\par
\textit{In the present paper we propose a spherical CNN that differs from previous proposals in two fundamental ways:
\begin{enumerate}
\item While retaining the connection to noncommutative Fourier analysis, we relax the requirement
that the activation of each layer of the network needs to be a (vector valued) function on SO(3),
requiring only that it be expressible as a collection of some number of SO(3)–covariant vectors
(which we call fragments) corresponding to different irreducible representations of the group.
  \item  Rather than a pointwise nonlinearity in real space, our network takes the tensor (Kronecker)
product of the activations in each layer followed by decomposing the result into irreducible
fragments using the so-called Clebsch–Gordan decomposition. This way, we get a “fully Fourier
space” neural network that avoids repeated forward and backward Fourier transforms.
\end{enumerate}
}
My immediate gloss in response to the above statements is that:
\begin{description}
  \item[a)] discretization of spherical surfaces can be achieved by elliptic tessellation groups
  \item[b)] non-commutative harmonic analysis is a new name for standard harmonic analysis that can be applied both to groups $\mathrm{G}$ and coset manifolds $\mathrm{G/H}$ and both to the case where $\mathrm{G}$ is compact and to the case where $\mathrm{G}$ is non-compact (see for instance my textbook \cite{fre2023book}, for the compact case, or the foundational paper \cite{pgtstheory}, for the non-compact one, and in general all the literature on Kaluza-Klein Supergravity, as described and referred to in \cite{castdauriafre} or updated in the thesis \cite{gualto}).
  \item[c)] The vector valued functions on $\mathrm{SO(3)}$ are the coefficients of a harmonic expansion of the spherical image in spherical harmonics that are functions not on the group, $\mathrm{G}\, = \,\mathrm{SO(3)}$ rather on the coset $\mathrm{G/H}$ = $\mathrm{SO(3)}/\mathrm{SO(2)}\sim \mathbb{S}^2$, yet are labeled by an irreducible linear representation $\rho$ of the group $\mathrm{G}$ and by an index running on such a representation.    
  \item[d)] The Clebsch-Gordan product, as a non-linearity mechanism, is a virtuous first step towards the recognition that if the layers of the network are modeled as symmetric spaces or Lie groups, then the exponential map from Lie algebra to Lie group provides all the necessary non-linearities and is, by its own nature, fully consistent with covariance/equivariance.   
\end{description}
Historically the introduction of spherical CNNs motivated a formalization of Convolutional Neural Networks on Homogenenous Spaces as it was done, for instance in \cite{cohen2020generalthe,Aronsson2022}. The catch of the whole deal in the above papers,  is that any Lie group $\mathrm{G}$ can be seen as the \textbf{total space} of a \textbf{principle bundle} with structural group a closed subgroup $\mathrm{H} \subset \mathrm{G}$, and base manifold the coset manifold, or, homogeneous space  $\mathrm{G/H}$:
\begin{alignat}{8}\label{caprifoglio} 
&\quad\mathrm{G} &\stackrel{\pi_c}{\longrightarrow}& \quad\frac{\mathrm{G}}{\mathrm{H}}\quad &\,=\,&
\text{base manifold} &
\nonumber\\
  \forall q \in \frac{\mathrm{G}}{\mathrm{H}} \, :\, 
  &\quad\pi_c^{-1}(q)&\, = \, &\quad\mathrm{H}_q &\, = \,   
 & \phi_{conj}\left[ \mathrm{H}\right]& 
\end{alignat}
where $\phi_{conj}$ means the conjugate map. Indeed, since the action of $\mathrm{G}$ on $\mathrm{G/H}$ is transitive, there always exists at least one element $g_p\in \mathrm{G}$ which maps the origin $q_0 \in \mathrm{G/H}$, (namely the trivial lateral class $e_0\, \mathrm{H}\sim q_0$, where $e_0$ is the identity element of $\mathrm{G}$) into $q$ and the isomorphic copy  $\mathrm{H}_q$ of $\mathrm{H}$, named the \textbf{isotropy group} of the point $q$, is obtained from $\mathrm{H}$ by conjugation with $g_q$: $\mathrm{H}_q = g_q\, \mathrm{H} \, g^{-1}_q$.
\par
In the approach of \cite{cohen2020generalthe}, by extension of what was done in the case of spherical CNNs for figures painted on the 2-sphere, the input data are represented in the first layer as a \textbf{section of an associated vector bundle}:
\begin{equation}\label{melanzana}
  \mathbb{E}_\rho \,\stackrel{\pi_c^\rho}{\longrightarrow}\, \mathrm{G/H}
\end{equation}
where $\rho$ is some linear representation of the structural group:
\begin{equation}\label{formamide}
  \mathrm{G}_{\mathrm{struc}}\, = \, \mathrm{H} \, \subset \, \mathrm{G}
\end{equation}
The next layers are envisaged by the authors of \cite{cohen2020generalthe} as other vector bundles associated
to the same principle bundle (\ref{caprifoglio}) and corresponding to different linear representations $\rho^i$ of the isotropy group $\mathrm{H}$. The pivot of the paper is the construction of adequately equivariant convolution kernels that describe the linear part of the map from one layer to the next one, yet at the end of all that the need of non-linearities of the usual kind remains and the authors of \cite{cohen2020generalthe} briefly summarize which kind of point-wise non-linearities compatible with equivariance must be used.
\par
In conclusion in all the existing approaches to convolutional neural networks, the notion of fiber-bundles is introduced, groups and coset manifolds are equally introduced but always in order to take into account symmetries of the system under consideration in the applications, not in relation with the fundamental problem of abolishing point-wise activation functions so that at the end of the day the needs for them remains and it is coped with in various ad hoc ways, ingeniously fabricated to reconcile their use with the number one priority of equivariance.
\par
The CaHNN approach to Convolutional Neural Networks is different and starts from the fundamental conception at the root of the whole A.I.-reformation project:  \textbf{the non-linearity requirement is satisfied by the exponential map from  a Lie algebra to its corresponding Lie group} and \textbf{curved  non compact symmetric spaces $\mathrm{U/H}$} are there from the very beginning, not because $\mathrm{U}$ is a symmetry of this or this other particular system, rather, because, in a sort of curved declination of Nash embedding theorems, any curved U/H manifold of dimension $n$ that, by the Hadamard, Cartan and Hopf-Rinow theorems, is diffeomorphic to $\mathbb{R}^n$, can host, as submanifolds, a large variety of compact and non compact Riemannian spaces, with their own different symmetries, if any. Furthermore - this is the main aspect relevant to the \textit{convolutional neural network forging} - \textbf{the non-maximally split non-compact simple Lie groups} $\mathrm{U}$, apart from the canonical projection on their maximal compact group   $\pi_c$ projection: 
\begin{equation}\label{canonpi}
  \pi_c \, : \, \mathrm{U} \, \longrightarrow \, \mathrm{H}
\end{equation}
that leads to the principal bundle (\ref{caprifoglio}), possess other two very important projections:
\begin{alignat}{5}
\label{TSandsubTS}
  \pi_{\mathrm{TS}}     &\,:\,& \mathrm{U} &\, \longrightarrow \, &\mathrm{U}_{\mathrm{TS}} \quad   &\,\subset\, & \mathrm{U} &\null& \null \nonumber \\
  \pi_{\mathrm{subTS}}  &\,:\,& \mathrm{U} & \,\longrightarrow\, &\mathrm{U}_{\mathrm{subTS}} &\, \subset\,& \mathrm{U}_{\mathrm{TS}} &\,\subset\,& \mathrm{U} 
\end{alignat}
respectively named the \textbf{Tits-Satake projection} and the 
\textbf{sub Tits-Satake projection} that are the key for the construction of an other kind of vector-bundles that constitute the possible layers of \textbf{Convolutional Tits Satake CaHNNs.}
\subsection{The TS and subTS projections are the key to optimal vector bundle towers}
\label{CaHNNexplain}
The complete theory of the TS-projection with its related notions of Paint Group (discovered in \cite{noipainted} and developed in \cite{titsusataku})  and the correlated cross-notions of subTS-projection and subPaint Group has been reviewed and updated in the foundational paper \cite{pgtstheory} to which I refer the reader for all the ingredients and items quoted in the sequel\footnote{A review of the TS theory applied to special geometries is also contained in my book \cite{advancio}}. 
Here I just recall that the Tits Satake projection has an algebraic origin at the level of real forms of simple complex Lie algebras and root systems.  Given a non-maximally split simple Lie algebra $\mathbb{U}$ one searches for its largest maximally split subalgebra $\mathbb{U}_{\mathrm{TS}}$ with the same non-compact rank as $\mathbb{U}$ that, by definition, is the Tits Satake subalgebra. At the level of roots those of $\mathbb{U}_{\mathrm{TS}}$ are obtained from a geometric projection from those of $\mathbb{U}$ and are subdivided in two subsets, those that have a unique preimage, that we name \textbf{long-roots}, and those that have a multiplet of pre-images, that we name \textbf{short-roots}. The spectacular thing is that multiplets of preimages of the short root fall into irreducible representations of a compact group $\mathrm{G_{Paint}}\subset \mathrm{U}$ that we (the authors of \cite{noipainted}) named \textbf{Paint Group}. When, thanks to the strategic metric equivalence, the symmetric space is identified, as a manifold, with a solvable Lie group $\mathcal{S}_{\mathrm{U/H}}\subset \mathrm{U}$, it turns out that its solvable Lie algebra $Solv_{\mathrm{U/H}}$ admits $\mathrm{G_{Paint}}$ as its maximal outer automorphism group. 
\par
The Tits Satake subalgebra does not commute with the Paint algebra:
\begin{equation}\label{cannolicchio}
  \left[\mathbb{U}_{\mathrm{TS}} \, , \, \mathrm{\mathbb{G}_{Paint}}\right] \, \neq \,0
\end{equation}
Then there are two complementary notions:
\begin{description}
  \item[a)] The sub Tits Satake algebra $\mathbb{U}_{\mathrm{subTS}}$ is the maximal subalgebra of $\mathbb{U}_{\mathrm{TS}}$ that commutes with the full $\mathrm{\mathbb{G}_{Paint}}$ algebra:
\begin{equation}\label{totano}
  \left[\mathbb{U}_{\mathrm{subTS}} \, , \, \mathrm{\mathbb{G}_{Paint}}\right] \, = \,0 \quad ; \quad 
  \mathbb{U}_{\mathrm{subTS}} \subset \mathbb{U}_{\mathrm{TS}}
\end{equation}      
  \item[b)] The subPaint algebra $\mathrm{\mathbb{G}_{subP}}$ is the maximal subalgebra of $\mathrm{\mathbb{G}_{Paint}}$ that commutes with the full Tits Satake algebra $\mathbb{U}_{\mathrm{TS}}$
\begin{equation}\label{seppiolina}
  \left[\mathbb{U}_{\mathrm{TS}} \, , \, \mathrm{\mathbb{G}_{subP}}\right] \, = \,0 \quad ; \quad 
  \mathbb{G}_{\mathrm{subP}} \subset \mathbb{G}_{\mathrm{Paint}}
\end{equation}       
\end{description}
The projections:
\begin{alignat}{5}\label{poiezionekino}
  \pi_{\mathrm{TS}} &\quad :\quad& \mathbb{U} &\, \longrightarrow\,& \mathbb{U}_{\mathrm{TS}}\quad&\nonumber\\
  \pi_{\mathrm{subTS}} &\quad :\quad & \mathbb{U} &\, \longrightarrow\, &\mathbb{U}_{\mathrm{subTS}}& 
\end{alignat}    defined at the algebraic level in the way we summarized above, extend canonically to the manifold level, since both the corresponding Lie groups $\mathrm{U_{TS}}$ and $\mathrm{U_{subTS}}$ have maximal compact subgroups $\mathrm{H_{TS}}$ and $\mathrm{H_{subTS}}$ organized in the following nested sequence of inclusions:
\begin{equation}\label{brezzolina}
  \mathrm{H_{subTS}}\, \subset \,\mathrm{H_{TS}}\, \subset \, \mathrm{H}  
\end{equation}
which implies the following sequence of inclusions and projection maps of symmetric spaces:
\begin{alignat}{6}\label{proggi}
  \frac{\mathrm{U_{subTS}}}{\mathrm{H_{subTS}}} &\quad \subset & \frac{\mathrm{U_{TS}}}{\mathrm{H_{TS}}} &\quad \subset & \frac{\mathrm{U}}{\mathrm{H}}\quad\quad\,\,\,\nonumber\\
  \frac{\mathrm{U}}{\mathrm{H}}\quad & \quad \stackrel{\pi_{\mathrm{TS}}}{\longrightarrow} & \quad\frac{\mathrm{U_{TS}}}{\mathrm{H_{TS}}} & \quad \stackrel{\pi_{\mathrm{sub}}}{\longrightarrow}&\quad \frac{\mathrm{U_{subTS}}}{\mathrm{H_{subTS}}} 
\end{alignat}
This means that we have \textbf{two types of fiber bundles} where the \textbf{total space of the bundle} is a symmetric space and the \textbf{base-space} is a smaller \textbf{maximally symmetric space}, that is  maximally split:
\begin{eqnarray}
\label{twofiberbundle}
  \mathrm{\frac{U}{H}} &\, \stackrel{\pi_{\mathrm{TS}}}{\longrightarrow}\,& \frac{\mathrm{U_{TS}}}{\mathrm{H_{TS}}} \nonumber\\
  \mathrm{\frac{U}{H}} &\, \stackrel{\pi_{\mathrm{subTS}}}{\longrightarrow}\,& \frac{\mathrm{U_{subTS}}}{\mathrm{H_{subTS}}}\nonumber  \\
  \pi_{\mathrm{subTS}} &\,=\,& \pi_{\mathrm{sub}}\circ\pi_{\mathrm{TS}}\, 
\end{eqnarray}
This being spelled out I want to recall some important observations and results already presented  in section 6.3 of  the foundational paper \cite{pgtstheory}.
\par
Following closely the exposition of such section of \cite{pgtstheory}, I recall that in the  maximally split case \(\text{SL}(\mathrm{N},\mathbb{R})\)/SO(N) we have the alternative Euler parameterization of points of the manifold that is provided by the pair $\left\{\exp[\boldsymbol{\mu}],\mathcal{O}\right\}$ formed by an element of the maximal torus $\exp[\boldsymbol{\mu}]$,
namely, the exponential of any element of the Cartan subalgebra, $\boldsymbol{\mu}\in\mathcal{H}\subset \slal(\mathrm{N},\mathbb{R})$, and any
element $\mathcal{O}\in \mathrm{SO(N)}$.  Let us briefly outline the logic. A point
in the manifold is uniquely determined by a symmetric matrix $\mathcal{M}^{AB}$ with the required properties, i.e., just $\mathrm{det} \mathcal{M} \, =
\, 1$ in the general \(\text{SL}(\mathrm{N},\mathbb{R})\)/SO(N) case, the condition\footnote{I remind the reader that $\eta_t$ is the invariant constant symmetric $(2r+p)\times (2r+p)$ matrix  defining the pseudo-orthogonal group
$\mathrm{SO(r,r+p)}$ in the  basis named in \cite{pgtstheory} the triangular basis, in which the solvable subgroup $\mathcal{S}_{[r,r+p]}\subset \mathrm{SO(r,r+p)}$ is represented by upper triangular matrices}: 
\begin{equation}\label{domenicano}
\mathcal{M} \, \eta _t \, \mathcal{M} =\eta _t \quad ; \quad \mathcal{M}\, = \, \mathcal{M}^T.
\end{equation}
in the \(
\mathrm{SO}(r,r+p)/\mathrm{SO}(r)\times \mathrm{SO}(r+p)\) case. 
\par
Such matrix is uniquely determined by its spectrum of eigenvalues $\mu_i$ and
by the orthogonal matrix $\mathcal{O}$ which diagonalizes it). On the other hand, by means of the Cholevsky-Crout algorithm, every symmetric
matrix can be written as $\mathcal{M}\, =\,\mathbb{L}\cdot\mathbb{L}^T$, where $\mathbb{L}$ is a triangular matrix namely an element of the
solvable group $\mathcal{S}=\exp[Solv]$. Furthermore by means of the inverse map $\Sigma^{-1}$ from $\mathbb{L}$ we retrieve the corresponding
element of the Solvable Lie algebra, that is, the corresponding solvable coordinates $\boldsymbol{\Upsilon}$. If we use the simple exponential for
$\Sigma$ we see that
\begin{eqnarray}\label{famigerato}
  \mathcal{O}^T \, \mathcal{M} \, \mathcal{O} & = & \exp\left[ \mu_i \mathcal{H}^i \right] \quad ; \quad \mathcal{H}^i =
  \text{Cartan generators} \nonumber\\
  & \Downarrow & \nonumber\\
 \exp\left[ \mu_i \mathcal{H}^i \right]\,  & = &  \mathcal{O}^T \, \mathbb{L} \, \mathcal{O} \, \cdot \, \mathcal{O}^T \,
  \mathbb{L}^T \, \mathcal{O} \quad \Rightarrow \quad  \mathcal{O}^T \, \mathbb{L} \, \mathcal{O} \, = \,
  \exp\left[ \ft 12 \, \mu_i \mathcal{H}^i \right] \nonumber\\
 & \Downarrow & \nonumber\\
 \mathcal{O}^T \, \exp[\mathfrak{s}] \, \mathcal{O} & = & \exp\left[\mathcal{O}^T \, \mathfrak{s} \, \mathcal{O}\right]
 \, = \, \exp\left[ \mu_i \mathcal{H}^i \right], \quad \text{where $\mathfrak{s} \in Solv$} .
  \end{eqnarray}
Implicitly, the above argument shows that we have a linear action of the orthogonal group on the solvable Lie algebra which rotates a generic
element into the Cartan subalgebra. Hence the solvable Lie algebra element $\mathfrak{s}$ that maps to a point in the symmetric manifold can be
parameterized by a Cartan subalgebra element $\boldsymbol{\mu} \cdot \boldsymbol{\mathcal{H}}$ and a finite orthogonal group element $\mathcal{O}$
as we stated; this is the Euler parameterization.
\subsubsection{Euler parameterization in the non-maximally split cases}
In the non maximally split cases of manifolds:
\begin{equation}\label{parrybar}
\mathcal{M}^{[r,p]}=\frac{\mathrm{U}}{\mathrm{H}}=\frac{{\rm SO}(r,r+p)}{{\rm SO}(r)\times \mathrm{SO}(r+p)]}
\end{equation}
that for $r=2$ includes the all the CV manifolds,
the Euler parameterization is more subtle than in the maximally split case, since the element
$\boldsymbol{\mu}_{n.c.} \in \mathcal{H}_{n.c.}$ must belong to the noncompact Cartan subalgebra and the element $\mathcal{O}\in \mathrm{H}_c $
in the maximal compact subgroup is defined only up to the stabilizer of $\boldsymbol{\mu}_{n.c.}$ which is the Paint Group $\mathrm{G_{Paint}}$\footnote{I stress a simple thing: the Paint Algebra does not commute with the Tits Satake subalgebra but certainly commutes with the non-compact subalgebra of the latter.}.
In other words the Euler parameterization is given by a pair $\left\{\exp[\boldsymbol{\mu}_{n.c.}], \mathfrak{p} \right\} $, where
\begin{equation}\label{panamerican}
  \mathfrak{p} \,\in \,\frac{\mathrm{H}_c}{\mathrm{G_{Paint}}}.
\end{equation}
We can easily check the dimensions. The dimension of the complete manifold is
\begin{equation}\label{dimMrs}
 \mathrm{ dim}\, \mathcal{M}^{[r,p]} \, = \, \mathrm{ dim} \, \frac{\mathrm{SO}(r,r+p)}{\mathrm{SO}(r)\times\mathrm{ SO}(r+p)}
 \, = \, r \, (r+p),
\end{equation}
while
\begin{equation}\label{borlengo}
\mathrm{ dim}\, \frac{\mathrm{H}_c}{\mathrm{G_{Paint}}} \, = \, \mathrm{ dim}\, \frac{\mathrm{SO}(r)\times\mathrm{ SO}(r+p)}{\mathrm{SO}(p)}
\, = \, r^2 \, + \, r \, (p \, -\, 1),
\end{equation}
so  that we  can verify that
\begin{equation}\label{cromatografo}
  \mathrm{ dim}\, \mathcal{M}^{[r,p]}  \, = \, \underbrace{\mathrm{ dim} \, \mathcal{H}_{n.c}}_{= \, r} \, + \, \mathrm{ dim}\,
  \frac{\mathrm{H}_c}{\mathrm{G_{Paint}}},
\end{equation}
where $\mathcal{H}_{n.c}$ denotes the noncompact Cartan subalgebra.
\subsubsection{Tits Satake projection and the Grassmanian description of the TS fiber-bundle.}
Next we want to decompose the manifolds in the considered series with respect to the Tits-Satake submanifold
 \begin{equation}\label{tittosatacchio}
   \mathcal{M}^{[r,p]}\, \stackrel{\pi_{\mathrm{TS}}}{\longrightarrow} \, \mathcal{M}^{[r,1]}_{\mathrm{TS}} \,
   \sim \, \frac{\mathrm{SO}(r,r+1)}{\mathrm{SO}(r)\times\mathrm{SO}(r+1)} \, \subset \, \mathcal{M}^{[r,p]}
 \end{equation}
 where $\pi_{\mathrm{TS}}$ denotes the Tits-Satake projection. We have
 \begin{equation}\label{dimmatittasatakka}
 \mathrm{ dim} \, \mathcal{M}^{[r,r+1]}_{TS} \, =  \, \mathrm{ dim}\, \frac{\mathrm{SO}(r,r+1)}{\mathrm{SO}(r)\times\mathrm{ SO}(r+1)}  \, = \, r^2 +r.
 \end{equation}
It follows that for each point $q \in  \mathcal{M}^{[r,r+1]}_{\mathrm{TS}}$ the fiber over it, namely $\pi_{\mathrm{TS}}^{-1}(q)$,  must have     dimension
\begin{equation}\label{dimmafibba}
  \mathrm{ dim} \, \pi_{\mathrm{TS}}^{-1}(q) \, = \, r \, (p-1).
\end{equation}
How do we interpret this result? Let us discuss it algebraically.
The Lie algebra $\mathbb{H}_{\mathrm{c}}$ of the maximally compact subgroup $\mathrm{H_c}$ admits the following decomposition as a vector space:
\begin{eqnarray}\label{vettadecompa}
  \mathbb{H}_{\mathrm{c}} & =& \mathbb{G}_{\mathrm{paint}}\, \oplus \, \mathbb{H}_{\mathrm{TS}} \, \oplus \, \mathbb{F}_{{\mathrm{TS}}}\nonumber\\
  \mathbb{G}_{\mathrm{paint}}& = & \so(p)  \quad \text{ Lie algebra of the paint group} \nonumber\\
   \mathbb{G}_{\mathrm{TS}}\supset \mathbb{H}_{\mathrm{TS}}& = & \so(r) \oplus \so (r+1)  \quad \text{maximal compact subalgebra of $\mathbb{U}_{\mathrm{TS}} = \so(r,r+1)$} \nonumber\\
   \mathbb{F}_{\mathrm{TS}} & = & \text{vector subspace which does not close a Lie algebra} \quad \mathrm{dim} \, \mathbb{F}_{\mathrm{TS}} \, = \, r(p-1)
\end{eqnarray}
Considering now the vector subspace $\mathbb{F}_{\mathrm{TS}} $, that we call   the  space of \emph{TS fiber generators}, we find
\begin{equation}\label{FTScommu}
  \left[\mathbb{F}_{\mathrm{TS}}\, , \, \mathbb{F}_{\mathrm{TS}}\right]   \,\equiv \, \mathbb{H}_{\mathrm{F}} \, = \, \so(r) \oplus \mathbb{G}_{\mathrm{subPaint}} \, = \, \so(r) \oplus \so(p-1)
\end{equation}
Thus,  the commutator of $\mathbb{F}_{\mathrm{TS}}$ with itself generates a compact Lie algebra $\mathbb{H}_{\mathrm{F}}$ which is identified in
equation (\ref{FTScommu}). This suggests that the direct sum of vector spaces
\begin{equation}\label{corsarobianco}
 \mathbb{G}_{\mathrm{F}} \,\equiv \, \mathbb{H}_{\mathrm{F}}\oplus \mathbb{F}_{\mathrm{TS}} \sim \so(r+p-1)
\end{equation}
 should be a  subalgebra of the full compact algebra $\mathbb{G}_{\mathrm{F}} \subset \mathbb{H}_c$, that is,    we should have
 \begin{equation}\label{corsaroverde}
\left[ \mathbb{G}_{\mathrm{F}} \,,\, \mathbb{G}_{\mathrm{F}} \right] \subset   \mathbb{G}_{\mathrm{F}},
\end{equation}
which indeed turns out to be true. The explicit structure of the Lie algebra $\mathbb{G}_{\mathrm{F}}$ is easily identified:
\begin{eqnarray}\label{corsaronero}
   \mathbb{G}_{\mathrm{F}} &=& \mathbb{H}_{\mathrm{F}}\oplus \mathbb{F}_{\mathrm{TS}} \sim \so(r+p-1) \subset \so(r+p)\nonumber \\
  \left[ \mathbb{H}_{\mathrm{F}}\, , \, \mathbb{F}_{\mathrm{TS}}\right]  &=& \mathbb{F}_{\mathrm{TS}}\nonumber \\
  \mathbb{G}_{\mathrm{F}} &\subset& \mathbb{H}_{\mathrm{c}} \, = \, \so(r) \oplus \so(r+p)
\end{eqnarray}
Lifting the above results from the Lie algebra to the Lie group level we realize that the \emph{TS fiber generators} span in its origin the
tangent space to the following Grassmannian manifold:
\begin{equation}\label{crinolina}
  \mathcal{F}_{{\mathrm{TS}}} \, = \,  \frac{\mathrm{SO}(r+p-1)}{\mathrm{ SO}(r) \times \mathrm{SO}(p-1)}
\end{equation}
This analysis suggests a new parameterization of the full manifold that is midway between the solvable   and the Euler
parameterization. The rationale is the following. In the Euler parameterization of $\mathcal{M}^{[r,p]}$ we can proceed in two steps.
First in eq.~(\ref{panamerican}) we choose
\begin{equation}\label{panamericanTS}
  \mathfrak{p}_{\mathrm{TS}} \,\in \,\mathrm{H}_{\mathrm{TS}}.
\end{equation}
The pair $\left\{\exp[\boldsymbol{\mu}_{n.c.}],\mathfrak{p}_{\mathrm{TS}} \right\} $ singles out a point in the Tits-Satake submanifold, and every
point $q\in\mathcal{M}_{\mathrm{TS}}$ admits such a representation for a suitable $\boldsymbol{\mu}_{n.c.}(q)$ and a suitable
$\mathfrak{p}_{\mathrm{TS}}(q)$.  Next we choose a further generic element
\begin{equation}\label{panamericanTS}
  \mathfrak{p}_{\mathrm{F}} \,\in \, \frac{\mathrm{G}_{\mathrm{F}}}{\mathrm{H}_{\mathrm{F}}}
\end{equation}
and as $\mathfrak{p}_{\mathrm{F}}$ varies in $\mathcal{F}_{{\mathrm{TS}}} $ and $\boldsymbol{\mu}_{n.c.}(q), \mathfrak{p}_{\mathrm{TS}}(q)$ vary with
$q\in\mathcal{M}_{\mathrm{TS}}$,  we obtain all the points of $\mathcal{M}^{[r,p]}$. In other words the action of $\mathfrak{p}_{\mathrm{F}}$
on the Tits-Satake submanifold generates a homeomorphic copy of the latter in the full manifold. Similary for each point $q\in\mathcal{M}_{\mathrm{TS}}$
considering its orbit under all elements  $\mathfrak{p}_{\mathrm{F}} \,\in \, \frac{\mathrm{G}_{\mathrm{F}}}{\mathrm{H}_{\mathrm{F}}}$  we obtain
a copy of the Grasmannian $\mathcal{F}_{{TS}}$, which we call a \emph{Grasmannian TS leaf}. Although each leaf  is associated with an initial
point $q\in \mathcal{M}_{TS}$, the leaf is not the Tits-Satake fiber $\pi^{-1}_{TS}(q)$. Indeed the
Grasmmanian leaf  projects in $\mathcal{M}_{\mathrm{TS}}$ onto a domain $\mathcal{D}(q)\subset \mathcal{M}_{\mathrm{TS}}$ of dimension
$\mathrm{dim}\left[\mathcal{D}(q)\right]\,=\,r$.
\par
Instead a Tits-Satake fiber $\pi^{-1}_{TS}(q)$  is not
compact;  rather,  as I recall in  section \ref{bartolomeus}, it can be defined in terms of a suitable \emph{normal subgroup of the solvable group} $\mathcal{S}_{[r,p]}$, metrically equivalent to $\mathcal{M}^{[r,p]}$.
\subsubsection{sub Tits Satake projection and the Grassmanian description of the subTS fiber-bundle.}
For the case of the sub Tits Satake projection things go in completely analagous way
 \begin{equation}\label{tittosatacchiosub}
   \mathcal{M}^{[r,p]}\, \stackrel{\pi_{\mathrm{subTS}}}{\longrightarrow} \, \mathcal{M}^{[r,0]}_{\mathrm{subTS}} \,
   \sim \, \frac{\mathrm{SO}(r,r)}{\mathrm{SO}(r)\times\mathrm{SO}(r)} \, \subset \, \mathcal{M}^{[r,p]}
 \end{equation}
 where $\pi_{\mathrm{subTS}}$ denotes the sub Tits-Satake projection. We have
 \begin{equation}\label{dimmatittasatakkasub}
 \mathrm{ dim} \, \mathcal{M}^{[r,0]}_{subTS} \, =  \, \mathrm{ dim}\, \frac{\mathrm{SO}(r,r)}{\mathrm{SO}(r)\times\mathrm{ SO}(r)}  \, = \, r^2.
 \end{equation}
It follows that for each point $q \in  \mathcal{M}^{[r,0]}_{\mathrm{subTS}}$ the fiber over it, namely $\pi_{\mathrm{subTS}}^{-1}(q)$,  must have     dimension
\begin{equation}\label{dimmafibbasub}
  \mathrm{ dim} \, \pi_{\mathrm{subTS}}^{-1}(q) \, = \, r \, p.
\end{equation}
Let us discuss this result algebraically as we did before.
The Lie algebra $\mathbb{H}_{\mathrm{c}}$ of the maximally compact subgroup $\mathrm{H_c}$ admits the following decomposition as a vector space:
\begin{eqnarray}\label{vettadecompasub}
  \mathbb{H}_{\mathrm{c}} & =& \mathbb{G}_{\mathrm{paint}}\, \oplus \, \mathbb{H}_{\mathrm{subTS}} \, \oplus \, \mathbb{F}_{{\mathrm{subTS}}}\nonumber\\
  \mathbb{G}_{\mathrm{paint}}& = & \so(p)  \quad \text{ Lie algebra of the paint group} \nonumber\\
   \mathbb{G}_{\mathrm{subTS}}\supset \mathbb{H}_{\mathrm{subTS}}& = & \so(r) \oplus \so (r)  \quad \text{maximal compact subalgebra of $\mathbb{U}_{\mathrm{subTS}} = \so(r,r)$} \nonumber\\
   \mathbb{F}_{\mathrm{subTS}} & = & \text{vector subspace which does not close a Lie algebra} \quad \mathrm{dim} \, \mathbb{F}_{\mathrm{subTS}} \, = \, r\times p
\end{eqnarray}
Considering now the vector subspace $\mathbb{F}_{\mathrm{subTS}} $, that we call    space of \emph{subTS fiber generators}, we find
\begin{equation}\label{FTScommusub}
  \left[\mathbb{F}_{\mathrm{subTS}}\, , \, \mathbb{F}_{\mathrm{subTS}}\right]   \,\equiv \, \mathbb{H}_{\mathrm{subF}} \, = \, \so(r) \oplus \mathbb{G}_{\mathrm{Paint}} \, = \, \so(r) \oplus \so(p)
\end{equation}
Thus,  the commutator of $\mathbb{F}_{\mathrm{subTS}}$ with itself generates a compact Lie algebra $\mathbb{H}_{\mathrm{subF}}$ which is identified in
equation (\ref{FTScommusub}). This suggests that the direct sum of vector spaces
\begin{equation}\label{corsarobiancosub}
 \mathbb{G}_{\mathrm{subF}} \,\equiv \, \mathbb{H}_{\mathrm{subF}}\oplus \mathbb{F}_{\mathrm{subTS}} \sim \so(r+p)
\end{equation}
 should be a  subalgebra of the full compact algebra $\mathbb{G}_{\mathrm{subF}} \subset \mathbb{H}_c$, that is,    we should have
 \begin{equation}\label{corsaroverdesub}
\left[ \mathbb{G}_{\mathrm{subF}} \,,\, \mathbb{G}_{\mathrm{subF}} \right] \subset   \mathbb{G}_{\mathrm{subF}},
\end{equation}
which indeed turns out to be true. The explicit structure of the Lie algebra $\mathbb{G}_{\mathrm{subF}}$ is easily identified:
\begin{eqnarray}\label{corsaronerosub}
   \mathbb{G}_{\mathrm{F}} &=& \mathbb{H}_{\mathrm{subF}}\oplus \mathbb{F}_{\mathrm{subTS}} \sim \so(r+p) \subset \so(r+p) \quad (\text{obvious!})\nonumber \\
  \left[ \mathbb{H}_{\mathrm{subF}}\, , \, \mathbb{F}_{\mathrm{subTS}}\right]  &=& \mathbb{F}_{\mathrm{subTS}}\nonumber \\
  \mathbb{G}_{\mathrm{subF}} &=& \mathbb{H}_{\mathrm{c}} \, = \, \so(r) \oplus \so(r+p)
\end{eqnarray}
Lifting the above results from the Lie algebra to the Lie group level we realize that the \emph{subTS fiber generators} span in its origin the
tangent space to the following Grassmannian manifold:
\begin{equation}\label{crinolinasub}
  \mathcal{F}_{{\mathrm{subTS}}} \, = \,  \frac{\mathrm{SO}(r+p)}{\mathrm{ SO}(r) \times \mathrm{SO}(p)}
\end{equation}
Once again this analysis suggests a new parameterization of the full manifold that is midway between the solvable   and the Euler
parameterization. The rationale is the following. In the Euler parameterization of $\mathcal{M}^{[r,p]}$ we can proceed in two steps.
First in eq.~(\ref{panamerican}) we choose
\begin{equation}\label{panamericanTSsub}
  \mathfrak{p}_{\mathrm{subTS}} \,\in \,\mathrm{H}_{\mathrm{subTS}}
\end{equation}
The pair $\left\{\exp[\boldsymbol{\mu}_{n.c.}],\mathfrak{p}_{\mathrm{subTS}} \right\} $ singles out a point in the sub Tits-Satake submanifold, and every
point $q\in\mathcal{M}_{\mathrm{subTS}}$ admits such a representation for a suitable $\boldsymbol{\mu}_{n.c.}(q)$ and a suitable
$\mathfrak{p}_{\mathrm{subTS}}(q)$.  Next we choose a further generic element
\begin{equation}\label{panamericanTS}
  \mathfrak{p}_{\mathrm{subF}} \,\in \, \frac{\mathrm{G}_{\mathrm{subF}}}{\mathrm{H}_{\mathrm{subF}}}
\end{equation}
and as $\mathfrak{p}_{\mathrm{subF}}$ varies in $\mathcal{F}_{{\mathrm{subTS}}} $ and $\boldsymbol{\mu}_{n.c.}(q), \mathfrak{p}_{\mathrm{subTS}}(q)$ vary with
$q\in\mathcal{M}_{\mathrm{subTS}}$,  we obtain all the points of $\mathcal{M}^{[r,p]}$. In other words the action of $\mathfrak{p}_{\mathrm{subF}}$
on the Tits-Satake submanifold generates a homeomorphic copy of the latter in the full manifold. Similary for each point $q\in\mathcal{M}_{\mathrm{subTS}}$
considering its orbit under all elements  $\mathfrak{p}_{\mathrm{subF}} \,\in \, \frac{\mathrm{G}_{\mathrm{subF}}}{\mathrm{H}_{\mathrm{subF}}}$  we obtain
a copy of the Grassmannian $\mathcal{F}_{{\mathrm{subTS}}}$, which we call a \emph{Grasmannian subTS leaf}. Although each subTS leaf  is associated with an initial
point $q\in \mathcal{M}_{\mathrm{subTS}}$, the leaf is not the subTits-Satake fiber $\pi^{-1}_{\mathrm{subTS}}(q)$. Indeed the
Grassmmanian leaf  projects in $\mathcal{M}_{\mathrm{subTS}}$ onto a domain $\mathcal{D}(q)\subset \mathcal{M}_{\mathrm{subTS}}$ of dimension
$\mathrm{dim}\left[\mathcal{D}(q)\right]\,=\,r$.
\par
Instead a subTits-Satake fiber $\pi^{-1}_{\mathrm{subTS}}(q)$  is not
compact;  rather,  as I recall in  section \ref{bartolomeus}, it can be defined in terms of a suitable \emph{normal subgroup of the solvable group} $\mathcal{S}_{[r,p]}$ that is metrically equivalent to $\mathcal{M}^{[r,p]}$.
\subsection{The main goal and the conception of the present paper}
Having clarified  the Tits Satake and sub Tits Satake fibration structure of the symmetric manifolds $\mathcal{M}^{[r,p]}$ defined in eq.(\ref{parrybar}) and focusing on the  $r=2$ case, which corresponds to the K\"ahlerian Calabi Vesentini-manifolds 
$\mathcal{M}_{CV}^{[2,p]}$ of eq.(\ref{Cvmanigoldi}), the main goal of the present paper is that of constructing a general typology of convolutional neural network architectures where:
\begin{description}
  \item[A)] The layers of the network are all CV manifolds $\mathcal{M}_{CV}^{[2,p]}$ for different values of $p$, or as I explain in section \ref{bartolomeus} appropriate submanifolds of the latter.
  \item[B)] The $2D$-square lattice $\Lambda_{sq}$ is embedded in the base manifold of the \textbf{sub-TS fibration} of
  all $\mathcal{M}_{CV}^{[2,p]}$ layers.    
\begin{alignat}{8}\label{subbasalto}
  \Lambda_{sq} & \, \stackrel{\iota_{sq}}{\hookrightarrow}\,\, & \mathcal{M}^{CV}_{\mathrm{subTS}} & \, \equiv \, & \frac{\mathrm{SO(2,2)}}{\mathrm{SO(2)\times SO(2)}} \quad\quad & \, \sim \, & \frac{\mathrm{SL(2,\mathbb{R})}}{\mathrm{SO(2)}}\times \frac{\mathrm{SL(2,\mathbb{R})}}{\mathrm{SO(2)}}& \nonumber\\
  \null & \null &\mathcal{M}^{CV}_{\mathrm{subTS}} & \, \subset \, & \mathcal{M}^{CV}_{\mathrm{TS}} \, = \,\frac{\mathrm{SO(2,3)}}{\mathrm{SO(2)\times SO(3)}} & \, \sim \, & \frac{\mathrm{Sp(4,\mathbb{R})}}{\mathrm{U(1) \times SU(2)}}  \quad\quad\quad &  
\end{alignat}
in such a way that the discrete group $\mathrm{G}_{sq}$ of symmetries of the euclidian square lattice can be isomorphically reproduced $\mathrm{G}_{sq} \stackrel{\text{iso}}{\longrightarrow} \Delta_{sq}$ by a discrete subgroup $\Delta_{sq} \subset \mathrm{Sp(4,\mathbb{R})}$  of the isometry group of the Tits Satake submanifold with the additional property that $\Delta_{sq}$ maps the submanifold $\mathcal{M}^{CV}_{\mathrm{subTS}}$ into itself:
\begin{equation}\label{cristobalo}
  \Delta_{sq} \, : \, \mathcal{M}^{CV}_{\mathrm{subTS}} \, \longrightarrow \, \mathcal{M}^{CV}_{\mathrm{subTS}}
\end{equation}
and the elliptic finite subgroup $\Delta^{ell}_{sq} \subset \Delta_{sq}$ is contained in the compact subgroup  $\mathrm{U(1) \times SU(2)} \subset \mathrm{Sp(4,\mathbb{R})}$ of TS isometries.
 \item[C)] Naming
 \begin{equation}\label{cornicione}
 \frac{\mathrm{SL(2,\mathbb{R})}}{\mathrm{SO(2)}}\times \frac{\mathrm{SL(2,\mathbb{R})}}{\mathrm{SO(2)}} \ni q_{n,m} \, = \, \iota_{sq}\left(\{m,n\}\right)
 \end{equation}
the image in $\mathcal{M}^{CV}_{\mathrm{subTS}}$
of the lattice point $\{m,n\}\in \Lambda_{sq}$, the $3D$ pixel $\{r_{n,m},g_{n,m},b_{n,m}\}$ over $\{m,n\}\in \Lambda_{sq}$ is mapped into the sub Tits Satake fiber $\pi_{\mathrm{subTS}}^{-1}(q_{n,m})$ in such a way that in each layer an $\mathrm{SO(3)}$ rotation of the pixels is represented by an isomorphic $p$-dimensional trasformation of the Paint Group 
$\mathrm{SO}\mathrm{(}p\mathrm{)}$. In other words the SO(3) group is embedded into $\mathrm{SO}\mathrm{(}p\mathrm{)}$ as a $p$-dimensional representation.
\item[D)] The convolution operation is of the type (\ref{occolrat}), generalized to
\begin{equation}\label{occolrat2}
\boldsymbol{\hat{f}}_2(q) \, = \, (\boldsymbol{f}_1\star \boldsymbol{h})(q) \, \equiv \,   \sum_{g\in \mathrm{G}} \boldsymbol{g[\mathit{f}}_1](g[q])\, \otimes \, \boldsymbol{h}_1(q) 
 \end{equation}
because now the structural group is the semidirect-product of a discrete group acting on the base-manifold (the square lattice  $\Lambda_{sq}$ embedded in the sub Tits Satake manifold (see eq.\ref{subbasalto}) and of a Lie group ($\mathrm{SO(3)}$) acting on the fibers.
\end{description}
\par
As I  explain in full detail in section \ref{deltandosquare}
the key point in the above list of characteristics of the Tits Satake Convolutional CaHHNs (in the following named \textbf{C-TS CaHNNs}), is point B), namely the isometric embedding of a square lattice $\Lambda_{sq}$ into the common base manifold $\mathcal{M}^{CV}_{\mathrm{subTS}}$ of the whole tower of layers composing the Convolutional Network. It is just this, highly non trivial and  long time sought for, embedding, what allows all the rest of the construction to exist. The appropriate description of such an embedding requires a careful preparation of its algebraic basis and in particular the construction of the spinor realization $\mathrm{Spin(2,5)}$ of the first input layer of the C-TS CaHNN together with the embedding 
$\mathrm{Sp(4,\mathbb{R})} \stackrel{\iota}{\hookrightarrow} \mathrm{Spin(2,5)}$ and the consequent embedding of the respective solvable Lie groups. This is done in section
\ref{vnimanya}. Utilizing the results and the conventions established in section \ref{vnimanya}, I am able, in section \ref{deltandosquare}, to perform the uplift of the discrete subgroup $\Delta_{32,8} \subset \mathrm{Sp(4,\mathbb{Z})}$, firstly determined in \cite{pgtstheory}, to $\mathrm{Spin(2,5)}$
and consequently also its homomorphic image in $\mathrm{SO(2,5)}$. This uplifting is the key instrument to spot the correct isometric embedding of the square lattice inside the basis manifold $\mathcal{M}_{\mathrm{subTS}}^{CV}$ of all the vector bundles of the subTS tower. 
\par
The next basic feature of C-TS CaHNN concerns  point C) of the above list, namely the map from one layer to the next multiple ones. The basic mechanism is the tensor product of representations of spin-$J$ and it is conceptually described in section \ref{torrefaretra}.
\par
On the basis of all such  precisely defined mathematical tools, in section \ref{convoloanozze} I address the next key item D) of the above list, namely the construction of the \textbf{equivariant convolution operator} for this new typology of Convolutional Neural Networks. Instrumental to that, however, is an additional piece of mathematics already outlined 
in \cite{pgtstheory} that I recall and extend in section \ref{bartolomeus}: it concerns the revisitation of the Tits Satake and sub Tits Satake projections from the point of view of the solvable Lie group $\mathcal{S}_{[2,2+p]}$, structure. Indeed given the full solvable group $\mathcal{S}_{[2,2+p]}$, whose associated Cartan-Maurer equations were displayed in eq.(\ref{maurocartus}) I am able to show that the solvable Lie group $\mathcal{S}^{CV}_{\mathrm{subTS}}$ is the quotient of 
$\mathcal{S}_{[2,2+p]}$ with respect to a normal subgroup $\mathcal{N}\mathit{fib}_{\mathrm{subTS}}$ whose elements can be identified with the subTS fibers. Similarly one can say for the TS fibration, as already noted in \cite{pgtstheory}. As noted in \cite{pgtstheory} this solvable Lie group view of the (sub)TS projections is what guided to the spotting of discrete subgroups of $\mathrm{Sp(4,\mathbb{Z})}$ and in particular to that of $\Delta_{32,8}$. In completely aligned way the discretization of the base manifold and the definition of the convolution operation is rooted in such a view of the manifolds constituting the layers ofthe C-TS network.
\par
With a little bit of pride it is particularly rewarding, as the work on the development of the CaHNN project proceeds, to realize that  all the mathematical tools and conceptions, either reviewed or newly introduced in \cite{pgtstheory}, turn out to be indeed essential for the overall geometric reformulation of ML algorithms without point-wise activation functions.
\par
Finally in section \ref{sbrodolando} I first summarize, \textit{post-factum} and in a logical order, all the constructions announced in this introduction and then I illustrate the quite rich
and variegated range of possible architectural schemes for convolutional networks that emerge while applying  the basic new principles explained in the previous sections to the concrete construction of networks devoted to image recognitions of various kinds. I will also stress that what is developed in this paper is not a pure theoretical exercise, rather it is a concrete list of building blocks already computer implemented in an extended Wolfram Mathematica package ready to be interfaced with numerically oriented computer codes like those in Python.
\par
\section{The tower of vector bundles for C-TS CaHNNs}
\label{torrefaretra}
According with the discussion anticipated in the previous section we  can single out, as subset of the TS-universality class of Calabi-Vesentini manifolds (\ref{Cvmanigoldi}), the infinite tower of vector bundles in whose common base manifold $\mathcal{M}_{base}$,  we are able to faithfully encode an euclidian quadratic lattice $\Lambda_{sq}$, whose group of symmetries is a discrete subgroup of the isometry group of $\mathcal{M}_{base}$. The structural group, for all such vector bundles is following one:
\begin{equation}\label{Gstruc}
 \mathrm{G_{struc}} \, = \,\mathrm{ SO(2)} \times \mathrm{G_{gauge}} \quad; \quad \mathrm{G_{gauge}} \, = \, \mathrm{SO(3)}
\end{equation}
and, as standard fiber, it has the linear representation $(2,V_J)$ of $\mathrm{G_{struc}}$ formed by two copies of the carrier space of a spin $J=1,2,\dots$ irreducible representation of the gauge group $\mathrm{G_{gauge}}$, namely the group acting on the three-dimensional feature space of the input layer (the $\mathrm{RGB}$-color vector of an image). Indeed the gauge group is identified with the Paint group: 
\begin{alignat}{8}\label{formaggio}
  &\mathrm{G_{gauge}} &\,  = \, & \mathrm{SO(3)} & \quad = \quad & \mathrm{G_{Paint}}\nonumber\\
\end{alignat}
The base manifold is instead the \textbf{sub Tits Satake}
manifold:
\begin{alignat}{5}\label{caseA} \mathcal{M}_{base} &\, = \,& \mathcal{M}^{CV}_{\mathrm{subTS}} \, \equiv \, \frac{\mathrm{SL(2,\mathbb{R})}}{\mathrm{SO(2)}}\times \frac{\mathrm{SL(2,\mathbb{R})}}{\mathrm{SO(2)}} 
\end{alignat}
so that the total space of each bundle in  the tower is the CV manifold displayed below:
\begin{equation}\label{totcaseA}
  \mathrm{tot\left[\mathbb{E}_J\right]}\, = \, \mathcal{M}^{CV}_{[2,2J+1]} \, = \, \frac{\mathrm{SO(2,3+2J)}}{\mathrm{SO(2)\times SO(3+2J)}} \quad ; \quad J=1,2,\dots,\, \infty
\end{equation}
and the bundle projection  is the \textbf{sub Tits Satake projection}
\begin{alignat}{6}\label{EprojeA}
\null&\null  &\mathrm{\mathbb{E}_J} & \quad \stackrel{\pi_{\mathrm{subTS}}}{\longrightarrow}  \quad &
   \frac{\mathrm{SL(2,\mathbb{R})}}{\mathrm{SO(2)}}\times \frac{\mathrm{SL(2,\mathbb{R})}}{\mathrm{SO(2)}} \quad\quad\quad\quad\quad \quad\quad\,\,\, &\null\nonumber\\
\forall{p}\in \mathrm{\mathbb{E}_J}  &\quad ; \quad &\pi_{\mathrm{subTS}}^{-1}(p)&\quad \sim \quad & (2,V_J)=\text{bifundamental of $\mathrm{G_{struc}}$}\quad\quad &\null
\end{alignat}
\par
The \textbf{base of the tower} (\ref{totcaseA}), \textit{i.e} the lowest lying vector bundle in the sequence corresponding to $J=1$, is the \textbf{Input Layer} and it corresponds to the CV manifold  $\mathcal{M}^{[2,3]}_{CV}$  
\begin{alignat}{6}\label{firtolisko}
\text{tot}\left[\mathbb{E}_{1}\right]&\quad  = \quad &\mathcal{M}^{[2,3]}_{CV} & \quad = \quad &   \frac{\mathrm{SO(2,5)}}{\mathrm{SO(2)\times SO(5)}} 
\end{alignat}
The main point at the root of the whole construction that I expose in the present paper is that there exists a  canonical injection map:
\begin{equation}\label{frollino}
  \mathbb{E}_{1} \, \longrightarrow \, \mathbb{E}_{J} \, = \, \mathcal{M}_{CV}^{[2,{2J+1}]} \, \equiv \, 
  \frac{\mathrm{SO(2,3+2J)}}{\mathrm{SO(2)\times SO(3+2 J)}}
\end{equation}
where the standard fiber $\mathbb{F}_{[2,2J+1]}$ is regarded as a pair of carrier spaces of the irreducible representation of spin $J$ of the $\mathrm{SO(3)}=\mathrm{G_{gauge}}$ factor in the structural group $\mathrm{G_{struc}}$ of $\mathbb{E}_1$ (see eq.(\ref{formaggio})). This is always possible since the matrices of the $J$-representation are orthogonal, which implies that we always have a faithful embedding:
\begin{equation}\label{carnevaledipavone}
  \mathrm{SO(3)}\, \hookrightarrow \, \mathrm{SO(2J+1)}
\end{equation}
\par
The base of the tower (\ref{firtolisko}) corresponds, as I already anticipated, to the first layer of  the convolutional neural network,  while all the other vector bundles $\mathrm{\mathbb{E} _J}$ are the possible subsequent layers. 
\par
In \cite{pgtstheory}, inspired by the solvable Lie group structure of the Tits Satake manifold (see section \ref{deltandosquare}), the infinite discrete subgroup
$\Delta_{32,8}\subset \mathrm{Sp(4,\mathbb{Z})}$ was derived which, as we are going to see, provides the algebraic basis for the embedding of a square two-dimensional lattice into the Tits Satake submanifold, via the universal covering of the latter.
\par
The appropriate way to discuss such an embedding relies on considering first the universal covering group of the Calabi Vesentini group $\mathrm{SO(2,5)}$, namely its spinor representation $\mathrm{Spin(2,5)}$, of which the spinor representation of $\mathrm{SO(2,3)}$, \textit{i.e.} $\mathrm{Sp(4,\mathbb{R})}$ is a well-embedded subgroup. Therefore in the subsequent sections we construct all the relevant algebraic items related with the above described setup in the case $\mathbb{E}_{1}$,
namely in the case where $\mathrm{tot}\left[{\mathbb{E}}_{1}\right] = \frac{\mathrm{SO(2,5)}}{\mathrm{SO(2)\times SO(5)}}$.  As
as I show later the coordinates $w_{5,i}$ or $w_{6,i}$ can always be set to zero with an appropriate $\mathrm{SO(3)}$ gauge transformation, in every point of the lattice.
\par
In conclusion the logic behind the following sections is encoded in the following chain of embeddings:
\begin{equation}\label{catenina}
\Delta_{32,8}\subset \mathrm{Sp(4,\mathbb{Z})}\subset\mathrm{Sp(4,\mathbb{R})}\subset
\mathrm{Spin(2,5)}
\end{equation}
\section{Algebraic analysis and construction of the 
$\frac{\mathrm{SO(2,5)}}{\mathrm{SO(2)\times SO(5)}}$ Input Layer and of its TS and subTS submanifolds }
\label{vnimanya}
In this section I recall and reorganize all the algebraic and geometrical aspects inherent the Tits Satake manifold:
\begin{equation}\label{TSmanif}
  \mathcal{M}^{CV}_{\mathrm{TS}} \, = \, \frac{\mathrm{SO(2,3)}}{\mathrm{SO(2)\times SO(3)}}
\end{equation}
and its sub Tits Satake submanifold
\begin{equation}\label{subTSmanif}
  \mathcal{M}^{CV}_{\mathrm{subTS}} \, = \, \frac{\mathrm{SL(2,\mathbb{R})}}{\mathrm{SO(2)}}\times \frac{\mathrm{SL(2,\mathbb{R})}}{\mathrm{SO(2)}}
  \subset \,\mathcal{M}^{CV}_{\mathrm{TS}}
\end{equation}
together with their embedding into the Input Layer 
\begin{equation}\label{inputtolaio}
  \mathrm{IL}\, \equiv \, \frac{\mathrm{SO(2,5)}}{\mathrm{SO(2)\times SO(5)}}
\end{equation}
In subsection \ref{bartolomeus} I study the 
subTS fibration of the solvable groups.
\subsection{The fundamental vector representation of the Tits Satake subalgebra $\so(2,3)$}
\label{tittosatako23algvec}
The Tits Satake subalgebra $\so(2,3)\subset \so(2,5)$ can be presented  in its fundamental 5-dimensional representation. We introduce a generic element of the algebra by means of the following $5\times 5$ matrix
\begin{eqnarray}\label{vecrep23}
  \so(2,3) \ni X_v^{[2,3]} & \, = \, & \left(
\begin{array}{ccccc}
 \frac{k_1}{\sqrt{2}} & \frac{h_1}{2}+\frac{k_3}{2} & \frac{h_3}{2}+\frac{k_5}{2} &
   \frac{h_2}{2}+\frac{k_4}{2} & 0 \\
 \frac{k_3}{2}-\frac{h_1}{2} & \frac{k_2}{\sqrt{2}} & \frac{h_4}{2}+\frac{k_6}{2} &
   0 & -\frac{h_2}{2}-\frac{k_4}{2} \\
 \frac{k_5}{2}-\frac{h_3}{2} & \frac{k_6}{2}-\frac{h_4}{2} & 0 &
   -\frac{h_4}{2}-\frac{k_6}{2} & -\frac{h_3}{2}-\frac{k_5}{2} \\
 \frac{k_4}{2}-\frac{h_2}{2} & 0 & \frac{h_4}{2}-\frac{k_6}{2} &
   -\frac{k_2}{\sqrt{2}} & -\frac{h_1}{2}-\frac{k_3}{2} \\
 0 & \frac{h_2}{2}-\frac{k_4}{2} & \frac{h_3}{2}-\frac{k_5}{2} &
   \frac{h_1}{2}-\frac{k_3}{2} & -\frac{k_1}{\sqrt{2}} \\
\end{array}
\right)
\end{eqnarray}
and the coefficients of the parameters $k_a$, $a=1,\dots,6$ in the matrix (\ref{vecrep23}) constitute the $K^a$ generators spanning the vector space $\mathbb{K}_{[2,3]}$ in the orthogonal decomposition:
\begin{eqnarray}\label{fracastoldo23}
  \so(2,3) & = & \mathbb{H}_{[2,3]} \oplus \mathbb{K}_{[2,3]} \nonumber\\
 \nonumber\\ 
 \left[\mathbb{H}_{[2,3]}\, ,\,\mathbb{H}_{[2,3]} \right]&\subset & \mathbb{H}_{[2,3]} \quad ; \quad 
 \left[\mathbb{H}_{[2,3]}\, ,\,\mathbb{K}_{[2,3]} \right]\, \subset \, \mathbb{K}_{[2,3]} \quad ; \quad 
 \left[\mathbb{K}_{[2,3]}\, ,\,\mathbb{K}_{[2,3]} \right]\,\subset \, \mathbb{H}_{[2,3]} 
\end{eqnarray}
while the coefficients of the parameters $h_i$ ($i=1,\dots,4$) in the same matrix are the generators spanning the maximal compact subalgebra:
\begin{eqnarray}
\label{burrito23}
 \mathbb{H}_{[2,3]} & \equiv & \underbrace{\so(2)}_{=\,\so(2)_K} \oplus \underbrace{\so(3)}_{\mathbb{H}^\prime_{[2,3]}}
\end{eqnarray}
The  generators obtained in the above described way form a complete basis for the $\so(2,3)$ Lie algebra and are named $J^{A}_{[2,3]v}$ ($A=1,\dots,10$). They  are ordered as follows\footnote{In the underlying MATHEMATICA codes the array of $5\times 5$ matrices $J^{A}_{[2,3]v}$ are named \textbf{vecAlg23}}:
\begin{equation}\label{geioni23}
  J^A_{[2,3]v} \, = \, \left\{K^1,K^2,\dots,K^{6},H^{1},H^2,\dots, H^{4}\right\}
\end{equation}
Furthermore, just as above, we can define the precisely normalized  solvable Lie algebra generators in the 5-dimensional vector fundamental representation as the coefficients of $s_\alpha$ ($\alpha=1,\dots,6$) in the following matrix:
\begin{equation}\label{TSO23v}
 Solv_{[2,3]v}\,  \ni\,  X \, = \, \left(
\begin{array}{ccccc}
 s_1 & \sqrt{2} s_3 & \sqrt{2} s_5 & \sqrt{2} s_4 & 0 \\
 0 & s_2 & \sqrt{2} s_6 & 0 & -\sqrt{2} s_4 \\
 0 & 0 & 0 & -\sqrt{2} s_6 & -\sqrt{2} s_5 \\
 0 & 0 & 0 & -s_2 & -\sqrt{2} s_3 \\
 0 & 0 & 0 & 0 & -s_1 \\
\end{array}
\right)\, =\,\sum^{6}_{\alpha=1} \,s_\alpha \, T^\alpha_{[2,3]}
\end{equation}
The $1$-forms dual to $T^\alpha_{[2,3]}$ close the Lie algebra 
(\ref{maurocartus}) with $p=1$\footnote{In the underlying MATHEMATICA code the array of generators $T^\alpha_{[2,3]}$ is named \textbf{TSO23v}} .
\subsubsection{The solvable coset representative of $\mathcal{M}^{CV}_{TS}$ in the vector representation}
Given the solvable Lie algebra basis,
we introduce the standard solvable coordinates associated with the $T^\alpha_{[2,3]}$ generators:
\begin{equation}\label{kronosprogramma}
  \mathbf{u} \, = \, \left\{u_1,u_2,u_3,u_4,u_{5},w_{6}\right\} 
\end{equation}
and we introduce the solvable coset representative in the vector representation of $\mathrm{SO(2,3)}$ by setting:
\begin{equation}\label{Lv23}
  \mathbb{L}_{2,3|v}(\mathbf{u})\, = \, \underbrace{\exp\left[u_3\,T^3_{[2,6]}+u_4\,T^4_{[2,3]}+u_{5} \,T^{5}_{[2,3]}\right]}_{\text{exp. max. ab. ideal}}\cdot\underbrace{\exp\left[u_1\,T^1_{[2,3]}+
  u_2\,T^2_{[2,3]}\right]}_{\text{exp of n.c. Cartan subalg.}}\cdot\exp\left[u_{6} \,T^{6}_{[2,3]}\right]
\end{equation}
The explicit matrix form of the coset representative (\ref{Lv23}) is the following one:
\begin{eqnarray}
\label{arcangelogabriele}
\mathbb{L}_{2,3|v}(\mathbf{u}) & = &  \left(
\begin{array}{ccccc}
 e^{u_1} & \sqrt{2} e^{u_2} u_3 & \sqrt{2} u_5+2 e^{u_2} u_3 u_6 & -\sqrt{2}
   e^{u_2} u_3 u_6^2-2 u_5 u_6+\sqrt{2} e^{-u_2} u_4 & -e^{-u_1} \left(u_5^2+2 u_3
   u_4\right) \\
 0 & e^{u_2} & \sqrt{2} e^{u_2} u_6 & -e^{u_2} u_6^2 & -\sqrt{2} e^{-u_1} u_4 \\
 0 & 0 & 1 & -\sqrt{2} u_6 & -\sqrt{2} e^{-u_1} u_5 \\
 0 & 0 & 0 & e^{-u_2} & -\sqrt{2} e^{-u_1} u_3 \\
 0 & 0 & 0 & 0 & e^{-u_1} \\
\end{array}
\right)\nonumber\\
\end{eqnarray}
\subsection{The spinor representation $\mathrm{Spin(2,3)}\sim \mathrm{Sp(4,\mathbb{R})}$ of $\mathrm{SO(2,3)}$}
\label{spin23idsp4}
The discrete group that we need for our constructions was derived in \cite{pgtstheory} as a subgroup of $\mathrm{Sp(4,\mathbb{Z})} \subset \mathrm{Sp(4,\mathbb{R})}$, hence we need to consider the spinor representation $\mathrm{Spin(2,3)}$ of the Tits-Satake subgroup $\mathrm{SO(2,3)}$ and then carefully embed it  in the spin-group $\mathrm{Spin(2,5)}$  according with the interpretation  of the $\mathrm{SO(3)}$ \textit{gauge-group} as the Paint group $\mathrm{G_{Paint}}$.
In this way we will find the precise embedding of the discrete group $\Delta_{32|8}$ into $\mathrm{Spin(2,5)}$  and a fortiori we will be enabled to homomorphically map $\Delta_{32|8}$ into $\mathrm{SO(2,3)}$. 
\par
In order to construct the desired spinor representation we need the gamma matrices (already presented in \cite{pgtstheory} and recalled here for completeness and reader's convenience). 
\par
With respect to the triangular basis $\eta_t$ metric tensor:
\begin{equation}\label{eta23}
  \eta^{[2,3]}_t \ = \, \left(
                  \begin{array}{ccccc}
                    0 & 0 & 0 & 0 & 1 \\
                    0 & 0 & 0 & 1 & 0 \\
                    0 & 0 & 1 & 0 & 0 \\
                    0 & 1 & 0 & 0 & 0 \\
                    1 & 0 & 0 & 0 & 0 \\
                  \end{array}
                \right)
\end{equation}
a convenient, fully real representation of the Clifford algebra:
\begin{equation}\label{cronicagamma}
  \left\{\Gamma^a\, ,\, \Gamma^b\right\} \, = \, 2 \, \eta_t^{a,b}
\end{equation}
is provided by the the following $4\times 4$-matrices:
\begin{alignat}{5}\label{gammoidi1}
  \Gamma^1 & =& \left(
\begin{array}{cccc}
 0 & 0 & 0 & \sqrt{2} \\
 0 & 0 & -\sqrt{2} & 0 \\
 0 & 0 & 0 & 0 \\
 0 & 0 & 0 & 0 \\
\end{array}
\right) & \quad ; \quad & \Gamma^2 & =& \left(
\begin{array}{cccc}
 0 & \sqrt{2} & 0 & 0 \\
 0 & 0 & 0 & 0 \\
 0 & 0 & 0 & 0 \\
 0 & 0 & \sqrt{2} & 0 \\
\end{array}
\right) \\
  \Gamma^3 & = & \left(
\begin{array}{cccc}
 1 & 0 & 0 & 0 \\
 0 & -1 & 0 & 0 \\
 0 & 0 & 1 & 0 \\
 0 & 0 & 0 & -1 \\
\end{array}
\right) & \quad ; \quad & \Gamma^4 & =& \left(
\begin{array}{cccc}
 0 & 0 & 0 & 0 \\
 \sqrt{2} & 0 & 0 & 0 \\
 0 & 0 & 0 & \sqrt{2} \\
 0 & 0 & 0 & 0 \\
\end{array}
\right) \\
  \Gamma^5 & =& \left(
\begin{array}{cccc}
 0 & 0 & 0 & 0 \\
 0 & 0 & 0 & 0 \\
 0 & -\sqrt{2} & 0 & 0 \\
 \sqrt{2} & 0 & 0 & 0 \\
\end{array}
\right) & \quad ; \quad & \null & \null& \null \\
\end{alignat}
that are the same utilized in \cite{pgtstheory}. In terms of the gamma matrices a basis of generators for the $\so(2,3)\simeq\sym(4,\mathbb{R})$ Lie algebra is provided by the following $10$ matrices:
\begin{equation}\label{commnitau}
  \tau^{a,b} \quad \text{with $a>b$} \quad ; \quad \tau^{a,b} \, \equiv \, \ft{1}{4} \left[\Gamma^a \, , \, \Gamma^b \right]
\end{equation}
but we need those linear combinations of the above that are in one-to-one correspondence with the generators of $J^A_{[2,3]}$ of eq.(\ref{geioni23}) and close the Lie algebra with the very same structure constants. In the Mathematica Code standing behind all calculations dealt with in the present paper, as in the other papers of this Project \cite{tassellandum,geotermico,secondtemperature,terzatemperatura}, and named \textbf{CVPlatform.nb}, I have developed a special routine\footnote{The routine is named \textbf{spinalignement} and requires the following inputs:
\begin{enumerate}
  \item $r$ the dimension of a (pseudo) orthogonal Lie algebra $\mathrm{SO(r)}$,
  \item $n$ the dimension of the spinor representation,
  \item $\eta$ the invariant metric defining the pseudo orthogonal Lie algebra,
  \item $Ga$ a set of appropriate gamma matrices for the chosen Lie algebra and chosen $\eta$ 2-tensor,
  \item $Cm$, the charge conjugation matrix,
  \item \textbf{vecAlg} an ordered set of orthonormalized (with respect to the trace) 
generators of the chosen algebra in the vector representation
\end{enumerate}
The output is \textbf{spinAlg} which is a set of spinor generators enumerated in the same order as the vecAlg ones and satisfying the Lie algebra commutation relations with exactly identical structure constants.}
to align the spinor representation of pseudo-orthogonal Lie algebras with their vector one. The catch of the method is based on the homomorphism  of the  spin group $\mathrm{Spin(2,2+p)}$ into pseudo orthogonal group $\mathrm{SO(2,2+p)}$ that we can write as follows\footnote{In the underline Mathematica Codes, special subsection \textit{The CV convolutional Network routines} of the NoteBook \textbf{CVPlatformxx.nb}, there is a special module \textbf{symtorth23p[X]} that transforms any $4\times 4$ matrix $\mathbf{X}$, of the Lie algebra or group Spin(2,3) into its $5\times 5$ equivalent in the vector SO(2,3) representation.}:
\begin{eqnarray}\label{frignone}
  \mathcal{O} & : & \mathrm{Spin(2,2+p)} \, \longrightarrow \, \mathrm{SO(2,2+p)} \nonumber\\
\forall S\in \mathrm{Spin(2,2+p)} & : & \mathcal{O}_{ab}(S) \equiv \frac{1}{\mathrm{ds}} \, \text{Tr}\left[\Gamma_a\cdot S\cdot \Gamma_b\cdot S^{-1}\right] \in \mathrm{SO(2,2+p)}\nonumber\\
\mathrm{ds} &=& \text{dimension of the Gamma matrices $\Gamma^a$}
\end{eqnarray}
Using such a routine I was able to derive the corresponding basis of generators $J^A_{[2,3]s}$ that can be read-off from the following $4\times 4$ matrix
\begin{eqnarray}\label{spin23s}
 \mathrm{spin}_{[2,3]s}\equiv\sym(4,\mathbb{R})\,  \ni\,  X & = & \left(
\begin{array}{cc||cc}
 \frac{k_1}{2 \sqrt{2}}+\frac{k_2}{2 \sqrt{2}} & -\frac{h_4}{2
   \sqrt{2}}-\frac{k_6}{2 \sqrt{2}} & \frac{h_2}{2}+\frac{k_4}{2} & -\frac{h_3}{2
   \sqrt{2}}-\frac{k_5}{2 \sqrt{2}} \\
 \frac{h_4}{2 \sqrt{2}}-\frac{k_6}{2 \sqrt{2}} & \frac{k_1}{2
   \sqrt{2}}-\frac{k_2}{2 \sqrt{2}} & -\frac{h_3}{2 \sqrt{2}}-\frac{k_5}{2
   \sqrt{2}} & -\frac{h_1}{2}-\frac{k_3}{2} \\
   \hline \hline 
 \frac{k_4}{2}-\frac{h_2}{2} & \frac{h_3}{2 \sqrt{2}}-\frac{k_5}{2 \sqrt{2}} &
   -\frac{k_1}{2 \sqrt{2}}-\frac{k_2}{2 \sqrt{2}} & \frac{k_6}{2
   \sqrt{2}}-\frac{h_4}{2 \sqrt{2}} \\
 \frac{h_3}{2 \sqrt{2}}-\frac{k_5}{2 \sqrt{2}} & \frac{h_1}{2}-\frac{k_3}{2} &
   \frac{h_4}{2 \sqrt{2}}+\frac{k_6}{2 \sqrt{2}} & \frac{k_2}{2
   \sqrt{2}}-\frac{k_1}{2 \sqrt{2}} \\
\end{array}
\right)\nonumber\\
&\equiv&\left(\begin{array}{c||c}
A(k,h) &B(k,h)\\
   \hline \hline 
   C(k,h) & D(k,h)\\
   \end{array}\right)
\end{eqnarray}
with the usual method of identifying the generators with the coefficients of the parameters. The algebra is symplectic since
$X$, as given in eq.(\ref{spin23s}), satisfies the condition:
\begin{equation}\label{provola}
  X^T\, \mathbb{C}_s\,+\, \mathbb{C}_s \,X \, = \, 0 
\end{equation}
where:
\begin{equation}\label{chargio1}
\mathbb{C}_s =\left(
\begin{array}{c||c}
\mathbf{0}_{2\times 2} &\mathbf{1}_{2\times 2}\\
\hline \hline 
-\mathbf{1}_{2\times 2} & \mathbf{0}_{2\times 2}\\
\end{array}
\right)
\end{equation}
That in eq.(\ref{chargio1}) is the charge conjugation matrix for the chosen gamma matrices and it  is identical with the canonical symplectic invariant matrix.
\subsubsection{The spinor preimage $Solv_{[2,3]s}$ of the solvable Lie algebra $Solv_{[2,3]v}$}
By means of the already quoted routine I could easily determine the preimage $Solv_{[2,3]s}$ of the solvable Lie algebra $Solv_{[2,3]s}$ defined by the matrix in eq.(\ref{TSO23v}). We have: 
\begin{equation}\label{TSO23v}
 Solv_{[2,3]s}\,  \ni\,  X \, = \, \left(
\begin{array}{cccc}
 \frac{s_1}{2}+\frac{s_2}{2} & -s_6 & \sqrt{2} s_4 & -s_5 \\
 0 & \frac{s_1}{2}-\frac{s_2}{2} & -s_5 & -\sqrt{2} s_3 \\
 0 & 0 & -\frac{s_1}{2}-\frac{s_2}{2} & 0 \\
 0 & 0 & s_6 & \frac{s_2}{2}-\frac{s_1}{2} \\
\end{array}
\right)\, =\,\sum^{6}_{\alpha=1} \,s_\alpha \, T^\alpha_{[2,3]s}
\end{equation}
\subsubsection{The solvable coset representative of $\mathcal{M}_{TS}^{CV}$ in the spinor representation}
\label{TSspinsecta}
Finally, using the spinor analogue of equation of eq.(\ref{Lv23}), namely:
\begin{equation}\label{Ls23}
  \mathbb{L}_{2,3|s}(\mathbf{u})\, = \, \underbrace{\exp\left[u_3\,T^3_{[2,6]s}+u_4\,T^4_{[2,3]s}+u_{5} \,T^{5}_{[2,3]s}\right]}_{\text{exp. max. ab. ideal}}\cdot\underbrace{\exp\left[u_1\,T^1_{[2,3]s}+
  u_2\,T^2_{[2,3]s}\right]}_{\text{exp of n.c. Cartan subalg.}}\cdot\exp\left[u_{6} \,T^{6}_{[2,3]s}\right]
\end{equation}
we obtain:
\begin{equation}\label{LL23ss}
  \mathbb{L}_{2,3|s}(\mathbf{u})\, = \,\left(
\begin{array}{cccc}
 e^{\frac{1}{2} \left(u_1+u_2\right)} & -e^{\frac{1}{2} \left(u_1+u_2\right)} u_6 &
   e^{\frac{1}{2} \left(-u_1-u_2\right)} \left(\sqrt{2} u_4-e^{u_2} u_5 u_6\right)
   & -e^{\frac{1}{2} \left(u_2-u_1\right)} u_5 \\
 0 & e^{\frac{1}{2} \left(u_1-u_2\right)} & -e^{\frac{1}{2} \left(-u_1-u_2\right)}
   \left(u_5+\sqrt{2} e^{u_2} u_3 u_6\right) & -\sqrt{2} e^{\frac{1}{2}
   \left(u_2-u_1\right)} u_3 \\
 0 & 0 & e^{\frac{1}{2} \left(-u_1-u_2\right)} & 0 \\
 0 & 0 & e^{\frac{1}{2} \left(u_2-u_1\right)} u_6 & e^{\frac{1}{2}
   \left(u_2-u_1\right)} \\
\end{array}
\right)
\end{equation}
and utilizing the definition (\ref{frignone}) of the homomorphism we verify that indeed
\begin{equation}\label{omomangio}
  \mathcal{O}\left[\mathbb{L}_{2,3|s}(\mathbf{u})\right] \, = \,
  \mathbb{L}_{2,3|v}(\mathbf{u})
\end{equation}
as it should be.
\subsection{The solvable parameterization of the Siegel half
upper plane}
\label{siegello}
The \emph{Siegel upper complex plane} of degree (or genus) $g$ is the generalization to higher dimensions of the Lobachevsky-Poincar\'e
hyperbolic plane\footnote{In this subsection we follow closely sections 7.2.5 and 8.1 of the foundational paper \cite{pgtstheory}}.
Just as the standard hyperbolic plane with Poincar\'e metric is a complex analytic realization of a maximally split
symmetric space, namely $\mathrm{SL(2,\mathbb{R})/SO(2)}$, in the same way, the upper Siegel plane of degree $g$ is the complex analytic
realization of the symmetric space
\begin{equation}\label{siegelsymspac}
  \mathcal{M}_{Siegel} \, = \, \frac{\Sp\mathrm{(2\,g, \mathbb{R})}}{\mathrm{S[U(1)\times U(g)]}}.
\end{equation}
The key observation is that, just in the same way as the \emph{fractional linear transformation}
\begin{equation}\label{fraclin}
  z \, \rightarrow \, \tilde{z} \, \equiv \, \frac{a \,z +b }{c\, z + d } \quad ; \quad \left(
  \begin{array}{cc}
     a & b \\
     c & d \\
     \end{array}
 \right) \, \in \, \mathrm{PSL(2,\mathbb{R})}
\end{equation}
maps complex numbers $z$ with strictly positive imaginary part into complex numbers $\tilde{z}$ with the same property, \emph{the fractional
linear matrix transformation}
\begin{equation}\label{fraclinmat}
  Z_{g\times g} \, \rightarrow \, \tilde{Z}_{g\times g} \, \equiv \, (A_{g\times g} \,Z_{g\times g}
  +B_{g\times g} )\cdot(C_{g\times g}\,Z_{g\times g} + D_{g\times g})^{-1} \quad ; \quad \left(
  \begin{array}{c|c}
   A_{g\times g} & B_{g\times g} \\
   \hline
   C_{g\times g} &  D_{g\times g} \\
   \end{array}
\right) \, \in \, \Sp(2\,g,\mathbb{R})
\end{equation}
maps \emph{complex symmetric matrices}
\begin{equation}\label{Zetone}
  Z_{g\times g} \, = \,  X_{g\times g} \, + \, \mathit{i} \, Y_{g\times g} \quad ; \quad  Z_{g\times g}^T \, = \,  Z_{g\times g},
\end{equation}
whose imaginary part $Y_{g\times g}$ is positive definite (namely has strictly positive eigenvalues),  into \emph{complex symmetric matrices}
$\tilde{Z}_{g\times g}$ with the same property. The relations among the $g \times g$ blocks
\begin{equation}\label{blocrela}
  A^T \, C \, = \, C^T \, A \quad ; \quad B^T \, D \, = \, D^T \, B \quad ; \quad A^T D\, - \, C^T \, B \, = \, \mathbf{1 },
\end{equation}
following from the very definition of the $\Sp(2\,g,\mathbb{R})$ group, are instrumental in the lengthy yet straightforward proof of what was
stated above.
\par
The number of real components of $Z_{g\times g}$ exactly matches the dimension of the \emph{maximally split symmetric space} defined in
eq.~(\ref{siegelsymspac}), so that the upper Siegel plane is its holomorphic realization. Furthermore the choice of the Borel solvable
subgroup inside $\Sp(2\,g,\mathbb{R})$ provides a convenient parameterization of the matrix $Z_{g\times g}$. Indeed this   is the orbit under
the fractional linear action of the Borel subgroup of the special matrix $Z_0 \, = \,\mathit{i} \, \mathbf{1}_{g\times g}$.
\par
Applying this idea to our case $g=r=2$  and utilizing the parameterization of the Borel solvable subgroup provided in
eq.~(\ref{LL23ss}), we obtain
\begin{eqnarray}\label{muradilegno}
  Z & = & \, X \, + \, \mathit{i} \, Y \nonumber\\
  X & = & \left(
\begin{array}{cc}
 \sqrt{2} u_4 & -u_5 \\
 -u_5 & -\sqrt{2} u_3 \\
\end{array}
\right) \nonumber\\
  Y & = & \left(
\begin{array}{cc}
 e^{u_1+u_2} u_6^2+e^{u_1+u_2} & -e^{u_1} u_6 \\
 -e^{u_1} u_6 & e^{u_1-u_2} \\
\end{array}
\right).
\end{eqnarray}
More generally parameterizing the complex matrix $Z$ with three complex numbers as follows:
\begin{equation}\label{zetone}
  Z \, = \,\left(
\begin{array}{cc}
 z & \omega  \\
 \omega  & \zeta  \\
\end{array}
\right) \quad ; \quad z,\omega,\zeta \in \mathbb{C},
\end{equation}
we obtain the identifications:
\begin{eqnarray}
\label{zetgreczetom}
  z &=& \sqrt{2} u_4+i e^{u_1+u_2} \left(u_6^2+1\right) \nonumber \\
  \zeta &=& -\sqrt{2} u_3+i e^{u_1-u_2} \nonumber\\
  \omega &=& -u_5-i e^{u_1} u_6 
\end{eqnarray}
The above equation is very important for  what is coming next in my construction. Indeed when $Z$ is diagonal, i.e.~when $\omega = 0$ which implies $u_5=u_6=0$, the two remaining complex entries $z,\zeta$ represent the
coordinates of two hyperbolic upper planes. The continuous subgroup $\Gamma_{\mathrm{cont}} \subset \mathrm{Sp(4,\mathbb{R})}$ which respects diagonality, namely the condition $\omega =0$, is:
\begin{equation}\label{gammaconte}
  \Gamma_{\mathrm{cont}} \, = \, \mathrm{SL(2,\mathbb{R})} \times \mathrm{SL(2,\mathbb{R}) } \subset \mathrm{Sp(4,\mathbb{R})}
\end{equation}
Altogether this means that the four coordinates $u_1,u_2,u_3,u_4$ parameterize the sub Tits Satake submanifold 
$\mathcal{M}^{CV}_{\mathrm{subTS}} \subset \mathcal{M}^{CV}_{\mathrm{TS}}$ that indeed is:
\begin{equation}\label{ferramenta}
  \mathcal{M}^{CV}_{\mathrm{subTS}} \, = \, \frac{\mathrm{SL(2,\mathbb{R})}}{\mathrm{SO(2)}}\mid_I\times \frac{\mathrm{SL(2,\mathbb{R})}}{\mathrm{SO(2)}}\mid_{II}
\end{equation}
and that $\omega = 0$ ($u_5=u_6=0$) is the immersion equation of the subTS manifold into the TS manifold.
\subsubsection{An anticipation of $\Delta_{32,8}$}
Just above we mentioned the \textit{continuous group} that maps the image of the \textit{sub Tits Satake projection} into itself. The adjective continuous was very important since, if we suppress it, the answer is different. The subgroup $\Gamma\subset \mathrm{Sp(4,\mathbb{R})} $ that maps $\mathcal{M}^{CV}_{\mathrm{subTS}}$ into itself is the semidirect product of $\Gamma_{\mathrm{cont}}$  displayed in 
eq.(\ref{gammaconte}) with a discrete elliptic subgroup:
\begin{equation}\label{delta32}
  \mathfrak{P}_{32} \subset \Delta_{32,8} \subset \mathrm{Sp(4,\mathbb{Z})} \subset \mathrm{Sp(4,\mathbb{Z})}
\end{equation}
which we analyse in section \ref{deltandosquare}.
\subsection{The $\mathrm{Spin(2,5)}$ covering group of $\mathrm{SO(2,5)}$ and the immersion of $\mathrm{Sp(4,\mathbb{R})}$ into it}
In the long and articulated appendix \ref{todo25costruction} and in its various subsections I present the full fledged construction of the $\so(2,5)$ Lie algebra in the same normalizations and conventions of all the previous papers dealing with CV manifolds \cite{secondtemperature,terzatemperatura,homononsymmetric} and after introducing a well-adapted basis of gamma-matrices $\Gamma \mathrm{H}$ (sect.\ref{spin25secta}, eq.s (\ref{gammacche}), I introduce the basis of $8\times 8$ spinor generators $J^A_{[2,5]s}$\footnote{in the underlying MATHEMATICA codes they are named \textbf{spinAlg25}}, aligned with the basis of $7\times 7$ vector generators $J^A_{[2,5]v}$\footnote{in the underlying MATHEMATICA codes they are named \textbf{vecAlg25}} and the aligned bases
of solvable Lie algebra generators, respectively vectorial $T^\alpha_{[2,5]v}$\footnote{in the underlying MATHEMATICA codes they are named \textbf{TSO25v}} and spinorial $T^\alpha_{[2,5]s}$\footnote{in the underlying MATHEMATICA codes they are named \textbf{TSO25s}}.
\par
Utilizing these tools and choosing the same conventions for the exponential map $\Sigma$ from Lie Algebra to solvable Lie group used in previous papers \cite{secondtemperature,terzatemperatura,homononsymmetric}, namely:
\begin{eqnarray}\label{carbonatodipugno}
  \Sigma & : & Solv_{[2,2+p]} \, \stackrel{\Sigma}{\longrightarrow} \, \mathcal{S}_{[2,2+p]}\nonumber\\
  \Sigma\left[\sum_{\alpha=1}^{4+2p} w_\alpha T^{\alpha}_{[2,p]}\right] &\equiv&\underbrace{\exp\left[w_3\,T^3_{[2,p]}+w_4\,T^4_{[2,p]}+\sum_{i=1}^p w_{5,i} \,T^{5,i}_{[2,p]}\right]}_{\text{exp. max. ab. ideal}}\cdot\underbrace{\exp\left[w_1\,T^1_{[2,p]}+
  w_2\,T^2_{[2,p]}\right]}_{\text{exp of n.c. Cartan subalg.}}\cdot\exp\left[\sum_{i=1}^3 w_{6,i} \,T^{6,i}_{[2,5]}\right]\nonumber\\
\end{eqnarray}
we obtain the solvable coset representative $\mathbb{L}_{[2,5]v}(\mathbf{w})$ in the vector representation and $\mathbb{L}_{[2,5]s}(\mathbf{w})$ in the spinor representation, respectively displayed in  eq. (\ref{arcangelo}) and in eqs(\ref{Ls25blocchi}\ref{fibrillato2}).
\par
Consider now the solvable coset representative $\mathbb{L}_{[2,5]s}(\mathbf{w})$ as defined in the above quoted equations of appendix \ref{todo25costruction} and perform the TS projection in the following form:
\begin{equation}\label{TSproiettattus}
  \text{TSproj} \quad = \quad \left\{ \begin{array}{ccc}
                                        w_{5,i\to1,3} & \to & 0 \\
                                        w_{6,i\to1,3} & \to & 0 \\
                                        w_3 & \to & 2\, u_3 \\
                                        w_4 & \to & 2\, u_4 \\
                                        w_{5,2} & \to & 2\, u_5 \\
                                        w_{6,2} & \to & 2\, u_6 \\
                                        w_1 & \to &  u_1 \\
                                        w_2 & \to &  u_2 \\
                                      \end{array}\right.
\end{equation}
we obtain:
\begin{eqnarray}
  \mathbb{L}_{[2,5]s}\left(\mathbf{w}\stackrel{\pi_{TS}}{\to}\mathbf{u}\right) &=& \left(
           \begin{array}{cc}
             \mathbb{L}_{sp4}(\mathbf{u}) & \mathbf{0}_{4\times 4} \\
             \mathbf{0}_{4\times 4} & \mathbb{L}_{sp4}(\mathbf{u}) \\
           \end{array}
         \right)\nonumber\\
  \mathbb{L}_{sp4}(\mathbf{u}) &=& \left(
\begin{array}{cc|cc}
 e^{\frac{1}{2} \left(u_1+u_2\right)} & -e^{\frac{1}{2} \left(u_1+u_2\right)} u_6 &
   e^{\frac{1}{2} \left(-u_1-u_2\right)} \left(\sqrt{2} u_4-e^{u_2} u_5 u_6\right)
   & -e^{\frac{1}{2} \left(u_2-u_1\right)} u_5 \\
 0 & e^{\frac{1}{2} \left(u_1-u_2\right)} & -e^{\frac{1}{2} \left(-u_1-u_2\right)}
   \left(u_5+\sqrt{2} e^{u_2} u_3 u_6\right) & -\sqrt{2} e^{\frac{1}{2}
   \left(u_2-u_1\right)} u_3 \\
   \hline
 0 & 0 & e^{\frac{1}{2} \left(-u_1-u_2\right)} & 0 \\
 0 & 0 & e^{\frac{1}{2} \left(u_2-u_1\right)} u_6 & e^{\frac{1}{2}
   \left(u_2-u_1\right)} \\
\end{array}
\right) \nonumber\\
\end{eqnarray}
where $\mathbb{L}_{sp4}(\mathbf{u}) \in \mathrm{Sp(4,\mathbb{R})}$ is the solvable coset representative for the Tits Satake submanifold $\frac{\mathrm{SO(2,3)}}{\mathrm{SO(2)\times SO(3)}}$ in the spinor representation. The property of block diagonal factorization as in eq.(\ref{TSproiettattus}) is general for all elements of the subgroup $\mathrm{Sp(4,\mathbb{R})} \subset \mathrm{Spin(2,5)}$ and we can write more symbolically:
\begin{equation}\label{crescenzo}
  \mathrm{Sp(4,\mathbb{R})}\, \stackrel{\iota}{\hookrightarrow} \, \left(
           \begin{array}{cc}
             \mathrm{Sp(4,\mathbb{R})} & \mathbf{0}_{4\times 4} \\
             \mathbf{0}_{4\times 4} & \mathrm{Sp(4,\mathbb{R})} \\
           \end{array}
         \right) \, \subset \, \mathrm{Spin(2,5)}
\end{equation}
\section{The discrete subgroup $\Delta_{32,p}\subset \mathrm{Sp(4,\mathbb{Z})}$ and the embedding of a square lattice $\Lambda_{sq}$ in $\mathcal{M}^{CV}_{\mathrm{subTS}}$}
\label{deltandosquare}
The aspect which is particularly relevant in the problem typology described in section \ref{tipodato} and relevant for picture pattern recognition, attains the regularity 
of the point distributions in the base manifold, typically lattices or grids. This touches upon the issue of discrete subgroups of the transitive isometry group of the base manifold. Indeed the points of any considered lattice can be identified with the discrete group elements that take the origin of the symmetric space $\mathrm{U/H}$ to each of the lattice point. 
\par
In the foundational paper \cite{pgtstheory} new results 
were provided about the discrete subgroups of the hyperbolic isometry groups.
In \cite{tassellandum} we said 
\textit{"their use in constructing network architectures of the above-defined typology is a virgin field to be explored."} 
\par
In the present paper, I solve the problem of mapping uniquely and faithfully the two-dimensional 
euclidian square lattice $\Lambda_{quad}\subset \mathbb{E}^2$ into the \textbf{subTS submanifold} of the Calabi-Vesentini Tits Satake Universality class (\ref{Cvmanigoldi}):
\begin{equation}\label{TSCV}
  \mathcal{M}^{CV}_{\mathrm{subTS}} \, \equiv \, \frac{\mathrm{SL(2,\mathbb{R})}}{\mathrm{SO(2)}}\times \frac{\mathrm{SL(2,\mathbb{R})}}{\mathrm{SO(2)}}\, \subset  \, \frac{\mathrm{Sp(4,\mathbb{Z})}}{\mathrm{U(1)}\times\mathrm{SU(2)}} 
  \,\simeq \,\frac{\mathrm{SO(2,3)}}{\mathrm{SO(2)}\times\mathrm{SO(3)}}\, \subset \, \frac{\mathrm{SO(2,3+2J)}}{\mathrm{SO(2)}\times \mathrm{SO(3+2J)}} \quad ; \quad J=1,2,\dots,\infty
\end{equation}
where the symbol $\simeq$ means that the manifold on the left is the simply connected universal covering of the manifold on the right.
\par
\subsection{The square planar lattice $\Lambda_{sq}$}
\label{quadratello}
In general mathematics an $n$-dimensional lattice $\mathfrak{L}^{n}$ is an abelian infinite group isomorphic to $\mathbb{Z}^n$:
\begin{equation}\label{gelindocaramel}
  \mathfrak{L}^{n} \, \sim \, \underbrace{\mathbb{Z} \times \mathbb{Z} \times \dots \times \mathbb{Z}}_{\text{$n$-times}} 
\end{equation}
In crystallography and, more generically in geometry, a regular lattice is realized as an embedding of the group $\mathfrak{L}^{n}$ into a collection of points of a Riemannian space $(\mathcal{M}_m,g)$ of dimension $m \geq n$:
\begin{equation}\label{amicadicane}
  \Lambda^{(n)} \quad : \quad \mathfrak{L}^{n}\, \longrightarrow \, \mathcal{M}_m  
\end{equation}
defined in the following way. There exists an isomorphic inclusion map:
\begin{equation}\label{caliente}
  \iota \, : \, \mathfrak{L}^{n} \, \stackrel{\iota}{\hookrightarrow}  \, \mathrm{G_{iso}}[\mathcal{M}_m,g] 
\end{equation} 
of the abstract group $\mathfrak{L}^{n}$ into the isometry group of the Riemannian space $\mathrm{G_{iso}}[\mathcal{M}_m,g]$ and the image:
\begin{equation}\label{imagoiodata}
  \iota\left[\mathfrak{L}^{n}\right] \, \subset \, \mathrm{G_{iso}}[\mathcal{M}_m,g]
\end{equation}
has a free action on $\mathcal{M}_m$. Then fixing some convenient reference point $p_0 \in \mathcal{M}_m$, the regular lattice $\mathfrak{L}^{n}$ of eq.(\ref{gelindocaramel}) is realized as:
\begin{equation}\label{cospirazione}
  \forall \gamma\in \mathfrak{L}^{n} \quad ; \quad \Lambda^{(n)}(\gamma)\, = \, \iota\left[\gamma\right](p_0) \, \in \, \mathcal{M}_m 
\end{equation}
In this way the lattice $\mathfrak{L}^{n}$ can acquire additional symmetries if there are other isometries of $\mathrm{G_{iso}}[\mathcal{M}_m,g]$ that map the image $\Lambda^{(n)}(\mathfrak{L}^n)$ into itself. The original example from crystallography is the case where:
\begin{equation}\label{muyfrio}
  \iota \, : \, \mathfrak{L}^{n} \, \stackrel{\iota}{\hookrightarrow}  \, \mathrm{\mathbb{E}_{n}}\, = \, \mathrm{G_{iso}}[\mathbb{R}^n,g=\text{euclidian metric}] 
\end{equation}
having denoted by $\mathbb{E}_n$ the euclidian group in $n$-dimension that is the semidirect product of the rotation group $\mathrm{O(n)}$ with the translation group $\mathbb{R}^n$.
In this case, given a set of basis vectors of $\mathbb{R}^n$:
\begin{equation}\label{francioso}
 \text{$\mathbf{v}$-basis} \, = \, \left\{ \mathbf{v}^1,\mathbf{v}^2,\dots,\mathbf{v}^n\right\}
\end{equation}
that are not necessarily orthonormal with respect to each other,
the map (\ref{cospirazione}) is realized by setting:
\begin{equation}\label{frabertoldo}
  \forall \{p_1,p_2,\dots,p_n\}\, \in \,\mathbb{Z}^n \quad ; \quad \Lambda^{(n)}_{\text{$\mathbf{v}$-basis}}\left(\{p_1,p_2,\dots,p_n\}\right)\, = \, \sum_{i=1}^{n} p_i \,\mathbf{v}^i \, \in \, \mathbb{R}^n
\end{equation} 
The above defined lattice admits an additional finite group of symmetries that depends on the choice of the $\text{$\mathbf{v}$-basis}$. It is the so named point-group of the lattice, namely that subgroup $\mathfrak{P}_{\text{$\mathbf{v}$-basis}} \subset \mathrm{O(n)}$ 
of the rotation group such that its action on the lattice maps it into itself, namely such that, under the action of any element $\gamma \in \mathfrak{P}_{\text{$\mathbf{v}$-basis}}$, every basis vector $\mathbf{v}_i$ is mapped into an integral linear combination of the same basis vectors:
\begin{equation}\label{cristallone}
  \gamma[v_i] \, = \, \sum_{j=1}^{n} \, a_{ij}\, v^j \quad ; \quad a_{ij} \in \mathbb{Z}
\end{equation}
In this case one says that $\mathfrak{P}_{\text{$\mathbf{v}$-basis}}$ has a crystallographic action in the $\text{$\mathbf{v}$-basis}$. 
\begin{figure}[htb]
 \begin{center}
\includegraphics[width=6cm]{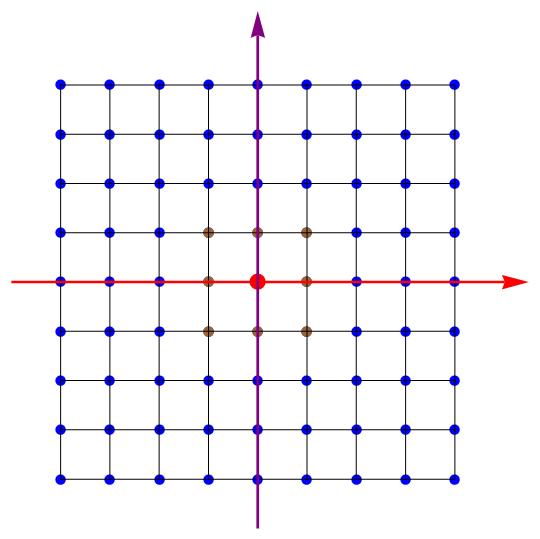}
\includegraphics[width=6cm]{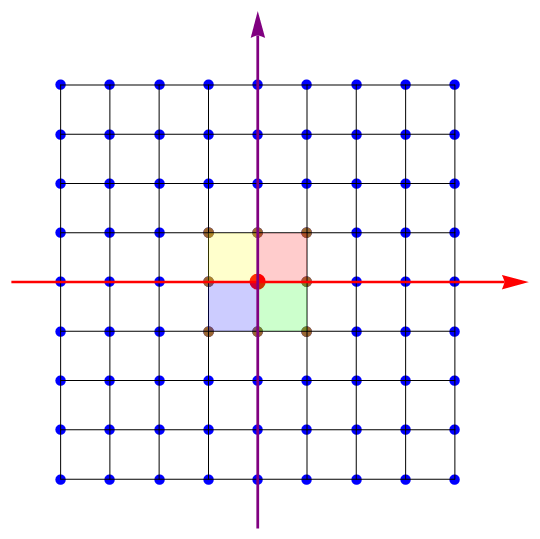}
\caption{\label{pianoquadro1} In this picture I show the square planar lattice as a portion of the infinite collection of ($m,n$) points with integer coordinates $m,n\in \mathbb{Z}$ in the basis of the orthonormal unit vectors $\mathbf{v}_1,\mathbf{v}_2$. In the second picture on the right I have marked with a different color code (pink, green, violet and yellow) the four fundamental squares around the origin (0,0). This is done in order to show the action of the discrete group of rotations, reflections that are symmetries of the planar lattice, as shown in the next figures.}
\end{center}
\end{figure}
\par
\begin{figure}[htb]
 \begin{center}
\includegraphics[width=6cm]{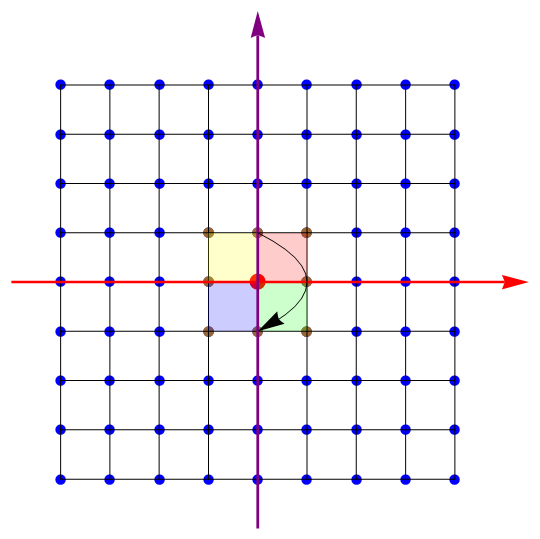}
\includegraphics[width=6cm]{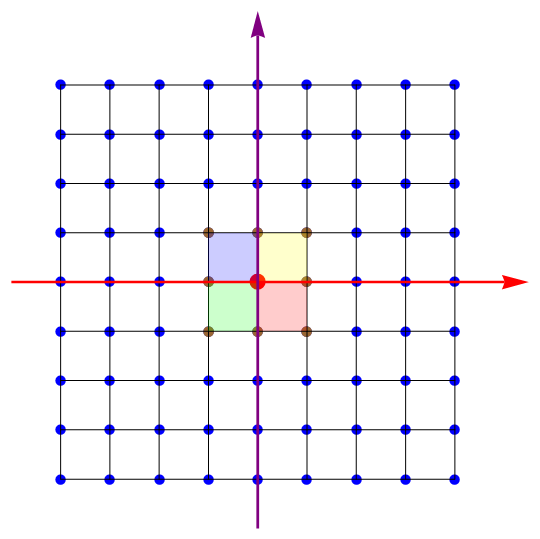}
\caption{\label{pianoquadroAgen} In this figure I show the action on the square lattice of the generator $A$ which is a clockwise rotation of an angle $\pi/2$. In the picture on the left we see the lattice before the rotation and an arrow indicates what the rotation will be. In the picture on the right we see the lattice after the rotation: the color code helps to visualize how the squares have been displaced as effect of the rotation. }
\end{center}
\end{figure}
\begin{figure}[htb]
 \begin{center}
\includegraphics[width=6cm]{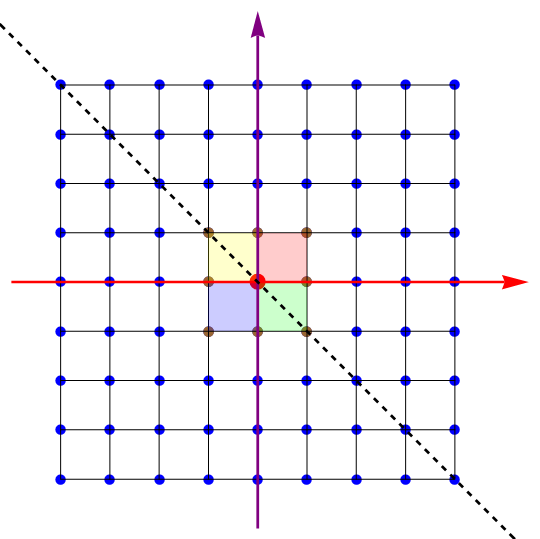}
\includegraphics[width=6cm]{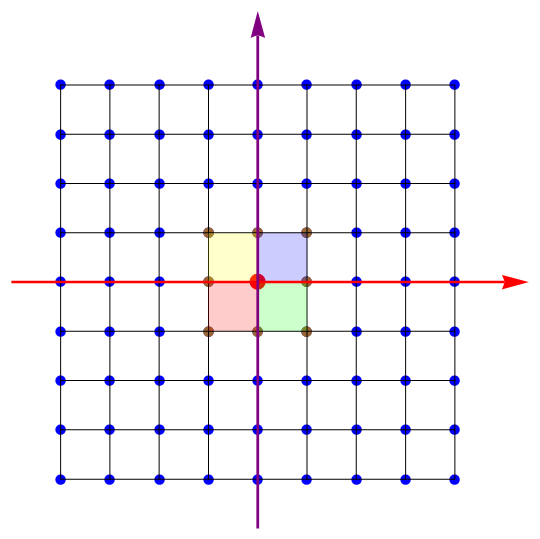}
\caption{\label{pianoquadroBgen} In this figure I show the action on the square lattice of the generator $B$ which is a reflection with respect to the diagonal line displayed in the picture on the left. The picture on the right displays the lattice after the reflection and the color code helps to understand what has been the displacement of the lattice points as an effect of the reflection. }
\end{center}
\end{figure}

The case of the square lattice $\Lambda_{sq}$ , that is a perfect model for the 
pixel-locations in a digital-picture, is a very simple illustration of the above presented concepts. For $\Lambda_{sq}$
the abstract group is  $\mathbb{Z}^2$, whose elements we denote by pairs $(m,n)$, where $m,n\in \mathbb{Z}$ are relative integers, and the basis in $\mathbb{R}^2$ is chosen to be composed of the following two orthonormal vectors:
\begin{equation}\label{canide}
  \mathbf{v}_1 \, = \, \{1,0\} \quad ; \quad \mathbf{v}_2 \, = \, \{0,1\}
\end{equation}
The generic element of the lattice is therefore:
\begin{equation}\label{formaggino}
\mathbb{R}^2\, \supset \,\Lambda_{sq}\,\ni\, p_{m,n} \, = \, m\,\mathbf{v}_1\, +\, n\, \mathbf{v}_2 \, = \, (m,n)
\end{equation}
and one obtains the regular arrangements of points displayed in fig.\ref{pianoquadro1}
The question is now: \textit{what is the point-group of the square planar lattice?} 
The answer is that it is a finite group with 8 elements defined by the following presentation:
\begin{equation}\label{pointsquare}
  \mathfrak{P}_{sq} \, = \, \left\{A,B \,\mid \,A^4\,= \, B^2 \, = \, (A\,B)^2 \, = \, \mathbf{e} \right\}
\end{equation}
where $\mathbf{e}$ denotes the neutral element\footnote{Abstractly the group $\mathfrak{P}_{sq}$ defined by the presentation (\ref{pointsquare}) is the dihedral group $\mathrm{Dih_{4}}$ that is found in the ADE classification of SO(3) subgroups (see for instance \cite{fre2023book}), the series of Dihedral groups $\mathrm{Dih}_\ell$ corresponding to the solution $(\ell,2,2)$ of the diophantine inequality $\frac{1}{k_1} + \frac{1}{k_2} + \frac{1}{k_3} >1$ that encodes the ADE classification. The abstract Diehedral groups have always faithful irreducible $2$-dimensional representations and that realized as symmetry group of square lattice is the only one  for $\mathrm{Dih_4}$.}. In figure \ref{pianoquadroAgen} I show the action of the $A$ generator on the lattice that, formally, is the following one:
\begin{equation}\label{Aonlat}
  A[(m,n)] \, = \, (n,-m)
\end{equation}
The action of the generator $B$ on the lattice is instead shown in fig.\ref{pianoquadroBgen}. Formally it is the following one:
\begin{equation}\label{Bonlat}
  B[(m,n)] \, = \, (-n,-m)
\end{equation}
The 8 elements of the group are all the words in $A,B$ that are not equal to the identity. Specifically we have:
\begin{equation}\label{farto}
 \mathfrak{P}_{sq} \, = \, \left\{e,\, A,\, B,\,  A^2,\, A B,\, B A,\, A^3,\, B A^2,\right\}
\end{equation}
and we might easily calculate the multiplication table in the basis provided by the above words. This however is not important
because the presentation (\ref{pointsquare}) uniquely identifies the group, its conjugation classes, multiplication table and irreducible representations including the character table. 
What is important is to find an isomorphic map of the lattice and of its point-group in the isometry group of the Tits Satake 
and sub-Tits Satake submanifolds. This was implicitly done in \cite{pgtstheory} with the discovery of the discrete group 
$\Delta_{32,8} \subset \mathrm{Sp(4,\mathbb{Z})}$.
\subsection{The group $\Delta_{32,8}\subset \mathrm{Sp(4,\mathbb{Z})} $}
Let me summarize the results of \cite{pgtstheory} about the discrete subgroup $\Delta_{32,8}$ of  $\mathrm{Sp(4,\mathbb{Z})}$. First we have an infinite discrete translation subgroup $\mathcal{T}_{8}$ that, within $\mathrm{Sp(4,\mathbb{Z})}$, is generated by the following $8$ integer symplectic matrices:
\begin{alignat}{7}\label{Tgenni}
  T_{1} & \, = \, & \left(
\begin{array}{cccc}
 1 & 0 & 1 & 0 \\
 0 & 1 & 0 & 0 \\
 0 & 0 & 1 & 0 \\
 0 & 0 & 0 & 1 \\
\end{array}
\right) & \quad ; \quad &T_{2} & \, = \, & \left(
\begin{array}{cccc}
 1 & 0 & 0 & 0 \\
 0 & 1 & 0 & 1 \\
 0 & 0 & 1 & 0 \\
 0 & 0 & 0 & 1 \\
\end{array}
\right) \nonumber\\
  T_{3} & \, = \, & \left(
\begin{array}{cccc}
 1 & 0 & 0 & 1 \\
 0 & 1 & 1 & 0 \\
 0 & 0 & 1 & 0 \\
 0 & 0 & 0 & 1 \\
\end{array}
\right) & \quad ; \quad &T_{4} & \, = \, & \left(
\begin{array}{cccc}
 1 & 1 & 0 & 0 \\
 0 & 1 & 0 & 0 \\
 0 & 0 & 1 & 0 \\
 0 & 0 & -1 & 1 \\
\end{array}
\right) \nonumber\\
  T_{5} & \, = \, & \left(
\begin{array}{cccc}
 1 & 0 & 0 & 0 \\
 0 & 1 & 0 & 0 \\
 -1 & 0 & 1 & 0 \\
 0 & 0 & 0 & 1 \\
\end{array}
\right) & \quad ; \quad &T_{6} & \, = \, & \left(
\begin{array}{cccc}
 1 & 0 & 0 & 0 \\
 0 & 1 & 0 & 0 \\
 0 & 0 & 1 & 0 \\
 0 & -1 & 0 & 1 \\
\end{array}
\right) \nonumber\\
   T_{7} & \, = \, & \left(
\begin{array}{cccc}
 1 & 0 & 0 & 0 \\
 0 & 1 & 0 & 0 \\
 0 & -1 & 1 & 0 \\
 -1 & 0 & 0 & 1 \\
\end{array}
\right) & \quad ; \quad &T_{8} & \, = \, & \left(
\begin{array}{cccc}
 1 & 0 & 0 & 0 \\
 -1 & 1 & 0 & 0 \\
 0 & 0 & 1 & 1 \\
 0 & 0 & 0 & 1 \\
\end{array}
\right) \nonumber\\
\end{alignat}
The generators (\ref{Tgenni}) satisfy the following relations:
\begin{equation}\label{pordello}
  (T_1\,T_5)^6 \, = \, (T_2\,T_6)^6\, = \, (T_3\,T_7)^6\, = \, (T_4\,T_8)^6 \, = \, \mathbf{e}
\end{equation}
where $\mathbf{e}$ is the neutral element. From the abstract point of view the relations (\ref{pordello}) are very important because they imply that the inverse of each of the $T_{i=1,\dots,8}$ generators  can be written as a word in the same letters and this guarantees that indeed the non-abelian translation group can be defined by means of the following presentation:
\begin{equation}\label{T8presenta}
  \mathcal{T}_8 \, = \, \langle T_1, T_2,\dots, T_8 \, \mid \, 
  \left(T_i T_{4+i}\right)^6 \, = \, \mathbf{e} \quad (i=1,\dots,4) \rangle
\end{equation}
In addition to the infinite non abelian translation group $\mathcal{T}_8$  we have a finite elliptic group $\mathfrak{P}_{32}$ of 32 elements
abstractly defined by the following presentation:
\begin{equation}\label{present32}
  \mathfrak{P}_{32} \, = \, \langle \mathcal{A}, \, \mathcal{B}\, \mid \, \mathcal{A}^8 \, = \, \mathcal{B}^4 \, = \, (\mathcal{A} \, \mathcal{B} )^4 \, = \, \mathbf{e} \, \rangle
\end{equation}
Within $\mathrm{Sp(4,\mathbb{Z})}$, the explicit matrix form of the two generators $\mathcal{A}$, $\mathcal{B}$ is the following:
\begin{equation}\label{matrilliAeB}
  \mathcal{A} \, = \, \left(
\begin{array}{cccc}
 0 & -1 & 0 & 0 \\
 0 & 0 & 1 & 0 \\
 0 & 0 & 0 & -1 \\
 -1 & 0 & 0 & 0 \\
\end{array}
\right) \quad , \quad \mathcal{B} \, = \, \left(
\begin{array}{cccc}
 0 & 0 & 0 & -1 \\
 0 & 0 & -1 & 0 \\
 0 & 1 & 0 & 0 \\
 1 & 0 & 0 & 0 \\
\end{array}
\right)
\end{equation}
\par
The elliptic group $\mathfrak{P}_{32}$ acts as an external automorphism group on the translation group $\mathcal{T}_8$ by means of conjugation:
\begin{eqnarray}\label{krasnodar}
  \mathfrak{P}_{32} &\quad : \quad & \mathcal{T}_8 \, \longrightarrow \, \mathcal{T}_8 \nonumber\\
  \forall \gamma \in \mathfrak{P}_{32} \, ,\, 
  \forall \tau \in \mathcal{T}_8 &\quad : \quad & \gamma[\tau] \, \equiv \, \gamma \, \tau \, \gamma^{-1} \, \in \, \mathcal{T}_8
\end{eqnarray}
The above definition of the automorphism action of the finite group $\mathfrak{P}_{32}$ on the infinite translation group $\mathcal{T}_8$ makes sense and it is consistent, because, within the $\mathrm{Sp(4,\mathbb{Z})}$ explicit representation of the generators, provided in eq.s (\ref{Tgenni}) and (\ref{matrilliAeB}), the following conjugation relations hold true: 
\begin{equation}\label{Aconiugio}
  \begin{array}{|ccc|ccc|ccc|ccc|}
  \hline
    \mathcal{A}\,T_1\, \mathcal{A}^{-1} & = & T_6 & \mathcal{A}\,T_2\, \mathcal{A}^{-1} & = & T_1 & \mathcal{A}\,T_3\, \mathcal{A}^{-1} & = & T_4^{-1} & \mathcal{A}\,T_4\, \mathcal{A}^{-1}& = & T_7^{-1} \\
    \hline
   \mathcal{A}\,T_5\, \mathcal{A}^{-1} & = & T_2 & \mathcal{A}\,T_6\, \mathcal{A}^{-1} & = & T_5 & \mathcal{A}\,T_7\, \mathcal{A}^{-1} & = & T^{-1}_8 & \mathcal{A}\,T_8\, \mathcal{A}^{-1}& = & T_3^{-1} \\
   \hline
   \hline
   \mathcal{B}\,T_1\, \mathcal{B}^{-1} & = & T_6 & \mathcal{B}\,T_2\, \mathcal{B}^{-1} & = & T_5 & \mathcal{B}\,T_3\, \mathcal{B}^{-1} & = & T_7 & \mathcal{B}\,T_4\, \mathcal{B}^{-1}& = & T_4^{-1} \\
    \hline
   \mathcal{B}\,T_5\, \mathcal{B}^{-1} & = & T_2 & \mathcal{B}\,T_6\, \mathcal{B}^{-1} & = & T_1 & \mathcal{B}\,T_7\, \mathcal{B}^{-1} & = & T_3 & \mathcal{B}\,T_8\, \mathcal{B}^{-1}& = & T_8^{-1} \\
   \hline
  \end{array}
\end{equation}
In this way the set of the generators $T_{i=1,\dots,8},\mathcal{A},\mathcal{B}$ generates the group $\Delta_{32,8}$ which admits $\mathcal{T}_8$ as a normal subgroup and the finite elliptic group $\mathfrak{P}_{32}$ can be seen as the quotient:
\begin{equation}\label{kronos}
  \mathfrak{P}_{32} \, \backsimeq \, \frac{\Delta_{32,8}}{\mathcal{T}_8}
\end{equation}
\subsection{Explicit embedding of $\Lambda_{sq}$}
In this section I show how we can map the euclidian square lattice to an infinite collection of points of the subTS manifold $\mathcal{M}^{CV}_{\mathrm{subTS}}$, defined in 
eq.(\ref{ferramenta}), in such a way that this set of points is endowed with the same symmetries as the planar euclidian lattice described in section \ref{quadratello}.
\par 
The key observations are the following two.
\paragraph{First observation.} If we use the convenient parameterization of the Siegel half plane (\textit{i.e.} the double covering of the Tits Satake submanifold) provided by the complex symmetric matrix $Z$ (with positive (or negative) definite imaginary part) defined in eq.(\ref{zetone}), the projection $\pi_{\mathrm{sub}}$ from the TS manifold to its subTS submanifold introduced in eq.(\ref{proggi}) is simply given by the nullification of the complex component $\omega$:
\begin{equation}\label{zsdefi}
  \pi_{\mathrm{sub}} \, : \, \underbrace{\left(
                               \begin{array}{cc}
                                 z & \omega \\
                                 \omega & \zeta  \\
                               \end{array}
                             \right)}_{Z}\, \stackrel{\omega \to 0}{\longrightarrow} \, \underbrace{\left(\begin{array}{cc}
                                 z & 0 \\
                                0 & \zeta  \\
                               \end{array}
                             \right)}_{\equiv Z_s}
\end{equation}
where in $Z_s$ the letter $s$ is an abbreviation for $\mathrm{subTS}$. 
This matrix parameterizes a locus (the subTS submanifold) in the half Siegel plane, namely in the full TS manifold, and we can apply to it  the fractional linear transformation with respect to any matrix $\mathcal{G}\in\mathrm{Sp(4,\mathbb{R})}$, as defined in eq.(\ref{fraclinmat}). Indeed such a transformation is always  an isometry of the  TS manifold. For a generic choice of $\mathcal{G}$ the condition $\omega = 0$ does not remain invariant, namely the subTS manifold is not mapped into itself, so that it is a standard problem that of determining the subgroup of $\mathrm{G}_{\mathrm{subTS}}\subset\mathrm{Sp(4,\mathbb{R})}$ that leaves the subTS manifold invariant. At the level of Lie groups connected to the identity, $\mathrm{G}^{c}_{\mathrm{subTS}}$ is easily singled out:
\begin{equation}\label{connectedGsub}
  \mathrm{G}^{c}_{\mathrm{subTS}} \, = \, \mathrm{SL(2,\mathbb{R})}|_\mathrm{I} \times \mathrm{SL(2,\mathbb{R})}|_\mathrm{II} \subset \mathrm{Sp(4,\mathbb{R})}
\end{equation}
namely the direct product of the isometry groups of the two Poincar\'e hyperbolic planes. The very subtle thing, fundamental for the mathematical formulation of Tits Satake convolutional neural networks, is that the system of two Poincaré planes regarded as a submanifold of the full TS manifold admits an additional discrete symmetry which is nothing else but the 
elliptic subgroup $\mathfrak{P}_{32}$ discussed in the previous section.
\par
To see this, let us introduce the following notation for the operation of the fractional linear transformation
\begin{alignat}{3}\label{krogolo}
  \mathfrak{F}\left[\mathcal{G}, Z\right] &\quad \equiv \quad &(A_{2\times 2} \,Z
  +B_{2\times 2} )\cdot(C_{2\times 2}\,Z + D_{2\times 2})^{-1}\,\,\nonumber\\
  \mathcal{G} &\quad = \quad& \left(
  \begin{array}{c|c}
   A_{2\times 2} & B_{2\times 2} \\
   \hline
   C_{2\times 2} &  D_{2\times 2} \\
   \end{array}
\right) \, \in \, \Sp(4,\mathbb{R}) \quad\quad\quad\quad
\end{alignat}
and let us calculate the action on $Z_s$ of the generators $\mathcal{A},\mathcal{B}$ of the considered group (see eq.(\ref{matrilliAeB}). We find:
\begin{alignat}{7}\label{lalloide}
\mathfrak{F}\left[\mathcal{A}, Z_s\right] & \, = \, & \left(
\begin{array}{cc}
 \zeta  & 0 \\
 0 & -\frac{1}{z} \\
\end{array}
\right)  &\quad ; \quad & 
\mathfrak{F}\left[\mathcal{B}, Z_s\right] & \, = \, & \left(
\begin{array}{cc}
 -\frac{1}{\zeta } & 0 \\
 0 & -\frac{1}{z} \\
\end{array}
\right)  
\end{alignat}
As one  explicitly sees from eq.(\ref{lalloide}), the two generators  $\mathcal{A}$ and $\mathcal{B}$ leave the subTS locus invariant, exchanging in a specific way the role of the two coordinates $z$ and $\zeta$ that span the two Poincaré planes. 
Furthermore, notwithstanding the relations (\ref{present32}) that involve higher powers of the generators, we can explicitly verify the following identities 
\begin{equation}\label{identitarie}
  \mathfrak{F}\left[\mathcal{A}^4, Z_s\right]\, = \, \mathfrak{F}\left[\mathcal{B}^2, Z_s\right]\, = \, \mathfrak{F}\left[\left(\mathcal{A B}\right)^2, Z_s\right] \, = \, Z
\end{equation}
 This means that, as a group of transformations of the Siegel half-plane, that generated by the generators of $\mathfrak{P}_{32}$ is actually isomorphic to the Point Group of the euclidian square lattice (see eq.(\ref{pointsquare})) and this suggests that the square lattice should have a faithful image in the subTS manifold.
\paragraph{The second observation}  is that the parabolic group $\mathcal{T}_8$ contains a subgroup $\mathcal{T}_4$ with $4$ generators given by the following presentation:
\begin{equation}\label{t4subbo}
  \mathcal{T}_4\, =\, \langle T_1,T_2,T_5,T_6 \, | \, (T_1\,T_5)^6 \, = \, (T_2\,T_6)^6\, \, = \, \mathbf{e}\rangle 
\end{equation}
that forms an invariant space under the action of the elliptic group $\mathfrak{P}_{32}$ because of the conjugation relations listed in eq.(\ref{Aconiugio}). Indeed from that table we can extract the following subtable:
\begin{equation}\label{ABconiugreduc}
  \begin{array}{|ccc|ccc|}
  \hline
    \mathcal{A}\,T_1\, \mathcal{A}^{-1} & = & T_6 & \mathcal{A}\,T_2\, \mathcal{A}^{-1} & = & T_1 \\
    \hline
   \mathcal{A}\,T_5\, \mathcal{A}^{-1} & = & T_2 & \mathcal{A}\,T_6\, \mathcal{A}^{-1} & = & T_5 \\
   \hline
   \hline
   \mathcal{B}\,T_1\, \mathcal{B}^{-1} & = & T_6 & \mathcal{B}\,T_2\, \mathcal{B}^{-1} & = & T_5 \\
    \hline
   \mathcal{B}\,T_5\, \mathcal{B}^{-1} & = & T_2 & \mathcal{B}\,T_6\, \mathcal{B}^{-1} & = & T_1\\
   \hline
  \end{array}
\end{equation}
that shows that $\mathfrak{P}_{32}$ acts as an outer group of automorphism on the group $\mathcal{T}_4$ defined in eq.(\ref{t4subbo}) so that  the set of the generators $T_{i=1,2,5,6}, \mathcal{A}, \mathcal{B}$ generates a group $\hat{\Delta}_{32,4}\subset{\Delta}_{32,8}$ which admits $\mathcal{T}_4$ as a normal subgroup
and the finite elliptic group $\mathfrak{P}_{32}$ can also be seen as the quotient:
\begin{equation}\label{kronos}
  \mathfrak{P}_{32} \, \backsimeq \, \frac{\hat{\Delta}_{32,4}}{\mathcal{T}_4}
\end{equation}
The action of the translation group ${\mathcal{T}_4}$ on the subTS space is what suggests the rigorous way of mapping the euclidian square lattice in the subTS manifold preserving all its wallpaper group symmetries.
\subsubsection{The lattice translation group $\mathfrak{L}^2$ from the parabolic group $\mathcal{T}_4$.}
\label{latticinoreale} 
\begin{figure}[htb]
 \begin{center}
\includegraphics[width=8.5cm]{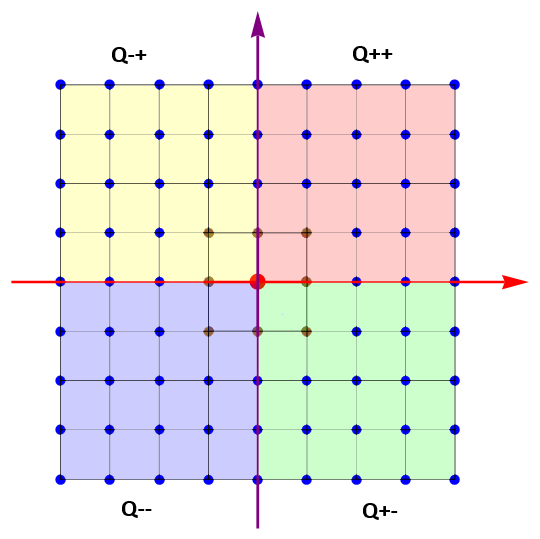}
\caption{\label{quadranti} In this figure I show the four quadrants of the planar square lattice, $Q^{++}$, $Q^{-+}$, $Q^{--}$ and $Q^{+-}$ as defined in equation \ref{squadrato}.}
\end{center}
\end{figure}

I begin by observing that one can subdivide the entire lattice $\Lambda_{sq}$ in four quadrants according to the following equation
\begin{equation}\label{squadrato}
  \Lambda_{sq} \, = \, Q^{++}\bigcup Q^{-+} \bigcup Q^{--}
  \bigcup Q^{+-} \quad \text{where} \quad \left \{ 
  \begin{array}{ccc}
  Q^{++} & = & \left\{(m,n)\in \Lambda_{sq}\mid m\geq 0,\,\, n \geq 0\right\}\\
  Q^{-+} & = & \left\{(m,n)\in \Lambda_{sq}\mid m< 0,\,\, n \geq 0 \right\} \\
  Q^{--} & = & \left\{(m,n)\in \Lambda_{sq}\mid m < 0,\,\, n < 0 \right\} \\
   Q^{+-} & = & \left\{(m,n)\in \Lambda_{sq}\mid m \geq 0,\,\, n < 0 \right\} 
   \end{array}
   \right.
\end{equation}
summarized in fig.\ref{quadranti} where the four quadrants are
attributed a different code-color (pink, yellow, violet and green). 
Utilizing the group $\mathcal{T}_4$ generators we can map the entire lattice into the subTS manifold using a rule, that I describe below.
\par
First looking at fig.(\ref{quadranti}) one realizes that the partition into four quadrants applies not only to the lattice rather to the full $\mathbb{R}^2$-plane, in which the lattice is immersed. The mapping of the square lattice to the subTS manifold is the restriction to integers of a more general mapping of the entire $(x,y)$ euclidian plane to the subTS manifold. What we can do is to identify the abelian discrete groups generated by  $T_1$, $T_2$, $T_5$, $T_6$ as discrete subgroups of as many one-dimensional subgroups of the full solvable Lie group $\mathcal{S}_{[2,3]}$ that is metric equivalent to the TS manifold $\mathrm{Sp(4,\mathbb{R})}/\mathrm{U(1)\times SU(2)}$. The task is simple. Starting from the matrix representation (\ref{Tgenni}) we can write:
\begin{equation}\label{bartuccio}
\begin{array}{ccccccc}
T_1 & = & \exp[\tau_1] &\, ; \, &\tau_1 & = & \left(
\begin{array}{cccc}
 0 & 0 & 1 & 0 \\
 0 & 0 & 0 & 0 \\
 0 & 0 & 0 & 0 \\
 0 & 0 & 0 & 0 \\
\end{array}
\right) \\
T_2 & = & \exp[\tau_2] &\, ; \, & \tau_2 & = & \left(
\begin{array}{cccc}
 0 & 0 & 0 & 0 \\
 0 & 0 & 0 & 1 \\
 0 & 0 & 0 & 0 \\
 0 & 0 & 0 & 0 \\
\end{array}
\right)  \\
T_5 & = & \exp[\tau_5] &\, ; \, & \tau_5 & = & \left(
\begin{array}{cccc}
 0 & 0 & 0 & 0 \\
 0 & 0 & 0 & 0 \\
 -1 & 0 & 0 & 0 \\
 0 & 0 & 0 & 0 \\
\end{array}
\right)  \\
T_6 & = & \exp[\tau_6] &\, ; \, & \tau_6 & = & \left(
\begin{array}{cccc}
 0 & 0 & 0 & 0 \\
 0 & 0 & 0 & 0 \\
 0 & 0 & 0 & 0 \\
 0 & -1 & 0 & 0 \\
\end{array}
\right) \\
\end{array}
\end{equation}
and correspondingly we obtain the four $1$-dimensional abelian subgroups: 
\begin{equation}\label{francobolloraro}
  \begin{array}{ccccccc}
    t_1[\lambda] & = & \left(
\begin{array}{cccc}
 1 & 0 & \lambda  & 0 \\
 0 & 1 & 0 & 0 \\
 0 & 0 & 1 & 0 \\
 0 & 0 & 0 & 1 \\
\end{array}
\right) & ; & t_2[\lambda] & = & \left(
\begin{array}{cccc}
 1 & 0 & 0 & 0 \\
 0 & 1 & 0 & \lambda  \\
 0 & 0 & 1 & 0 \\
 0 & 0 & 0 & 1 \\
\end{array}
\right) \\
    \null & \null & \null & \null & \null & \null & \null \\
    t_5[\lambda] & = & \left(
\begin{array}{cccc}
 1 & 0 & 0 & 0 \\
 0 & 1 & 0 & 0 \\
 -\lambda  & 0 & 1 & 0 \\
 0 & 0 & 0 & 1 \\
\end{array}
\right) & ; & t_6[\lambda] & = & \left(
\begin{array}{cccc}
 1 & 0 & 0 & 0 \\
 0 & 1 & 0 & 0 \\
 0 & 0 & 1 & 0 \\
 0 & -\lambda  & 0 & 1 \\
\end{array}
\right) \\
  \end{array} \quad ; \quad \lambda\in \mathbb{R}
\end{equation}
Then starting from the reference point:
\begin{equation}\label{caprifoglio}
  Z_0\, = \, \left(
\begin{array}{cc}
 -i & 0 \\
 0 & -i \\
\end{array}
\right)
\end{equation}
we can define the map:
\begin{eqnarray}
\label{cavernicolo}
  \mathcal{I} &\, : \, &\,  \mathbb{R}^2 \stackrel{\mathcal{I}}{\longrightarrow} \, \mathrm{SL(2,\mathbb{R})}|_\mathrm{I} \times \mathrm{SL(2,\mathbb{R})}|_\mathrm{II} \nonumber\\
  \forall (x,y)\in \mathbb{R}^2  &\, : \,& \mathcal{I}(x,y) \, = \, \left\{\begin{array}{lcr}
               \mathfrak{F}\left[t_1[x]\cdot t_2[y], Z_0\right] & \, \text{if} \,& x\geq 0, \, y \geq 0 \\
              \mathfrak{F}\left[t_5[-x]\cdot t_2[y], Z_0\right] & \,  \text{if} \,  & x< 0, \, y \geq 0 \\
  \mathfrak{F}\left[t_1[x]\cdot t_6[y], Z_0\right] & \,  \text{if} \,  & x \geq 0, \, y < 0 \\
  \mathfrak{F}\left[t_1[-x]\cdot t_6[-y], Z_0\right] & \,  \text{if} \,  & x < 0, \, y < 0 
            \end{array}\right.
\end{eqnarray}
\begin{figure}[htb]
 \begin{center}
\includegraphics[width=8.5cm]{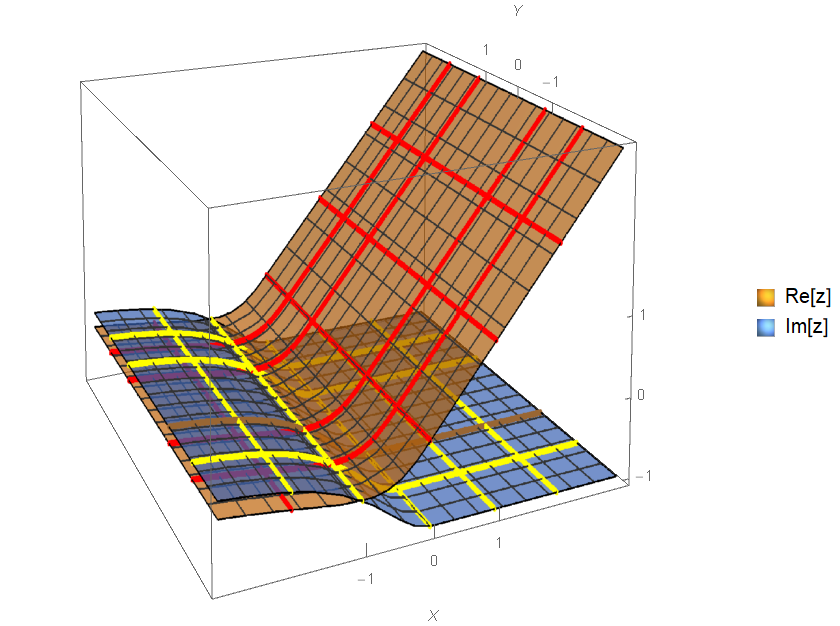}
\includegraphics[width=8.5cm]{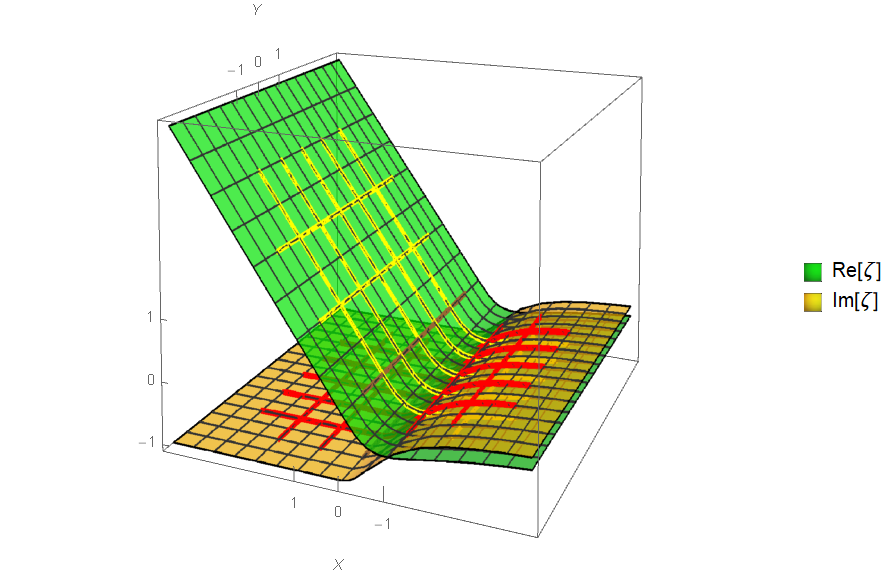}
\caption{\label{duepiani} In this figure I try to visualize the immersion defined by eq.s (\ref{cavernicolo})  of the two-dimensional space $\mathbb{R}^2$ into the  4-dimensional sub Tits Satake manifold which is a pair of complex Poincaré planes parameterized by the real and imaginary parts of two complex numbers $z$ and $\zeta$. The immersion of the two dimensional space parameterized by two coordinates $(x,y)$ is given by showing the values of the real and the imaginary parts of both $z$ and $\zeta$ as functions of $x,y$, which is what the two pictures, respectively on the left and on the right, display.}
\end{center}
\end{figure}
A possible visualization of the immersion encoded in equation (\ref{cavernicolo}) is provided in fig.\ref{duepiani} that plots the four functions $\mathrm{Re}[z](x,y),\mathrm{Im}[z](x,y)$,
$\mathrm{Re}[\zeta](x,y),\mathrm{Im}[\zeta](x,y)$, defined by the embedding (\ref{cavernicolo}).
\par
The restriction of the map (\ref{cavernicolo}) to integer values of $(x,y)$ that we name $(n,m)$ produces the required embedding of the square lattice to the subTS manifold.
\par
\begin{figure}[htb]
 \begin{center}
\includegraphics[width=10cm]{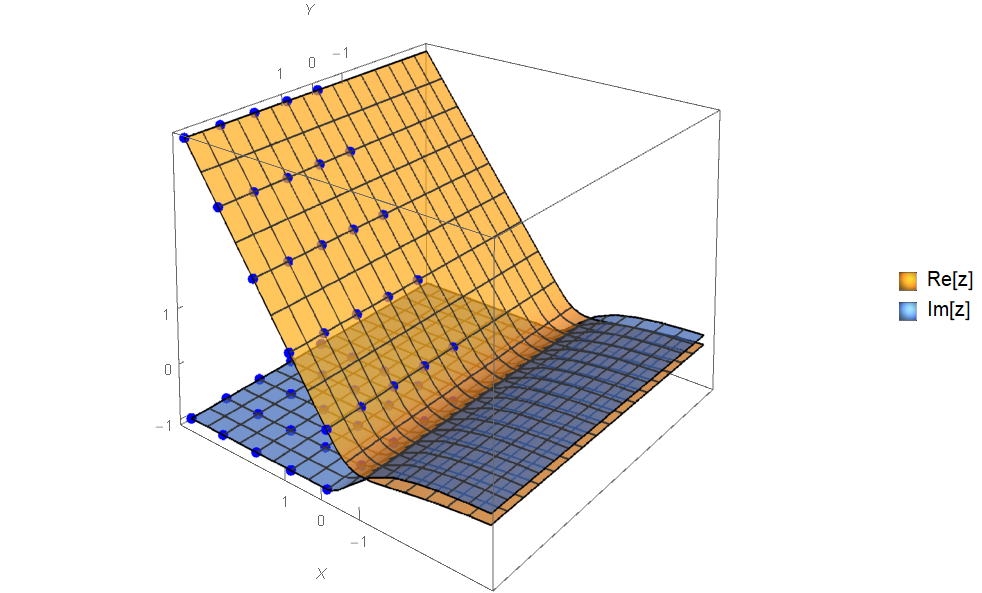}
\includegraphics[width=7.5cm]{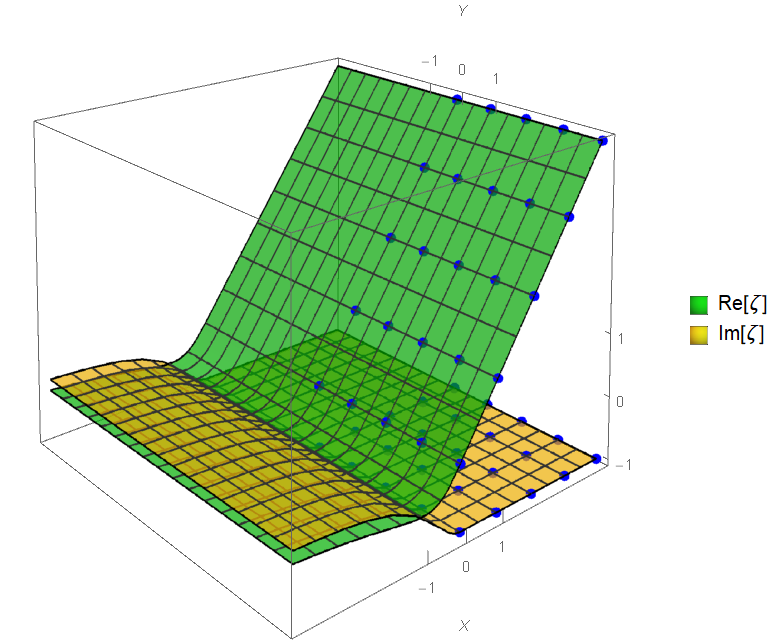}
\caption{\label{firstquadrant} In this figure I show the map to the subTS manifold of the first quadrant of the planar lattice as defined in eq.(\ref{squadrato}). The image $\mathcal{I}(Q^{++})$ in $\mathcal{M}^{CV}_{subTS}$ is provided by the infinite collection of blue points of the present figure, whose projection onto the $4$ planes of fig.\ref{duepiani} is displayed in the two pictures above.}
\end{center}
\end{figure}

\begin{figure}[htb]
 \begin{center}
\includegraphics[width=9cm]{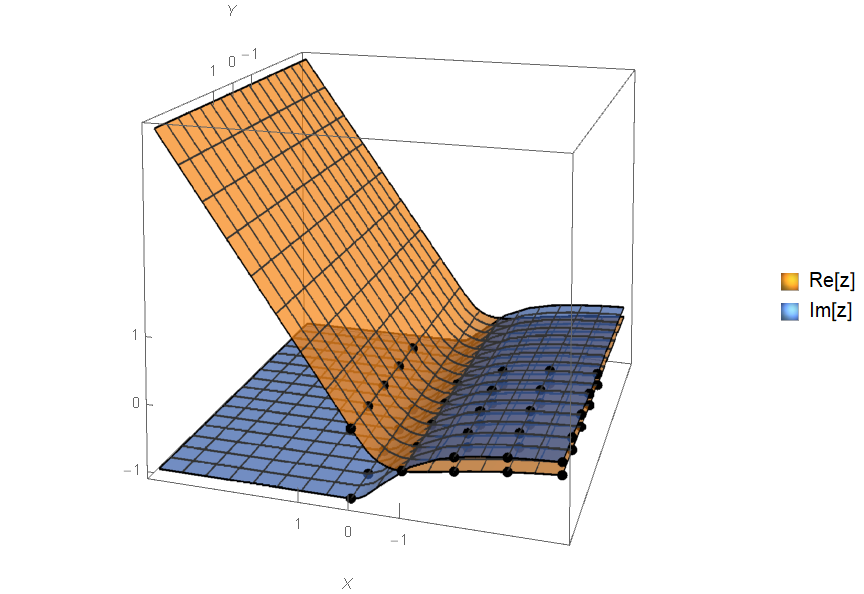}
\includegraphics[width=8.5cm]{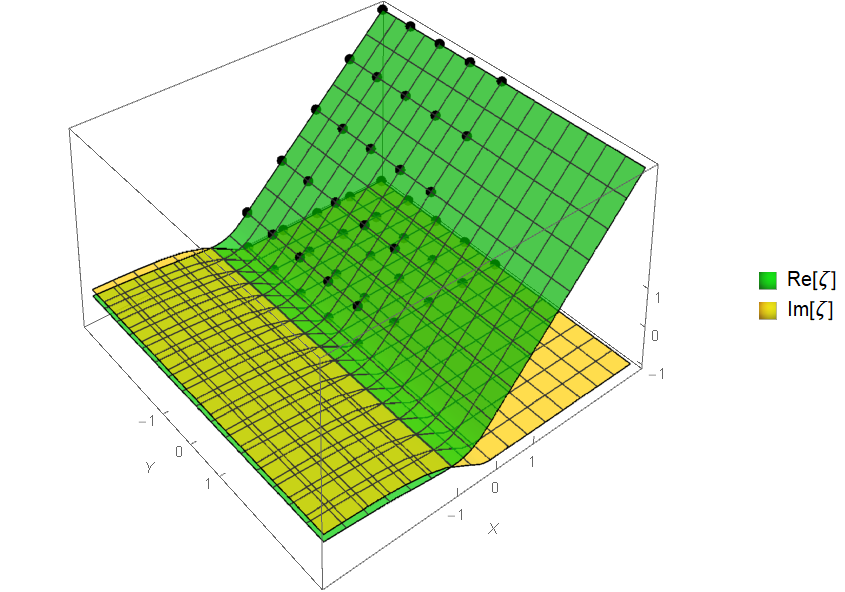}
\caption{\label{secondquadrant} In this figure I show the map to the subTS manifold of the second quadrant of the planar lattice as defined in eq.(\ref{squadrato}). The image $\mathcal{I}(Q^{-+})$ in $\mathcal{M}^{CV}_{subTS}$ is provided by the infinite collection of black points of the present figure, whose projection onto the $4$ planes of fig.\ref{duepiani} is displayed in the two pictures above.}
\end{center}
\end{figure}

 
Explicitly we find:
\begin{alignat}{7}\label{frittella}
  \mathcal{I}\left[Q^{++}\right]  &\, :\, & \,\mathcal{I}(m,n)\, &\, = \, & \left(
\begin{array}{cc}
 m-i & 0 \\
 0 & n-i \\
\end{array}
\right) &
  \quad m \geq 0 \, , \,\, n\geq 0& \nonumber\\
   \mathcal{I}\left[Q^{-+}\right]  &\, :\, & \,\mathcal{I}(m,n)\, &\, = \, & \left(
\begin{array}{cc}
 \frac{m}{m^2+1}-\frac{i}{m^2+1} & 0 \\
 0 & n-i \\
\end{array}
\right)&
  \quad m < 0 \, , \,\, n\geq 0& \nonumber\\
  \mathcal{I}\left[Q^{+-}\right]  &\, :\, & \,\mathcal{I}(m,n)\, &\, = \, & \left(
\begin{array}{cc}
 m-i & 0 \\
 0 & \frac{n}{n^2+1}-\frac{i}{n^2+1} \\
\end{array}
\right)&
  \quad m \geq 0 \, , \,\, n< 0& \nonumber\\
  \mathcal{I}\left[Q^{--}\right]  &\, :\, & \,\mathcal{I}(m,n)\, &\, = \, & \left(
\begin{array}{cc}
 \frac{m}{m^2+1}-\frac{i}{m^2+1} & 0 \\
 0 & \frac{n}{n^2+1}-\frac{i}{n^2+1} \\
\end{array}
\right)&
  \quad m < 0 \, , \,\, n< 0& \nonumber\\
\end{alignat}
An example of the $\mathcal{I}$-map  of points of the first quadrant $Q^{++}$ is presented in fig. \ref{firstquadrant}
while an example of the $\mathcal{I}$-map of points of second quadrant $Q^{-+}$ is displayed in fig. \ref{secondquadrant}.
\par 
The essential point is that the $\mathfrak{P}_{32}$ reproduces in this mapping the  action of the square lattice point-group $\mathfrak{P}_{sq}$ that is defined  by equation (\ref{pointsquare})
Indeed we can verify the following relations:
\begin{equation}\label{comancho}
  \mathfrak{F}\left[\mathcal{A},\mathcal{I}(m,n)\right] \, = \,\mathcal{I}\left(A[(m,n)]\right)\quad ; \quad \mathfrak{F}\left[\mathcal{B},\mathcal{I}(m,n)\right] \, = \,\mathcal{I}\left(B[(m,n)]\right)
\end{equation}
where the actions $A[(m,n)]$ and $B[(m,n)]$ were exhibited in eq.s(\ref{Aonlat}) and (\ref{Bonlat}) respectively.
\subsubsection{Action of the translation group on the image of the square lattice.}
As the reader might have noticed, the catch of the method by means of which the flat planar lattice was faithfully mapped into the subTS manifold is the subdivision of $\mathbb{R}^2$ into quadrants that allowed to utilize as image of the negative translation in the opposite direction to $T_1$ not just $T_1^{-1}$, rather $T_5$ and as image of the negative translation in the opposite direction to $T_2$, not just $T_2^{-1}$ rather $T_6$. Such exchange of generators is \textbf{by no means a trick} invented \textit{ad hoc} for immediate practical purposes, rather \textbf{it is an unavoidable consequence} of \textbf{the elliptic group $\mathfrak{P}_{32}$} that, quite unexpectedly, \textbf{has an action on the subTS manifold homomorphic to the diehedral group
$\mathrm{Dih_4}$}, that, on its turn, is \textbf{isomorphic to the point group of the planar square lattice}. Hence it is $\mathfrak{P}_{32}$ that tells us in a unique way,  what is the correct mapping of a square lattice into the pair of hyperbolic planes that form the subTS manifold,  common base manifold for all vector bundles appearing as layers of a convolutional TS neural network\footnote{In this case we have a paradigmatic example of the difference between on one side the \textit{ad hoc bottom-up appraoch}, where the mathematical structures are searched and selected on the basis of the, case by case, pursued pragmatic goal, and, on the other side, the \textit{top-down approach to applications} where, first one singles out the mathematical structures to be analysed and developed, on the basis of general principles that capture the essence of the application compound where one works, (in our case of Machine Learning, the \textit{existence of the distance function and the homogeneity property} that lead to \textit{non-compact symmetric spaces}), then one studies such structures in all their intrinsic mathematical aspects (in our case their equivalent solvable Lie groups together with their subgroups, the discretization of the latter to discrete elliptic and parabolic subgroups etc, something that was already done at large in the very first paper \cite{pgtstheory}) and in certain features of such intrinsic structures one recognizes (\textbf{the agnition}) the natural canonical way of implementing certain needs for applications (in our case the hyperbolic faithful mapping of a square lattice). This work-methodology is inspired by theoretical and mathematical physics but it is not either one of them. The reason is the difference in the principles that delimit the search-ground and in the sensors for agnition. In physics the guiding principles are extracted from general aspects of natural laws and the agnition sensors are established on known mechanisms and aspects of natural phenomena, while here the principles are extracted from the general idea of Machine Learning Algorithms, and the agnition-sensors are activated on substructures of the employed algorithms. What is true is that the training of human minds on the \textit{top-down} approach has been much longer practiced and much more widely developed  in the Theoretical Physics community  than in the new, quite composite one, of Machine Learning Engineering. This is the only reason why perhaps a Theoretical Physicist newcomer to ML can find something that escaped the observation of ML professionals. }.
\par
\par
Furthermore as I have emphasized by means of eq.(\ref{cavernicolo}) the actual mapping of the lattice follows from \textbf{a more general embedding} of an entire $\mathbb{R}^2$ space into $\mathcal{M}^{CV}_{subTS}$ which is invariant with respect to the action of $\mathfrak{P}_{32}$.
\par
This being clarified,  in order to define the convolution operation  it is also of outmost relevance to formalize the action of the euclidian planar translation group on the hyperbolic image of the lattice.
\par
Actually this is quite easily done. For  conceptual clarity and consistency, we explain this point  at the level of the general continuous group $\mathbb{R}^2$, rather than at the level of its discretized subgroup $\mathbb{Z}\times \mathbb{Z}$, namely  the lattice.
\paragraph{A subtle but necessary distinction.}  When we have a group $\mathrm{G}$ and some space $\mathrm{S}$ on which it acts as a group of transformations $\mathcal{K}_\mathrm{S}$:
\begin{eqnarray}\label{gromildo}
  \mathcal{K}_\mathrm{S} \ni \mathit{k}  &\, : \, & \mathrm{S} \, \stackrel{\mathit{k}}{\longrightarrow} \, \mathrm{S}
\end{eqnarray}
we have to keep clearly distinguished  the group $\mathcal{K}_\mathrm{S}$, that is a set of maps from $\mathrm{S}$ into $\mathrm{S}$ where the group product is the composition of maps:
\begin{equation}\label{cartolinapostale}
 \forall\, \mathit{k}_1,\mathit{k}_2 \in \mathcal{K}_\mathrm{S} \quad : \quad \text{prod}[\mathit{k}_1,\mathit{k}_2]\,=\, \mathit{k}_1\circ \mathit{k}_2 \, = \, \mathit{k}_3 \, \in \, \mathcal{K}_\mathrm{S}
\end{equation}
from the abstract group $\mathrm{G}$ that has its own internal definition of product:
\begin{equation}\label{comandantepirla}
 \forall\, g_1,g_2 \in \mathrm{G} \quad : \quad \text{prod}[\mathit{k}_1,\mathit{k}_2]\,=\, g_1\cdot g_2 \, = \, g_3 \, \in \, \mathrm{G}
\end{equation}
The action of G on $\mathrm{S}$ is actually a group homomorphism:
\begin{alignat}{6}\label{homorph}
\null &\quad\quad\quad \mathit{k} \quad &\, : \,\, & \quad\quad\quad \mathrm{G} \quad  & \, \stackrel{\mathit{k}}{\longrightarrow} \, & \quad \mathcal{K}_\mathrm{S} \nonumber\\
  \forall g \in \mathrm{G} &\quad\quad \quad k(g) \quad  &\, : \,\, & \quad \quad \quad \mathrm{S}\quad & \, \stackrel{\mathit{k}(g)}{\longrightarrow} \, & \quad\mathrm{S} \nonumber\\
  \forall g_1,g_2 \in \mathrm{G}& \quad \mathit{k}(g_1)\circ\mathit{k}(g_2)\quad & \, = \, &\quad \mathit{k}(g_1\cdot g_2) \, & \null &\null &  
\end{alignat}
The above distinction is quite clear when we consider linear representations of non abelian groups in which case $\mathrm{S}$ is a vector space $\mathbf{V}$ and the group of transformation 
$\mathcal{K}_\mathrm{S}$ is $\mathrm{Hom}(\mathbf{V},\mathbf{V})$. It is also quite clear in the case of non linear representations as the case of the fractional linear transformations considered in previous sections. It becomes instead subtle and slightly confusing when we deal with abelian translation groups like $\mathbb{R} \times \mathbb{R}$ on another linear space of dimension two $\mathbb{R}^\prime \times \mathbb{R}^\prime$. Indeed both the group and the space on which it acts have the same identical structure and one is tempted to identify the representation space with the group itself. One should not do this in our case because the map (\ref{cavernicolo}) that becomes (\ref{frittella}) when restricted to the integers, is not a group-homomorphism but only a map from a differentiable manifold
(in this case from the flat euclidian $\mathbb{R}^2$ to another manifold, specifically the symmetric space $\mathcal{M}^{CV}_{\mathrm{subTS}}$ (see eq.(\ref{caseA})) 
Hence what we have is a group of mappings from the image in $\mathcal{M}^{CV}_{\mathrm{subTS}}$ of the differentiable manifold $\mathbb{R}^2$ to itself that is defined as follows:
\begin{alignat}{4}
\label{tipomappo}
 &\quad \null \quad& \forall r,s \in \underbrace{\mathbb{R}^2}_{\text{group}} &\quad K(r,s)   &\quad : \quad & \underbrace{\mathcal{I}(\mathbb{R}^2)}_{\subset \mathcal{M}^{CV}_{\mathrm{subTS}}} \, \longrightarrow \, \underbrace{\mathcal{I}(\mathbb{R}^2)}_{\subset \mathcal{M}^{CV}_{\mathrm{subTS}}} \nonumber\\
  \forall x,y \in \underbrace{\mathbb{R}^2}_{\text{diff. manif.}}&\quad , \quad & \forall r,s \in \underbrace{\mathbb{R}^2}_{\text{group}} &\quad 
  K(r,s) &\quad  : \quad & \mathcal{I}(x,y) \, \longrightarrow \, 
  \mathcal{I}(x+r,y+s)
\end{alignat}
The important thing is the following: that defined in eq.(\ref{tipomappo}) is a \textbf{group homorphism} because:
\begin{eqnarray}\label{gruppettando}
  K(r,s)\circ K(a,b) & = & K(r+a,s+b) \nonumber\\
  K(0,0) & = & \text{Identity map}
\end{eqnarray}
yet the map $\mathcal{I}(x,y)$ is not a group homorphism, just only a map from $\mathbb{R}^2$ regarded as a differentiable manifold into another bigger one. 
\par
When we restrict everything to the integers, the group  $K(\mathbb{Z}\times \mathbb{Z})$ acts on the image $\mathcal{I}(\Lambda_{q}) \subset \mathcal{M}^{CV}_{\mathrm{subTS}}$ of the euclidian lattice $\Lambda_{sq}$ in a homomorphic way to the action of $\mathbb{Z}\times \mathbb{Z}$ on $\Lambda_{sq}$. Together with the previously discussed symmetry with respect to the image of 
the dihedral group $\mathrm{Dih_{4}}$ this suffices to claim that $\mathcal{I}(\Lambda_{q})$ has the same group of symmetries as the euclidian lattice $\Lambda_{q}$ and that all such symmetries are realized as isometries of the ambient manifold. 
\section{The subTS fibers as a normal subgroup of the full solvable group}
\label{bartolomeus}
Before turning to the explicit construction of the convolution operation in the setup of the C-TS CaHNNs we stop to reconsider the structure of the subTS fiber bundle from the point of view of the solvable Lie groups. Such a viewpoint was already preliminarily discussed in the foundational paper \cite{pgtstheory}, yet it is very much illuminating to reconsider it in view of the above established embedding of the square lattice. 
\par
Let us start from the explicit form of the solvable coset representative of the input layer as given in eq.(\ref{arcangelo}) and let us pose:
\begin{equation}\label{posiziono}
  w_1\to 0, \, w_2 \to 0,\,  w_3 \to 0, \quad ; \quad w_4 \to \rho , \quad ; \quad  w_{5,i} \to p_i \quad , \quad w_{6,i} \to q_i \quad ; \quad (i=1,2,3)
\end{equation}
We obtain a matrix with 7-parameters:
\begin{equation}\label{siebenparam}
 \mathrm{LQ}_{7}\left(\rho ,p_i,q_i\right) \, = \, \left(
\begin{array}{ccccccc}
 1 & 0 & \frac{p_1}{\sqrt{2}} & \frac{p_2}{\sqrt{2}} & \frac{p_3}{\sqrt{2}} &
   \frac{1}{8} \left(4 \sqrt{2} \rho -4 \left(p_1 q_1+p_2 q_2+p_3
   q_3\right)\right) & \frac{1}{4} \left(-p_1^2-p_2^2-p_3^2\right) \\
 0 & 1 & \frac{q_1}{\sqrt{2}} & \frac{q_2}{\sqrt{2}} & \frac{q_3}{\sqrt{2}} &
   \frac{1}{4} \left(-q_1^2-q_2^2-q_3^2\right) & -\frac{\rho }{\sqrt{2}} \\
 0 & 0 & 1 & 0 & 0 & -\frac{q_1}{\sqrt{2}} & -\frac{p_1}{\sqrt{2}} \\
 0 & 0 & 0 & 1 & 0 & -\frac{q_2}{\sqrt{2}} & -\frac{p_2}{\sqrt{2}} \\
 0 & 0 & 0 & 0 & 1 & -\frac{q_3}{\sqrt{2}} & -\frac{p_3}{\sqrt{2}} \\
 0 & 0 & 0 & 0 & 0 & 1 & 0 \\
 0 & 0 & 0 & 0 & 0 & 0 & 1 \\
\end{array}
\right)
\end{equation}
The set of triangular matrices in eq.(\ref{siebenparam}) forms a group and hence a subgroup of the solvable group $\mathcal{S}_{[2,2+3]}$. Indeed we have
\begin{equation}\label{prodottodilegge}
  \mathrm{LQ}_{7}\left(\sigma ,a_i,b_i\right)\cdot\mathrm{LQ}_{7}\left(\tau ,c_i,d_i\right)\, = \, \mathrm{LQ}_{7}\left(\sigma+\tau+\frac{1}{\sqrt{2}}\sum_{i=1}^3 (a_i\,c_i) ,\,\, a_i+c_i,\,b_i+d_i\right)
\end{equation}
The above construction can be immediately generalized to the case of all solvable groups $\mathcal{S}_{[2,2+p]}$ and we conclude that we always have a subgroup $\mathrm{LQ}_{2p+1}\subset\mathcal{S}_{[2,2+p]}$ structured as the obvious generalization of eq.(\ref{siebenparam}) 
The subgroup $\mathrm{LQ}_{2p+1}$ is always a normal subgroup:
\begin{equation}\label{sublime}
  \mathrm{LQ}_{2p+1}\,\triangleleft \,\mathcal{S}_{[2,2+p]}
\end{equation}
as it can be directly verified in the case $p=3$, which is a paradigm  for all  other values of $p$. Indeed we have:
\begin{eqnarray}\label{cordolito}
 &&\mathbb{L}_{2,2+p|v}(\mathbf{w}) \cdot\mathrm{LQ}_{2p+1}\left(\sigma ,p_i,q_i\right)\cdot \mathbb{L}^{-1}_{2,2+p|v}(\mathbf{w}) \, = \, \mathrm{LQ}_{2p+1}\left(\tau ,a_i,b_i\right) \nonumber\\
 &&a_i \,=\, e^{w_1} p_i+\frac{e^{w_2} w_3 }{\sqrt{2}}\,q_i \quad (i=1,\dots,p)\nonumber\\
 && b_i \, = \, e^{w_2} q_i \quad \quad \quad \quad \quad \quad \,\,(i=1,\dots,p)\nonumber\\
 &&\tau \, = \, \frac{e^{w_2}}{\sqrt{2}}\, \sum _{i=1}^p w_{6,i} \left(e^{w_1} 
   p_i-q_i\right)\,+\,\frac{1}{4} e^{2 w_2} w_3 \,\sum _{i=1}^p q_i^2+\rho\, e^{w_1+w_2}
\end{eqnarray}
It follows from eq.(\ref{sublime}) that the quotient:
\begin{equation}\label{cribbio}
\mathrm{Quot}_{3} \, \equiv \, \frac{\mathcal{S}_{[2,2+p]}}{\mathrm{LQ}_{2p+1}}
\end{equation}
is a group. The quotient group $\mathrm{Quot}_{3}$ is not the solvable group $\mathcal{S}^{CV}_{\mathrm{subTS}}$ metrically equivalent to the symmetric space eq.(\ref{ferramenta}), but 
$\mathrm{Quot}_{3}$ turns out to be the quotient of  $\mathcal{S}^{CV}_{\mathrm{subTS}}$ with respect to a specific  normal subgroup $\mathcal{N}_{1} \lhd \mathcal{S}^{CV}_{\mathrm{subTS}}$.
\par Let us show this.
Using all the time  the same paradigmatic environment of $S_{[2,2+3]}$ from which we immediately infer the general pattern, the parameterized subgroup
\begin{equation}\label{fantaschione}
  \mathcal{S}^{CV}_{\mathrm{subTS}} \, \subset \, \mathcal{S}_{[2,2+p]} 
\end{equation}
is obtained from the solvable coset representative $\mathbb{L}_{2,2+p|v}(w)$  setting:
\begin{equation}\label{sposaliziobarbaro}
  w_{5,i} \,  \to \, 0 \quad ; \quad w_{6,i} \, \to \, 0
\end{equation}
For $p=3$ we obtain the following matrix:
\begin{equation}\label{camalloduporto}
  \mathbb{L}_{\mathrm{subTS}|v}(\mathbf{w}) \, = \, 
  \left(
\begin{array}{ccccccc}
 e^{w_1} & \frac{e^{w_2} w_3}{\sqrt{2}} & 0 & 0 & 0 & \frac{e^{-w_2}
   w_4}{\sqrt{2}} & -\frac{1}{2} e^{-w_1} w_3 w_4 \\
 0 & e^{w_2} & 0 & 0 & 0 & 0 & -\frac{e^{-w_1} w_4}{\sqrt{2}} \\
 0 & 0 & 1 & 0 & 0 & 0 & 0 \\
 0 & 0 & 0 & 1 & 0 & 0 & 0 \\
 0 & 0 & 0 & 0 & 1 & 0 & 0 \\
 0 & 0 & 0 & 0 & 0 & e^{-w_2} & -\frac{e^{-w_1} w_3}{\sqrt{2}} \\
 0 & 0 & 0 & 0 & 0 & 0 & e^{-w_1} \\
\end{array}
\right)
\end{equation}
The above mentioned one dimensional subgroup $\mathcal{N}_{1}$ is obtained from $\mathbb{L}_{\mathrm{subTS}|v}(\mathbf{w})$ by setting:
\begin{equation}\label{ronfronf}
  w_1 \, \to \, 0, \quad w_2 \, \to \, 0, \quad w_3 \, \to \, 0 \quad w_4 \, \to \, \mu
\end{equation}
The matrices:
\begin{equation}\label{confetto}
  \mathrm{LN}_1(\mu) \, = \, \left(
\begin{array}{ccccccc}
 1 & 0 & 0 & 0 & 0 & \frac{\mu }{\sqrt{2}} & 0 \\
 0 & 1 & 0 & 0 & 0 & 0 & -\frac{\mu }{\sqrt{2}} \\
 0 & 0 & 1 & 0 & 0 & 0 & 0 \\
 0 & 0 & 0 & 1 & 0 & 0 & 0 \\
 0 & 0 & 0 & 0 & 1 & 0 & 0 \\
 0 & 0 & 0 & 0 & 0 & 1 & 0 \\
 0 & 0 & 0 & 0 & 0 & 0 & 1 \\
\end{array}
\right)
\end{equation}
constitute a normal subgroup of $ \mathcal{S}^{CV}_{\mathrm{subTS}}$ since:
\begin{eqnarray}\label{filiberto}
 \mathrm{LN}_1(\lambda)\cdot\mathrm{LN}_1(\mu)  &=& \mathrm{LN}_1(\lambda+\mu) \nonumber \\
  \mathbb{L}_{\mathrm{subTS}|v}(\mathbf{w})\cdot\mathrm{LN}_1(\mu)  \cdot\mathbb{L}^{-1}_{\mathrm{subTS}|v}(\mathbf{w}) &=& \mathrm{LN}_1(e^{w_1+w_2}\,\mu) 
\end{eqnarray}
It follows that, being $\mathrm{LN}_1\lhd \mathcal{S}^{CV}_{\mathrm{subTS}}$\footnote{Utilizing a notation rather standard in finite group theory and in particularly in crystallography (see for instance my own book \cite{fre2023book}) the notation $\mathrm{H}\subset \mathrm{G}$ means that $\mathrm{H}$ is a subgroup of $\mathrm{G}$, while $\mathrm{H}\lhd \mathrm{G}$ means that $\mathrm{H}$ is a normal subgroup in $\mathrm{G}$.}, the quotient is a group and indeed we have: 
\begin{equation}\label{perdioniso}
  \mathrm{Quot}_{3} \, \equiv \, \frac{\mathcal{S}^{CV}_{\mathrm{subTS}}}{\mathrm{LN}_1}
\end{equation}
to be compared with eq.(\ref{cribbio}). In addtion one can easily verify that the same $\mathrm{LN}_1$ is also a normal subagroup of $\mathrm{LQ}_{2p+1}$ since:
\begin{equation}\label{formaggetta}
  \mathrm{LQ}_{2p+1}\left(\sigma ,p_i,q_i\right)\cdot\mathrm{LN}_1(\lambda)\cdot\mathrm{LQ}^{-1}_{2p+1}\left(\sigma ,p_i,q_i\right) \, = \, \mathrm{LN}_1(\lambda)
\end{equation}
Hence also the quotient:
\begin{equation}\label{frabistolfo}
  \mathrm{LQ}_{2\,p}^{\mathrm{fib}} \, \equiv \, \frac{\mathrm{LQ}_{2p+1}}{\mathrm{LN}_1}
\end{equation}
is a group and we named it $\mathrm{LQ}_{2p+1}$ since this quotient group can be identified with the fibers of the subTS bundle. Indeed using the property of normal subgroups that the left and the right lateral classes are equivalent we can factorize the solvable group equivalent to the entire symmetric space manifold in the following two equivalent ways:
\begin{equation}\label{duefattoriedunoca}
  \mathcal{S}_{[2,2+p]}\, = \, \mathrm{Quot}_3 \cdot \mathrm{LN}_1 \cdot \mathrm{LQ}_{2\,p}^{\mathrm{fib}} \, = \, \left\{\begin{array}{c}                                                    \mathcal{S}^{CV}_{\mathrm{subTS}}\cdot \mathrm{LQ}_{2\,p}^{\mathrm{fib}} 
   \\
  \text{or} \\
  \mathrm{Quot}_3 \cdot\mathrm{LQ}_{2p+1} 
  \end{array}
   \right.
\end{equation}
Eq.(\ref{duefattoriedunoca}) is very important because it allows 
to view the fiber over each point of the base manifold as the group manifold  of the solvable group  $\mathrm{LQ}_{2\,p}^{\mathrm{fib}}$. Hence a section of the subTS bundle can be defined as a smooth assignement $\mathit{f}(q)\in \mathrm{LQ}_{2\,p}^{\mathrm{fib}}$ of an element of the fiber group in correspondence of each group element $q\in \mathcal{S}^{CV}_{\mathrm{subTS}}$. 
\subsection{An additional relevant property, strategic for convolutional networks}
\label{normalegruppino}
We come next to an additional strategic point that certainly the curious reader is already pondering on. We pose for a moment to reconsider the $r=1$ TS-tower of Hyperbolic planes where the TS fibers are just vectors of the Paint Group $\mathrm{SO(p)}$ and the TS-manifold is the 2-dimensional Poincaré Plane. The reason why $r=1$ is not convenient for effective convolutional networks is that in the Poincaré plane it is impossible to map a square lattice with its faithfully realized euclidian symmetries, while in the $r=2$ case this is, not only possible, rather naturally canonical, as I have shown in previous sections.  However it remains a sort of ambiguity about whereto we should map the color vector forming the pixels, or anything analogous to it in other applications. This ambiguity arises  from the fact that in the vision of the fibration as a set of vector bundles over the same base manifold symmetric space, the standard fibers of all members of the tower are in the representation $(2\mid p)$ of $\mathrm{SO(2)\times SO(p)}$: hence, starting from the input layer $p=3$, it looks like we have a superfluous doubling of the $p=3$ fibers. It seems that we have to toss the coin in order to choose in which of the two paint triplets we have to map the pixel triplet. However, tossing the coin is precisely what I never want to do and is orthogonal to the very spirit of  the whole CaHNN project. In the \textit{top-down approach} every choice must be canonical and it must be suggested by the intrinsic properties of the mathematical structure we are employing. Indeed the correct choice naturally arises in the view of the fibration in terms of solvable Lie groups, namely in terms of Alekseevskyan normal manifolds. The symmetric space is just a Riemannian manifold where the underlying differentiable manifold is the solvable Lie group $\mathcal{S}_{[2,2+p]}$ and the metric is induced by a quadratic form on  its solvable Lie algebra. Obviously such a metric is canonically pulled-back on any subgroup of $\mathcal{S}_{[2,2+p]}$ and in particular on normal subgroups. Then referring to eq.(\ref{duefattoriedunoca}) we see the fibers as associated with the normal subgroup $\mathrm{LQ}_{2p+1}$ which admits the Paint Group as outer automorphism group and has the following two  obvious subgroups:
\begin{alignat}{7}\label{subtropicale}
  \mathrm{LP}_{5\mid p} &\, \subset\,  &\,  \mathrm{LQ}_{2p+1} \, & \quad : \quad & \mathrm{LP}_{5\mid p}(\rho,\,p_i) \,& \, \equiv \, &\,\mathrm{LQ}_{2p+1}(\rho,\,p_i,\,\mathbf{0})\nonumber\\ 
  \mathrm{LP}_{6\mid p} &\, \subset\,  &\,  \mathrm{LQ}_{2p+1} \, & \quad : \quad & \mathrm{LP}_{6\mid p}(\rho,\,q_i) \,& \, \equiv \, &\,\mathrm{LQ}_{2p+1}(\rho,\,\mathbf{0},\, q_i)
\end{alignat}
That those defined in equation (\ref{subtropicale}) are subgroups follows from the following explicit and very simple calculations:
\begin{alignat}{3}\label{temperato}
  \mathrm{LP}_{5\mid p}(\rho,\,p_i)\cdot\mathrm{LP}_{5\mid p}(\sigma,\,r_i) & \, = \, & \mathrm{LP}_{5\mid p}(\rho+\sigma,\,p_i+r_i) \nonumber \\
  \mathrm{LP}_{6\mid p}(\rho,\,q_i)\cdot\mathrm{LP}_{6\mid p}(\sigma,\,s_i) & \, = \, & \mathrm{LP}_{6\mid p}(\rho+\sigma,\,q_i+s_i) 
\end{alignat}
which implies that both are subgroups of the full solvable group $\mathcal{S}_{[2,2+p]}$, metrically equivalent to the symmetric space:
\begin{equation}\label{sdogano}
  \mathrm{LP}_{5\mid p} \, \subset \, \mathcal{S}_{[2,2+p]} \quad ; \quad \mathrm{LP}_{6\mid p} \, \subset \, \mathcal{S}_{[2,2+p]}
\end{equation}
Yet the important question is whether they are also normal subgroups. The answer is that $\mathrm{LP}_{5\mid p}$ is a normal subgroup, while $\mathrm{LP}_{6\mid p}$  is not normal. The proof is simple and immediate. If we calculate the conjugation of a generic element $\mathrm{LP}_{5\mid p}(\rho,\,a_i)$ with respect to the full solvable coset representative as given in eq.(\ref{arcangelo}) we find:
\begin{equation}\label{normaloide}
  \mathbb{L}_{2,5|v}(\mathbf{w})\cdot\mathrm{LP}_{5\mid p}(\rho,\, a_i)\cdot \mathbb{L}_{2,5|v}^{-1}(\mathbf{w}) \, = \,\mathrm{LP}_{5\mid p}\left(\frac{e^{w_1+w_2} \left(\sum _{i=1}^p a_i w_{6,i}+\sqrt{2} \rho
   \right)}{\sqrt{2}},\,e^{w_1} a_i\right) 
\end{equation}
so that:
\begin{equation}\label{krugatorko}
  \mathrm{LP}_{5\mid p} \, \lhd \, \mathcal{S}_{[2,2+p]}
\end{equation}
while if we calculate the conjugation of a generic element $\mathrm{LP}_{6\mid p}(\rho,\,q_i)$ of the other subgroup we obtain:
\begin{eqnarray}\label{specialoide}
  \mathbb{L}_{2,5|v}(\mathbf{w})\cdot\mathrm{LP}_{6\mid p}(\rho,\, q_i)\cdot \mathbb{L}_{2,5|v}^{-1}(\mathbf{w}) & = & \,\mathrm{LQ}_{2p+1}\left(\tau,\, a_i, \, b_i\right) \, \notin \, \mathrm{LP}_{6\mid p} \nonumber\\
  a_i & = & \frac{e^{w_2} w_3 q_i}{\sqrt{2}} \, \neq \, 0\nonumber\\
  b_i & = & e^{w_2} q_i \nonumber\\
  \tau & = & \frac{e^{w_2} \left(-4 \sum _{i=1}^p q_i w_{6,i}+\sqrt{2} \sum _{i=1}^p e^{w_2}
   w_3 q_i^2+4 \sqrt{2} \rho  e^{w_1}\right)}{4 \sqrt{2}}
\end{eqnarray}
so that:
\begin{equation}\label{sputacchione}
\mathrm{LP}_{6\mid p} \, \subset \, \mathcal{S}_{[2,2+p]}  \quad ; \quad  \mathrm{LP}_{6\mid p} \, \ntriangleleft \, \mathcal{S}_{[2,2+p]}
\end{equation}
This fundamental structural asymmetry between the two subgroups 
$\mathrm{LP}_{5\mid p}$ and $\mathrm{LP}_{6\mid p}$ decides in a canonical way the issue: the paint-fiber is to be mapped to the normal subgroup $\mathrm{LP}_{5\mid p}$.
\section{The convolution operations in C-TS CaHNNs}
\label{convoloanozze}
We come finally to the convolution operation. Thanks to the arguments developed in the previous section the fundamental issue that determines all the rest of the available bricks for the various architecture designs, namely the mapping of a pixel-matrix to the  first layer is decided and we summarize it in the next section. 
\subsection{Mapping of a pixel matrix to the Input Layer} 
\label{mappapiscella}
As I already had the opportunity to stress in previous sections, the development of this theory of \textbf{C-TS CaHNNs}, from the very beginning of my work on it, proceeded and proceeds in parallel with an extension of the basic MATHEMATICA code on Calabi Vesentini manifolds, named \textbf{CVPlatformxx.nb}\footnote{the last two letters account for the version number and the most recent value of xx is already 24} that includes \textit{specialized, calibrated and tested routines}, implementing all the theoretical formulae, algorithms and procedures mentioned in the main text of the present paper. A utility,  written as well in Wolfram language and named \textbf{ConvoTSCaHNNProj.nb}, is also being gradually developed, to implement the various stages of the explicitly constructed future neural network. In this way all the conceptions the reader is meeting in my theoretical exposition \textit{are already concrete, computer implemented building blocks} to be used in architecture design and experimentation. 
\par
This is in particular true of the key ingredient of the whole new theory of TS convolutional networks, namely the injection 
of a digital image into the Input Layer defined in eq.(\ref{firtolisko}). Actually as I established in the previous section \ref{normalegruppino} the injection of the digital image occurs into the Riemannian submanifold of $\mathcal{M}^{[2,3]}_{CV}$ defined below:
\begin{eqnarray}\label{digestive}
  \mathcal{M}^{0}_{5} & \equiv & \left(\mathrm{LP_{5|3}}, \iota^\star[g^{CV}]\right) \nonumber \\
  \iota & : & \mathrm{LP_{5|3}} \, \stackrel{\iota}{\hookrightarrow} \, \mathcal{S}_{[2,2+3]}
\end{eqnarray}
where $\iota$ is the injection map of the normal subgroup $\mathrm{LP_{5|3}}$ into the full solvable group $\mathcal{S}_{[2,2+3]}$ (see eq.(\ref{subtropicale})) and $g^{CV}$ denotes the Calabi-Vesentini metric defined on the group-manifold of $\mathcal{S}_{[2,2+3]}$ by the corresponding symmetric space $\mathrm{SO(2,5)/SO(2)\times SO(5)}$. In this way $\iota^\star[g^{CV}]$ is the pull-back on the normal subgroup $\mathrm{LP_{5|3}}$ of the Calabi-Vesentini metric of 
$\mathcal{M}^{[2,3]}_{CV}$. 
\par 
In solvable coordinates $\mathbf{w}$ the injection map of the $7$-dimensional normal subgroup $\mathrm{LP_{5|3}}$ into the $10$-dimensional solvable group $\mathcal{S}_{[2,2+3]}$ is very easily described: it corresponds to setting $w_{6,i=1,2,3} \, = \,0$. Hence the injection of a digital image into $\mathrm{LP_{5|3}}$ corresponds to determining the $7$ coordinates $w_1,w_2,w_3,w_4,w_{5,i=1,2,3}$ in terms of image data.
\par
This is what the special routine \textbf{injectpix} inscribed in the utility resource \textbf{ConvoTSCaHNNProj.nb} and relying on all the apparatus of the \textbf{CVPlatformxx.nb} background code, explicitly does.
\par
\begin{figure}[htb]
 \begin{center}
\includegraphics[width=9cm]{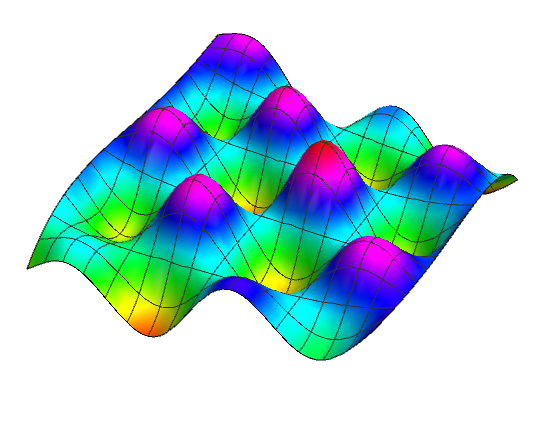}
\caption{\label{balletto} In this figure I show, transformed into a \text{*.png} format, the Graphics3D object named , created by Mathematica as the Plot3D of the function (\ref{guglielmotell}).}
\end{center}
\end{figure}

Given the file of a digital picture  \textbf{filename}, for instance the Graphics3D object, named \textbf{ballus},  of fig.\ref{balletto}
that represents the plot on the square $|x|\leq 1,\,|v|\leq 1$ of the function:
\begin{equation}\label{guglielmotell}
  f(x,y) \, = \, \frac{1}{4} \left(x^4-2 x y^3-y^4\right)+\frac{\sin (2 \pi  x) \cos
   (2 \pi  y)}{x^2+y^2+1}
\end{equation}
the Wolfram language command \textbf{ImageData[ballus]} creates
a numerical object, internally named \textbf{dolly} in the quoted 
injection routine. The object \textbf{dolly} is an $\mathbf{x}\times\mathbf{y}$ matrix, each  of whose entries $\mathbf{dolly}_{ij}$ is a $3$-vector $\{r,g,b\}$ of real numbers, representing the color code at position $ij$. In  the case of the example $\mathbf{ballus}$, $\mathbf{x} \, = \, 292$ and $\mathbf{y}=360$. The first simple, yet essential, task for the routine \textbf{injectpix} is that of converting the pair of integers $ij$, expressing the row and the column of the pixel in the dolly-matrix,  into a pair of integers $(m,n)$, expressing the position of the color-pixel in a square lattice, centered at the center of the digital-image. The obvious solution is:
\begin{equation}\label{marengo}
  (m,n) \, = \, \left(i-\frac{\mathbf{x}}{2},\, j-\frac{\mathbf{y}}{2}\right)
\end{equation}
As a next step, the injection routine utilizes the \textbf{Module} in Wolfram language, included in the \textbf{CVPlatformxx.nb} code and named \textbf{ImLatto[m,n]},
that explicitly realizes the map (\ref{frittella}) yielding the
subTS reduced Siegel plane point corresponding to $(m,n)$:
\begin{equation}\label{carmelitanoscalzo}
  \mathcal{I}(m,n) \, = \, \left(\begin{array}{cc}
                                   z_{(m,n)} & 0 \\
                                   0 & \zeta_{(m,n)} 
                                 \end{array}
  \right)
\end{equation}
The final step is provided by the joint use of eq.s(\ref{zetgreczetom}) and (\ref{TSproiettattus}) that can be summarized as follows:
\begin{eqnarray}\label{mncodino}
  z_{(m,n)} & = & \frac{1}{\sqrt{2}}\, w_4(m,n) + \mathit{i} \, \exp\left[w_1(m,n)+w_2(m,n)\right] \nonumber\\
  \zeta_{(m,n)} & = & -\frac{1}{\sqrt{2}}\, w_3(m,n) + \mathit{i} \, \exp\left[w_1(m,n)-w_2(m,n)\right]
\end{eqnarray}
whose inversion is a trivial task yielding the explicit expression of the solvable coordinates $w_{1,2,3,4}(m,n)$ as functions of the integers $(m,n)$. 
\par
The last three solvable coordinates $\mathbf{w}_5(m,n)\, = \,w_{5,i=1,2,3}(m,n)$ are just the corresponding pixel vectors:
\begin{equation}\label{fragesualdo}
  \mathbf{w}_{5}(m,n) \, \equiv \, \mathbf{dolly}_{m+\frac{\mathbf{x}}{2},\, n+\frac{\mathbf{y}}{2}} 
\end{equation}
In this way, to the $\mathbf{x}\times \mathbf{y}$ entries of the pixel matrix the routine \textbf{injectpix} associates a collection of  $\mathbf{x}\times \mathbf{y}$, $7$-vectors  internally named \textbf{solvovec}:
\begin{equation}\label{fracastoro}
 \mathbf{solvovec}(m,n) \, = \,\left\{w_1, w_2, w_3, w_4, w_{5,i}\right\}(m,n)
\end{equation}
corresponding to as many elements of the normal solvable subgroup $\mathrm{LP_{5|3}}\lhd \mathcal{S}_{[2,2+3]}$ and hence to as many points of the Input Layer (\ref{firtolisko}). The fact that such collection of points explicitly depends on the two numbers $(m,n)$ means that the collection of points \textbf{solvovec} is just the discretization of a $2$-dimensional surface immersed in the $7$-dimensional ambient space. Furthermore the additional property that the same two numbers $(m,n)$ uniquely identify a point in the subTS manifold and a three vector in the TS fiber over such point implies that
\textbf{solvovec} is a discretization of a \textbf{section of the subTS fiber-bundle}.  
\par
\begin{figure}[htb]
 \begin{center}
\includegraphics[width=8cm]{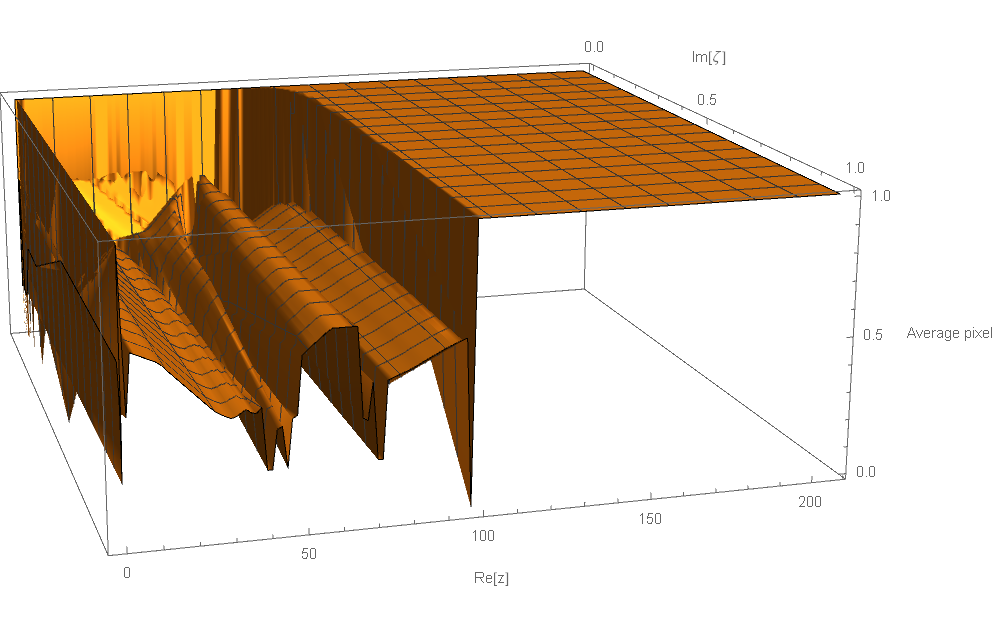}
\includegraphics[width=8cm]{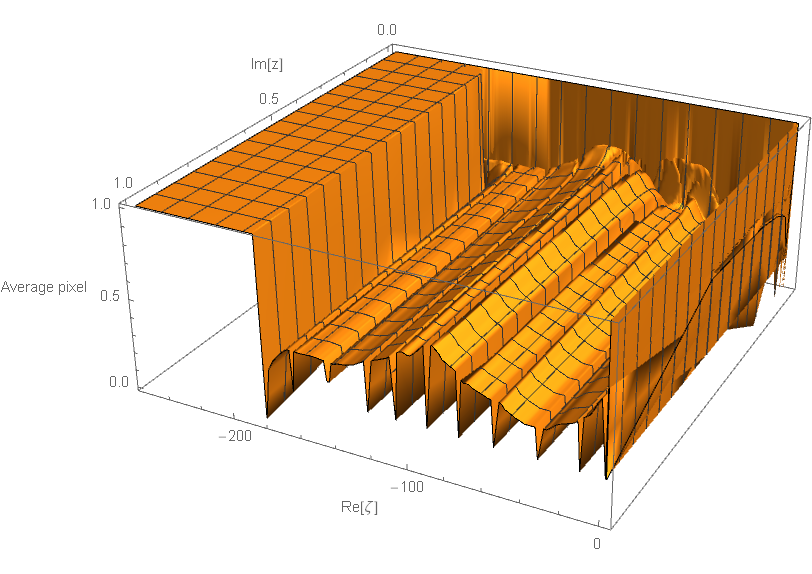}
\includegraphics[width=8cm]{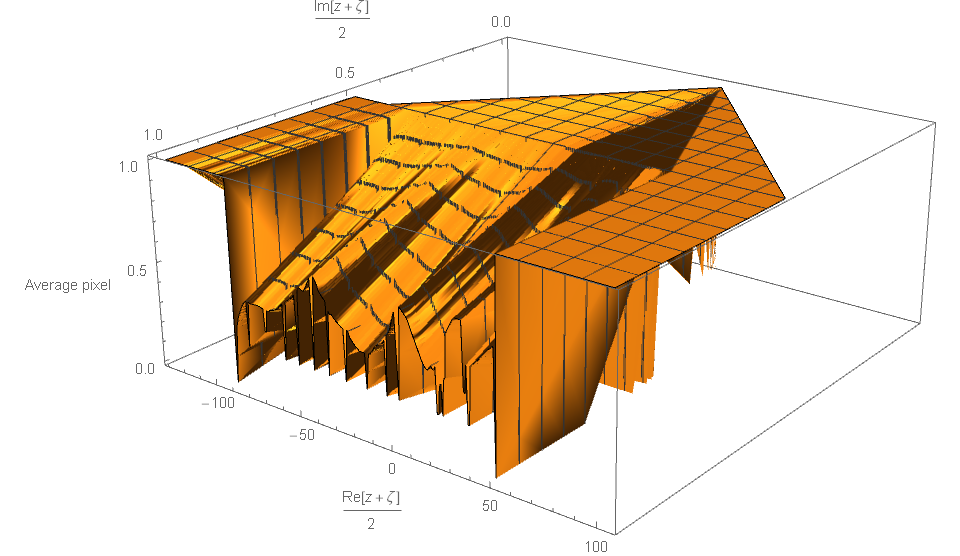}
\caption{\label{colombus} The explanation of the here presented projections of the section immersion in the considered seven dimensional manifold is given in the main text. }
\end{center}
\end{figure}

It is very difficult and ambiguous how to visualize a section of a rank $3$ vector bundle over a $4$-dimensional base space, yet some appreciation of its shape can be obtained from the pictures I presented in fig.\ref{colombus}. The coordinates of the $4$-dimensional base manifold can be taken as the four real numbers $\mathrm{Re}[z],\mathrm{Re}[\zeta],\mathrm{Im}[z],\mathrm{Im}[\zeta]$
and as fiber coordinate one can take the average of the pixel vector $\frac{w_{5,1}+w_{5,2}+w_{5,3}}{3}$. Then we can visualize by the Mathematica command ListPlot3D the interpolation of the discretized section in several different projections of the base manifold. I chose three of them, namely over the plane $\mathrm{Re}[z],\mathrm{Im}[\zeta]$, viceversa over the plane $\mathrm{Re}[\zeta],\mathrm{Im}[z]$ and finally over the oblique plane $\mathrm{Im}[\frac{z+\zeta}{2}],\mathrm{Re}[\frac{z+\zeta}{2}]$.
These projections are what  is shown fig.\ref{colombus} 
\subsection{The convolution and the filters}
\label{filtrodelgas}
Thus I have finished collecting and conceptually reorganizing all the ingredients necessary to give a precise and computational form to  eq. (\ref{occolrat2}) expressing the convolution operation. We  just have to specify what is the general form of a filter. With reference to eq.(\ref{fracastoro}) of the previous section \ref{mappapiscella} a section of the bundle immersed in the Input Layer $\mathcal{M}^{CV}_{2,3}$ is the solvable coordinate vector:
\begin{equation}\label{granatero}
  \boldsymbol{\mathit{f}}^{J=1}_1(m,n)\, = \,\left\{\underbrace{w_1(m,n),w_2(m,n),w_3(m,n),w_4(m,n)}_{\equiv \mathbf{w}(m,n)},\, w_{5,i}=\mathfrak{p}_i(m,n)\right\}
\end{equation}
where for simplicity the pixel vector at position $(m,n)$ of the lattice has been denoted $\mathfrak{p}_i(m,n)$. More abstractly we can say that $\boldsymbol{\mathit{f}}^{J=1}_1(m,n)$ identifies an element of the solvable group $\mathrm{LP_{5|J=1}}$.
\par
In full generality a filter $\boldsymbol{\mathit{h}}^{J}$ of spin $J$ on the first layer is a completely analogous bundle section:
\begin{equation}\label{bandolero}
  \boldsymbol{\mathit{h}}^{J}_1(m,n)\, = \,\left\{\underbrace{w_1(m,n),w_2(m,n),w_3(m,n),w_4(m,n)}_{\equiv \mathbf{w}(m,n)},\,w_{5,i}=\mathfrak{q}_i(m,n), \quad (i=1,\dots,2J+1)\right\}
\end{equation}
where the $2J+1$ numbers $\mathfrak{q}_i(m,n)$ appearing in eq.(\ref{bandolero}) are parameters,  chosen randomly to begin with, then to be learned through the learning process of the network.
\par
The following points have to be considered accurately by the reader:
\begin{description}
  \item[1)] The coordinates $w_{1,2,3,4}(m,n)$ are the same in the section $\boldsymbol{\mathit{f}}^{J=1}(m,n)$ encoding the original image and in the filter $\boldsymbol{\mathit{h}}^{J}(m,n)$. This means that the filter is a different section of a bundle having exactly the same base manifold.
  \item[2)] The filter is regarded as a section of a fiber bundle where the standard fiber is the $2J+1$ dimensional carrier space of an irreducible representation of spin $J$ of the gauge group $\mathrm{SO(3)}$. (As I stress later on, in appendix \ref{Jtensora} I  shortly present the Mathematica routine \textbf{paintso3embed} that produces an aligned basis of $\mathrm{SO(3)}$ generators in every chosen $J$-irrep.)
  \item[3)] For immediate algorithmic convenience we have considered the numbers $(m,n)$ to be integers, yet recalling our discussions of section \ref{latticinoreale} the $\mathcal{I}$-map in eq.(\ref{cavernicolo}) is well defined for the entire $\mathbb{R}^2$ plane. Hence, while the encoding of the pixels $\boldsymbol{\mathit{f}}^{J=1}(m,n)$ represents the discretization of some unknown continuous bundle section,  the filter, instead, if it turns out to be convenient, can be regarded as a continuous bundle section by specifying: 
      \begin{equation}\label{funture}
        \mathfrak{q}_i(x,y) \, = \, \mathit{k}_i\left(x,y,\boldsymbol{\lambda}\right)
      \end{equation}
     as parameterized functions of the two coordinates $(x,y)$. In this case  target of the learning process become the parameters $\boldsymbol{\lambda}$.  
  \item[4)] Whatever the preferred way of writing the filter might be, its mission is that of a local probe of the picture structure, so that it must have the property that for $|m|,|n| \geq N_{max}$, where $N_{max}$ is an integer of the order of a few units like $3,4,\dots,9$,  
      $\mathfrak{q}_i(m,n)\, = \, 0$ must vanish.
  \item[5)] Using the appropriate Mathematica routine 
  \textbf{tensorando2} illustrated in appendix \ref{Jtensora}, from the bilocal tensor product 
  \begin{equation}\label{turnedo}
   \boldsymbol{\mathcal{O}}(r,s,m,n)\, \equiv \, \boldsymbol{\mathfrak{p}}^{J=1}(m+r,n+s)\otimes \boldsymbol{\mathfrak{q}}^{J=\mathcal{J}}(m,n)
  \end{equation}
  we obtain the decomposition:
  \begin{equation}\label{fragilistico}
    \boldsymbol{\mathcal{O}}(r,s,m,n) \, = \,\boldsymbol{\mathcal{O}}^{\mathcal{J}+1}(r,s,m,n)\, \oplus \,
   \boldsymbol{\mathcal{O}}^{\mathcal{J}}(r,s,m,n)\, \oplus \,\boldsymbol{\mathcal{O}}^{\mathcal{J}-1}(r,s,m,n)
  \end{equation}
  and the convolution, defined as: 
  \begin{equation}\label{carpollino}
    \left(\boldsymbol{\mathit{f}}\star\boldsymbol{\mathit{h}}\right)(m,n) 
    \, \equiv \, \left\{\mathbf{w}(m,n), \sum_{r,s}\boldsymbol{\mathcal{O}}(r,s,m,n)\right\} 
  \end{equation}
  decomposes, according to eq.(\ref{fragilistico}), into the sum of three different sections, with different spin $J$,  each of which is canonically mapped to a different a manifold of the  tower (\ref{frollino}) 
\end{description}
\section{Conclusions: what I achieved, the multivariate architectures of  C-TS CaHNNs and  what remains to be done.}
\label{sbrodolando}
Let me now summarize what I have achieved with the present paper and spell out  what its main conception and perspective follow-up  are.
\subsection{The general framework}
\label{genframwrk}
First of all, it is essential to remind the reader of the location of this piece of work inside the much wider framework to which it belongs. Such a frame, that has been finally named CaHNN (Cartan--Hadamard Neural Networks), aims at a progressive reshaping of the whole compound of knowledge that goes under the names of AI and/or Machine Learning in force of a unified main inspiring principle, namely the complete suppression of the point-wise non linearities (sigmoids, ReLU et similia), regarded as the main obstacle to a full geometrical interpretability of the parameter configuration space, target of Learning (the weights and the biases) and, consequently, the primary cause for the lack of a  full-fledged covariance of the mathematical setup constituting the neural network. 
\par
The  conceptual pivot of the proposed overall reform is provided by:
\begin{description}
  \item[A)] First the  distillation of the basic principles of Neural Networks to be preserved:
      \subitem a.1) The network layers are \textbf{Riemannian manifolds} $(\mathcal{M}_i,g_i)$.
       \subitem a.2) At the basis of ML algorithms there is the representation of relations among data in terms of \textbf{distances} between points in each layer.
      \subitem a.3) The layers must be \textbf{homogenous spaces} because only \textbf{relative distances} among points should matter.
   \item[B)]The recognition that, in force of the above three requests, united with the classical theorems by Cartan, Hadamard and Hopf-Rinow, the layers must be \textbf{Homogeneous Cartan Hadamard Manifolds}, among which the flat euclidian space $\mathbb{E}_{n}\, \sim \, \mathbb{R}^n$, mostly utilized in existing ML algorithms, is the \textit{exceptional degenerate case}, requiring alien ad hoc mechanisms (the activation functions) to introduce  non linearities.
  \item[C)]
   The general property of the \textbf{metric equivalence}, for all the other \textbf{curved} Cartan Hadamard Homogeneous spaces $\mathcal{M}$, with an appropriate \textbf{non abelian Solvable Lie Group} $\mathcal{S}_{\mathcal{M}}$. This completely general property that is strictly associated with curvature allows the principal source of non-linearity to be provided by the exponential map from the solvable Lie algebra $Solv_{\mathcal{M}}$ to the corresponding solvable Lie group $\mathcal{S}_{\mathcal{M}}$. The limiting case of Euclidian space kills curvature and makes the solvable Lie group abelian so that non-linearity disappears.     
\end{description}
Clearly the work programme for such a reform plan is quite vast and complex since, one-by-one, all the main chapters of the ML constructions that were developed in the last two decades of ML literature have to be analyzed in their foundational and functional aspects, to be  then reconstructed in a new shape that should be aligned with the general principles recalled above.  So far the simple feed-forward neural networks have been the main focus of attention \cite{pgtstheory,TSnaviga,homononsymmetric}, while, in anticipation of a revision of unsupervised networks, post-training analysis and in the perspective of generative AI, a quite large and completely original work on Information Geometry and Geometrical Thermodynamics on Homogeneous Cartan Hadamard manifolds has been done in \cite{geotermico,secondtemperature,terzatemperatura}. The present paper addresses the issue of Convolutional Neural Networks and is a first contribution to their reform along the above recalled general principles. I will next address the specific problems met in this province of knowledge and analyze the results I have obtained in this sub-field, but first I think it appropriate to recall the pillars of my method that is generically applied in the development of the whole reform-programme.
\subsection{The Method}
\label{metodista}
As I already had the opportunity to observe in some of the footnotes inserted in the main text, I follow systematically the \textit{top-down approach to applications}, opposed  to the \textit{ad hoc bottom-up appraoch},  most common in the engineering world. In this second approach, mathematics, even a quite elaborate one, can be used, but its items, conceptions and structures are selected on the basis of their usefulness for the practical goal that is, case by case, pursued; the logic of the actual construction, be it hardware or software, is the dominant actor in such a game. That logic necessarily arises from previous construction experiences and,  unconsciously, introduces strong prejudices on the architectural structure to be realized. Obviously, these procedures  preclude a priori any drastic reshuffling of the architectural design and lead to the coexistence, in the engineering melting pot, of a mixture of 
poorly coherent mathematical structures. It is while following the \textit{bottom-up approach}, both in engineering and other applied sciences, that tricks, sometimes genial, yet always only tricks, do occasionally  appear. On the contrary the \textit{top-down approach to applications} never produces tricks of any sort. As I already stressed above, the prerequisite for the \textit{top-down approach} is a critical analysis of the existing constructions, their reduction to skeleton-schemes, as general as possible, the uplifting of such skeletons to abstract mathematical paradigms and then an exhaustive exploration of all the mathematical structures pertaining to such paradigms bringing to the surface all their inter-relations and consequences. It is following the intrinsic mathematical logic
in this upper level that one  naturally finds canonical, yet typically unsuspected, ways of forging bricks and procedures for new architectures and constructions. 
\subsection{The math-paradigm for Convolutional Neural Networks in previous literature}
\label{Oldparadigm} 
The key mathematical paradigm necessary to formalize the \textit{ad hoc finite number sequence operations} that have been originally utilized to set  convolutional neural networks into being, as functioning and, also, very well functioning machines, was already found within the ML community; it refers to the general idea of the network layers as \textit{vector bundles} and to the map between them as a discretized version of an integral transform.  The earlier attempts at a geometrical formulation of neural networks as maps between vector bundles that share the same base manifold, have been reviewed and critically analyzed in subsection \ref{riformula} of the introduction. My main observation in response to these valuable and inspiring contributions was that, as it has happened constantly in ML literature, the appearance of groups and of their action on fiber bundles was strictly anchored to the known symmetries of the specific system under investigation and not to a reshuffling of the mathematical environment able to suppress the point-wise non-linearities that anyhow remained necessary. The case of spherical Neural Network where $\mathrm{SO(3)}$,  viewed as the isometry group of the base manifold (the sphere on which the images to be processed were supposed to be drawn) is the instance which came closer to the viewpoint at the basis of the present paper, yet for occasional reasons \textit{i.e.} spherical images, and not because of a general principle. Anyhow, just because of the curvature of the sphere, although with the wrong sign (positive instead of negative), the case of spherical neural networks demonstrated via decomposition into \textbf{spherical harmonics} (named by the authors \textbf{non commutative Fourier analysis}) that non linearity can emerge globally and canonically without the use of point-wise ad hoc activations \textbf{iff you just dismiss flat euclidian spaces}.  
\subsection{The C-TS math-paradigm for Convolutional Neural Networks}
\label{CTSparadigm}
The first main point of this paper, already somehow sketched, but not duely developed in \cite{tassellandum} is the identification of the correct sequence of vector bundles that form the geometrical environments for the layer of a Cartan convolutional neural network. These latter, at least in the common case of application to photo classification and manipulation, are the members of the CV tower of spaces mentioned in eq.(\ref{totcaseA}). The essential aspects inherent to this motivated choice are the following ones:
\begin{enumerate}
  \item Although the total space is a symmetric space, the projection inducing the bundle structure is not the projection from the group $\mathrm{SO(2,2J+3)}$ to its maximal compact subgroup $\mathrm{SO(2)\times SO(2J+3)}$ (see eq.(\ref{caprifoglio})) as it was proposed in the ML literature \cite{cohen2020generalthe,Aronsson2022}\footnote{Remember, however, that in such proposals, the numerator group $\mathrm{G}$ was always taken to be compact as in the case of Spherical Neural Networks, rather than non compact as it is our case because of all what we said about non-compactness and Cartan Hadamard manifolds. Furthermore the Tits Satake projection does not exist and has non sense for compact groups.} . The relevant projection is instead the \textbf{subTS projection}, defined in eq.(\ref{TSandsubTS}) and organically elaborated and discussed in sect. \ref{CaHNNexplain}. 
  \item The involved groups are non-compact and the symmetric spaces are also non compact having, a priori,  no relation with the symmetries of the considered system, that, typically, is a \textit{2D-picture}. 
  \item The structural group of the vector bundle $\mathrm{SO(2)}\times \mathrm{SO(2J+1)}$ is not a symmetry group of the system under investigation (in particular, in the Input Layer, the Paint Group $\mathrm{SO(3)}$ rotates the entries of the pixel color vector and cannot be a symmetry of the picture!), yet certain special features of a specific photo might correspond to some special symmetry subgroup. In any case the role of the groups is to create the general non-linearity mechanism, not that of symmetry of the studied objects!
  \item The common base manifold for all members of the tower, the non-compact $4$-dimensional space $\mathcal{M}^{CV}_{\mathrm{subTS}}$ defined in eq.(\ref{subbasalto}) has the non-trivial and fundamentally strategic property of admitting a precisely defined $2D$-dimensional sub-manifold that is invariant under the elliptic, Point-Group of the euclidian square lattice. Such discrete group is a subgroup of the compact isometry group of the subTS manifold $\mathcal{M}^{CV}_{\mathrm{subTS}}$. The structure of the discrete group $\Delta_{32,8}\subset \mathrm{Sp(4,\mathbb{Z})}$, originally introduced in \cite{pgtstheory} while studying the discretization of the subgroups of the solvable group $\mathcal{S}_{2,2+p}$, spontaneously suggests the invariant $2D$-dimensional submanifold where to map the square lattice and, correspondingly, indicates how the symmetry of the square lattice are equivariantly realized inside the chosen tower of manifolds. This is one of the best examples of the fertile creativity of the \textbf{top-down approach} and it is discussed in depth in section \ref{deltandosquare}. 
\end{enumerate}
 \subsection{Normal subgroups of the solvable group and convolutions in the C-TS paradigm}
 \label{normalscemo}
 Once the large scale C-TS paradigm has been established, as recalled in the above subsection \ref{CTSparadigm}, the final step, in order to fix a general constructive scheme for concrete convolutional neural networks, consists of:
 \begin{description}
   \item[a)] Specifying the precise rule of data injection in the Input Layer $\mathrm{SO(2,5)/SO(2)\times SO(5)}$.
   \item[b)] Presenting the general form of the convolution operation and the filters.
 \end{description}
 The answer for step \textbf{a)} was provided in subsections
 \ref{normalegruppino} and \ref{convoloanozze} on the basis of normal subgroups of the principal solvable group $S_{[2,2+2J+1]}$ leading to the precise and operative injection operations described in section \ref{mappapiscella} ( eq.s(\ref{marengo}-\ref{fracastoro})) and already all implemented in a specialized MATHEMATICA routine \textbf{injectpix} included in the background NoteBook \textbf{CVPlatformxx.nb} and called by the utility \textbf{ConvoCaHNNProj.nb}.
 \par
 The answer for step \textbf{b)} was provided in subsect.\ref{filtrodelgas} (see in particular eq.s (\ref{bandolero}-\ref{carpollino}) and involves the tensor product of spin $J$-representations of the Paint Group $\mathrm{SO(3)}$.
 \par
 It is important to observe that the choice of the initial layer with Paint Group $\mathrm{G_{Paint}} \, = \,\mathrm{SO(3)}$ is motivated by the convenient fact that in the case of photos, the color-code is made by three enters (channels in ML/computer science parlance), yet the application to other problems where the number of channels over each point of the base-manifold were larger could be developed analogously, although with more calculation complexity, since the irreducible representations of larger orthogonal groups have much more complicated tensor products. For the case $\mathrm{SO(3)}$ all the algorithms to authomatize the tensor product and produce its decomposition into irreps have already been fixed and implemented in Wolfram language written special routines already included in the background \textbf{CVPlatformxx.nb} NoteBook that are described and exemplified in appendix \ref{Jtensora}. 
\subsection{What remains to be done and Final Remarks}  
 \label{finalone}
From my previous detailed and logically organized summary of what I obtained in the present paper, it should be clear that the new paradigm of C-TS CaHNNs is by no means a purely theoretical exercise, rather it is a very much concrete scheme, ready for experimentation, being already computationally developed in a structured Mathematica utility package \textbf{ConvoCTSCaHNNProj.nb} that has simply to be interfaced with other more numerically oriented computer resources like Python. 
\par
It should also be clear that saying that it is ready for experimentation does not mean that we deal with a single, fixed once for ever, software design, good for all seasons and for all tasks. This is contrary to the essence of all neural networks, also the \textit{simple fully connected feed forward ones}, and it is much more so in the case of the \textit{convolutional ones}. Indeed, as also explained in textbooks (see for instance sect. 10.3 at page 411 of \cite{daniwitten}), a convolutional neural network is made of a series of \textbf{convolutional layers}, alternated with so named \textbf{pooling layers}, that split the original picture in several enlarged and zoomed copies, then recombine them in various ways, lowering their dimensions, and finally, through an operation of \textbf{flattening}, feed the manipulated results to  a simple feed forward  network where the categorical distribution into classes is achieved in the same way as it is done when starting at once with the simple one. The general scheme for the  implementation of the \textbf{classification task} in simple Cartan Neural Networks was theoretically described in \cite{TSnaviga} and, so far, it was only applied to the $r=1$ case. One of the two basic ingredients necessary for the implementation also in the $r=2$ case (\cite{r2paperone}), namely the general theory of codimension one separators was 
already theoretically outlined in \cite{tassellandum}. The second ingredient for a concrete realization of the simple $r=2$ 
networks is an efficient formula for the action of the compact group isometry generators on the solvable coordinates (named fiber rotations in \cite{TSnaviga}). One instrument already exists and for a purely numerical implementation is perfectly
adequate: the Chowlesky-Crout algorithm (see \cite{pgtstheory} and \cite{TSnaviga}). Yet, in order to pursue in a full-fledged manner our geometrical interpretability ambitions, an explicit algebraic formula, no matter how complex, is more desirable. Such explicit formula can be provided on the basis of the algorithm described in appendix \ref{sashalgorithm} and of its inverse, which is object of study at the moment. Hence the experimentation with convolutional C-TS networks should proceed in parallel with the construction of simple $r=2$ CaHNNs, if the last step (the flattened conclusion) is to be implemented with an $r=2$ CaHNN, although nothing prevents that the last step might be performed with an already existing $r=1$. 
\begin{figure}[htb]
 \begin{center}
\includegraphics[width=14cm]{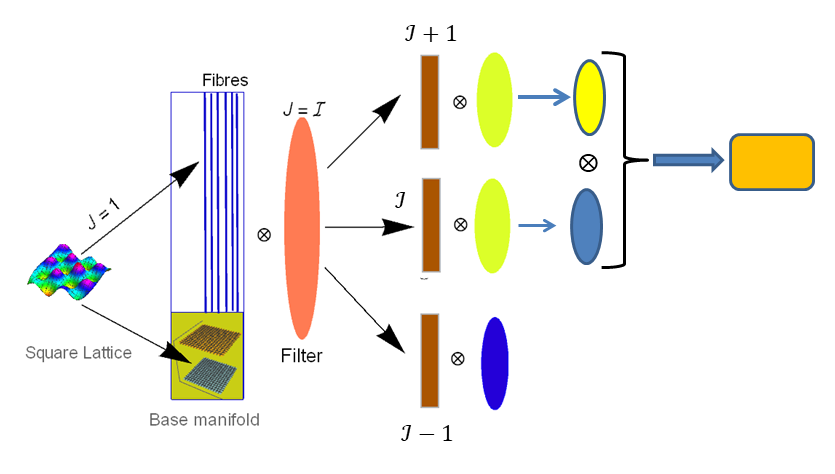}
\caption{\label{schemoide} A conceptual design of the multivariate convolutional architectures available in the C-TS convolutional scheme.}
\end{center}
\end{figure}
\par
In any case it is not obvious that the flattening end  should be the inevitable destiny of the new C-TS CaHNN. \subsubsection{Multivariate architectures and non-linearity}
As I just stressed
at the beginning of this section,  the convolutional operations and the setup established in this paper and already computer implemented in Mathematica, allow a very large spectrum of multivariate architectures as 
graphically summarized in 
fig.\ref{schemoide}.
\par
First of all it is obvious that the convolution of a layer $J=J_0$ with filters of higher spin $J>J_0$ are the C-TS equivalent of the \textit{convolutions tout-court}, while the convolutions with filters of lower spin $J<J_0$ are the equivalent of the \textit{pooling layers}. Furthermore the convolution can be made with filters (that are parameters to be learned) but also with previously calculated sections of the bundle that instead contain also the data. This is a non-linearity mechanism of Polynomial type that can generate polynomials of unlimited degree. 
\par
Another intrinsic non linearity to be studied is the action of compact isometries on the solvable coordinates. To this effect, as I noticed above, we should derive the inverse of the algorithm described in section \ref{sashalgorithm} that allows the algebraic transformation from the symmetric gauge to the solvable one. It is on the agenda of our research group with high priority and with due labor it has a guaranteed result\footnote{As I observe also in the footnotes inserted in appendix \ref{sashalgorithm}, in the 40 days elapsed from the first submission of the present paper to ArXiv, the problem of the inverse algorithm $\varpi^{-1}$ has been solved (forthcoming paper \cite{vocabolario}) and the analysis of the non linear representation of the compact subgroup $\mathrm{H}$ on the solvable Lie group is now possible. We are going to perform such analysis in the nearest future. It has high priority in our agenda.}
\par
Finally I would like to stress that apart from the implementation of the pattern recognition task the here described convolutional setup can also be utilized as a transformer token. A convolution with a filter $\boldsymbol{\mathit{h}}$ as defined in sect.\ref{filtrodelgas} from a given image produces always a new image: it suffices to collect the $J=1$ component of the tensor product. However there is another so far unutilized weapon: \textbf{a gauge transformation}. If we define with whatever rule an element of the $\mathrm{SO(3)}$-group smoothly associated with every point of the $\mathbb{R}^2$ subspace of $\mathcal{M}^{CV}_{subTS}$ we obtain a smooth deformation of the original image into another image. The potential applications of such a transformer have to be experimented and studied.
\section*{Aknowledgements} I would like to express my gratitude for the frequent and most constructive discussions to all my colleagues, and what is most important dear friends,  members of the research team I am coordinating for the scientific development of the NOESIS Project: the senior members A.S. Sorin, M. Trigiante and A. Van Proeyen and the junior ones R. Noris, M. Oyarzo and V. Giambrone. Last but not least, my warmest thanks, for the continuous assistance in all strategic evaluations and decisions  relevant to this scientific industrial-application-oriented project, to my dear friend Sauro Additati who, to use Aristotle's phrasing, is the \textit{Prime Mover} of NOESIS, yet, differently from his Aristotelic twin he is by no means \textit{Unmoved}, since he works all the time, furiously and passionately on all the organizational and financial aspects that make the Project possible. 
\newpage
\appendix
\section{Detailed algebraic construction the of the symmetric space $\frac{\mathrm{SO(2,5)}}{\mathrm{SO(2)\times SO(5)}}$  and of its solvable parameterization}
\label{todo25costruction}
In this appendix I develop the explicit construction of all algebraic items inherent to the symmetric space
\begin{equation}\label{fortino25}
  \mathcal{M}_{[2,3]}^{CV} \, = \, \frac{\mathrm{SO(2,5)}}{\mathrm{SO(2)}\times \mathrm{SO(5)}} 
\end{equation}
which provides the base of the subTits Satake tower where the 
gauge group is the \textbf{Paint group} $\mathrm{G_{Paint}}\, = \, \mathrm{SO(p)}$
\subsection{The vector representation of $\mathrm{SO(2,5)}$ in the triangular basis}
The invariant $\eta_t$ matrix of the group $\mathrm{SO(2,5)}$ in the triangular basis is displayed below:
\begin{equation}\label{et25}
  \eta_t \, = \, \left(
\begin{array}{ccccccc}
 0 & 0 & 0 & 0 & 0 & 0 & 1 \\
 0 & 0 & 0 & 0 & 0 & 1 & 0 \\
 0 & 0 & 1 & 0 & 0 & 0 & 0 \\
 0 & 0 & 0 & 1 & 0 & 0 & 0 \\
 0 & 0 & 0 & 0 & 1 & 0 & 0 \\
 0 & 1 & 0 & 0 & 0 & 0 & 0 \\
 1 & 0 & 0 & 0 & 0 & 0 & 0 \\
\end{array}
\right)
\end{equation}
and the simplest way of presenting the basis of generators of the $\so(2,5)$ Lie algebra in the defining vector representation and in the triangular basis defined by eq.(\ref{et25}) is provided by writing as a single $7\times 7$ matrix the linear combination of the 21 generators:
\begin{eqnarray}\label{vecrep25}
&  \so(2,5) \ni X_v^{[2,5]} \, = \, & \nonumber\\
&{\fontsize{9.5}{9.8}\left(
\begin{array}{ccccccc}
 \frac{k_1}{\sqrt{2}} & \frac{k_1}{2 \sqrt{2}}+\frac{k_2}{2 \sqrt{2}}+\frac{k_3}{2}
   & \frac{k_5}{2}+\frac{k_{11}}{2} & \frac{k_6}{2}+\frac{k_{10}}{2} &
   \frac{k_7}{2}+\frac{k_9}{2} & -\frac{k_1}{2 \sqrt{2}}+\frac{k_2}{2
   \sqrt{2}}+\frac{k_4}{2} & 0 \\
 -\frac{k_1}{2 \sqrt{2}}-\frac{k_2}{2 \sqrt{2}}+\frac{k_3}{2} &
   \frac{k_2}{\sqrt{2}} & k_8 & \frac{k_7}{2}+\frac{k_9}{2} &
   \frac{k_6}{2}+\frac{k_{10}}{2} & 0 & \frac{k_1}{2 \sqrt{2}}-\frac{k_2}{2
   \sqrt{2}}-\frac{k_4}{2} \\
 \frac{k_5}{2}-\frac{k_{11}}{2} & 0 & 0 & \frac{k_5}{\sqrt{2}} &
   \frac{k_4}{\sqrt{2}} & -k_8 & -\frac{k_5}{2}-\frac{k_{11}}{2} \\
 \frac{k_6}{2}-\frac{k_{10}}{2} & \frac{k_9}{2}-\frac{k_7}{2} &
   -\frac{k_5}{\sqrt{2}} & 0 & \frac{k_3}{\sqrt{2}} & -\frac{k_7}{2}-\frac{k_9}{2}
   & -\frac{k_6}{2}-\frac{k_{10}}{2} \\
 \frac{k_7}{2}-\frac{k_9}{2} & \frac{k_{10}}{2}-\frac{k_6}{2} &
   -\frac{k_4}{\sqrt{2}} & -\frac{k_3}{\sqrt{2}} & 0 &
   -\frac{k_6}{2}-\frac{k_{10}}{2} & -\frac{k_7}{2}-\frac{k_9}{2} \\
 \frac{k_1}{2 \sqrt{2}}-\frac{k_2}{2 \sqrt{2}}+\frac{k_4}{2} & 0 & 0 &
   \frac{k_7}{2}-\frac{k_9}{2} & \frac{k_6}{2}-\frac{k_{10}}{2} &
   -\frac{k_2}{\sqrt{2}} & -\frac{k_1}{2 \sqrt{2}}-\frac{k_2}{2
   \sqrt{2}}-\frac{k_3}{2} \\
 0 & -\frac{k_1}{2 \sqrt{2}}+\frac{k_2}{2 \sqrt{2}}-\frac{k_4}{2} &
   \frac{k_{11}}{2}-\frac{k_5}{2} & \frac{k_{10}}{2}-\frac{k_6}{2} &
   \frac{k_9}{2}-\frac{k_7}{2} & \frac{k_1}{2 \sqrt{2}}+\frac{k_2}{2
   \sqrt{2}}-\frac{k_3}{2} & -\frac{k_1}{\sqrt{2}} \\
\end{array}
\right)}&\nonumber\\
\end{eqnarray}
In the above equation (\ref{vecrep25}), the coefficients of the parameters $k_a$ ($a=1,\dots,10$) are the coset generators $K^a$
spanning the space $\mathbb{K}$ in the orthogonal Cartan decomposition:
\begin{eqnarray}\label{fracastoldo}
  \so(2,5) & = & \mathbb{H}_{[2,5]} \oplus \mathbb{K}_{[2,5]} \nonumber\\
 \nonumber\\ 
 \left[\mathbb{H}_{[2,5]}\, ,\,\mathbb{H}_{[2,5]} \right]&\subset & \mathbb{H}_{[2,5]} \quad ; \quad 
 \left[\mathbb{H}_{[2,5]}\, ,\,\mathbb{K}_{[2,5]} \right]\, \subset \, \mathbb{K}_{[2,5]} \quad ; \quad 
 \left[\mathbb{K}_{[2,5]}\, ,\,\mathbb{K}_{[2,5]} \right]\,\subset \, \mathbb{H}_{[2,5]} 
\end{eqnarray}
while the coefficients of  $h_i$ ($i=1,\dots,11$) are the generators $H^i$ of the maximal compact subalgebra: 
\begin{eqnarray}
\label{burrito}
 \mathbb{H}_{[2,5]} & \equiv & \underbrace{\so(2)}_{=\,\so(2)_K} \oplus \underbrace{\so(5)}_{\mathbb{H}^\prime_{[2,5]}}
\end{eqnarray}
In particular the generator of the $\so(2)_K$ subalgebra:
\begin{equation}\label{fidanzus}
  X_{c} \, \equiv \, H^1 \, = \,\left(
\begin{array}{ccccccc}
 0 & \frac{1}{2 \sqrt{2}} & 0 & 0 & 0 & -\frac{1}{2 \sqrt{2}} & 0 \\
 -\frac{1}{2 \sqrt{2}} & 0 & 0 & 0 & 0 & 0 & \frac{1}{2 \sqrt{2}} \\
 0 & 0 & 0 & 0 & 0 & 0 & 0 \\
 0 & 0 & 0 & 0 & 0 & 0 & 0 \\
 0 & 0 & 0 & 0 & 0 & 0 & 0 \\
 \frac{1}{2 \sqrt{2}} & 0 & 0 & 0 & 0 & 0 & -\frac{1}{2 \sqrt{2}} \\
 0 & -\frac{1}{2 \sqrt{2}} & 0 & 0 & 0 & \frac{1}{2 \sqrt{2}} & 0 \\
\end{array}
\right)
\end{equation}
provides (apart from a multiplicative constant) the anholonomic intrinsic components of the K\"ahler $2$-form in the vielbein basis:
\begin{equation}\label{trucciolokekkeriano}
  \mathbb{K}^{[2]}_{[2,5]} \, = \, \text{const} \times  X^{c}_{ab} \, V^a \wedge V^b
\end{equation}
Indeed from the point of view of coadjoint orbits, the Calabi Vesentini symmetric space is just the coadjoint orbit of the Lie algebra element $X_c$ and $\mathbb{H}$ the normalizer of $X_c$.
\par
The  generators obtained in the above described way and forming a complete basis for the $\so(2,5)$ Lie algebra are named $J^{A}_{[2,5]v}$ ($A=1,\dots,21$) and  are ordered as follows\footnote{In the underlying MATHEMATICA code the array of generators $J^{A}_{[2,5]v}$ is named \textbf{vecAlg25v}.} :
\begin{equation}\label{geioni}
  J^A_{[2,5]v} \, = \, \left\{K^1,K^2,\dots,K^{10},H^{1},H^2,\dots, H^{11}\right\}
\end{equation}
\par
With the same logic we define  the solvable Lie algebra generators, displayed in the same vector representation, as the coefficients of the parameters $s_\alpha$ ($\alpha=1,\dots,10$) in the following matrix\footnote{In the underlying MATHEMATICA code the array of vector generators $T^\alpha_{[2,5]}$ is named \textbf{TSO25v}.}:
\begin{equation}\label{TSO25}
 Solv_{[2,5]}\,  \ni\,  X \, = \, \left(
\begin{array}{ccccccc}
 s_1 & \frac{s_3}{\sqrt{2}} & \frac{s_5}{\sqrt{2}} & \frac{s_6}{\sqrt{2}} &
   \frac{s_7}{\sqrt{2}} & \frac{s_4}{\sqrt{2}} & 0 \\
 0 & s_2 & \frac{s_8}{\sqrt{2}} & \frac{s_9}{\sqrt{2}} & \frac{s_{10}}{\sqrt{2}} &
   0 & -\frac{s_4}{\sqrt{2}} \\
 0 & 0 & 0 & 0 & 0 & -\frac{s_8}{\sqrt{2}} & -\frac{s_5}{\sqrt{2}} \\
 0 & 0 & 0 & 0 & 0 & -\frac{s_9}{\sqrt{2}} & -\frac{s_6}{\sqrt{2}} \\
 0 & 0 & 0 & 0 & 0 & -\frac{s_{10}}{\sqrt{2}} & -\frac{s_7}{\sqrt{2}} \\
 0 & 0 & 0 & 0 & 0 & -s_2 & -\frac{s_3}{\sqrt{2}} \\
 0 & 0 & 0 & 0 & 0 & 0 & -s_1 \\
\end{array}
\right)\, =\,\sum^{10}_{\alpha=1} \,s_\alpha \, T^\alpha_{[2,5]}
\end{equation}
The above defined generators are dual to the $1$-forms that satisfy the Lie algebra (\ref{maurocartus}) with $p=3$.
\subsubsection{The solvable coset representative of $\mathcal{M}^{[2,5]}$ in the vector representation}
\label{basetorrevecsolvrep}
Given the solvable Lie algebra basis,
we introduce the standard solvable coordinates associated with the $T^\alpha_{[2,5]}$ generators:
\begin{equation}\label{kronosprogramma}
  \mathbf{w} \, = \, \left\{w_1,w_2,w_3,w_4,w_{5,i},w_{6,i}\right\} \quad ; \quad i=1,2,3
\end{equation}
and we introduce the solvable coset representative in the vector representation of $\so(2,5)$ by setting:
\begin{equation}\label{Lv25}
  \mathbb{L}_{2,5|v}(\mathbf{w})\, = \, \underbrace{\exp\left[w_3\,T^3_{[2,5]}+w_4\,T^4_{[2,5]}+\sum_{i=1}^3 w_{5,i} \,T^{5,i}_{[2,5]}\right]}_{\text{exp. max. ab. ideal}}\cdot\underbrace{\exp\left[w_1\,T^1_{[2,5]}+
  w_2\,T^2_{[2,5]}\right]}_{\text{exp of n.c. Cartan subalg.}}\cdot\exp\left[\sum_{i=1}^3 w_{6,i} \,T^{6,i}_{[2,5]}\right]
\end{equation}
The exponentiation order displayed in the above equation is the same utilized in \cite{secondtemperature,homononsymmetric} which makes the conventions adopted in the present paper aligned with those of the previous ones dealing with Calabi-Vesentini manifolds from other viewpoints, in particular the statistical--thermodynamical one.  The explicit matrix form of the coset representative (\ref{Lv25}) is the following one\footnote{In the underlying MATHEMATICA code the coset representative that follows is named \textbf{$\mathbb{L}$25v}.}:
\begin{eqnarray}
\label{arcangelo}
&&  \mathbb{L}_{2,5|v}(\mathbf{w})\, = \,  \nonumber\\
&&{\fontsize{10.3}{10.5}\left(
\begin{array}{ccccccc}
 e^{w_1} & \frac{e^{w_2} w_3}{\sqrt{2}} & \mathcal{C}_1 &\mathcal{C}_2 & \mathcal{C}_3 & \mathcal{A} & \mathcal{B} \\
 0 & e^{w_2} & \frac{e^{w_2} w_{6,1}}{\sqrt{2}} & \frac{e^{w_2} w_{6,2}}{\sqrt{2}}
   & \frac{e^{w_2} w_{6,3}}{\sqrt{2}} & -\frac{1}{4} e^{w_2} w_6\cdot w_6 &
   -\frac{e^{-w_1} w_4}{\sqrt{2}} \\
 0 & 0 & 1 & 0 & 0 & -\frac{w_{6,1}}{\sqrt{2}} & -\frac{e^{-w_1} w_{5,1}}{\sqrt{2}}
   \\
 0 & 0 & 0 & 1 & 0 & -\frac{w_{6,2}}{\sqrt{2}} & -\frac{e^{-w_1} w_{5,2}}{\sqrt{2}}
   \\
 0 & 0 & 0 & 0 & 1 & -\frac{w_{6,3}}{\sqrt{2}} & -\frac{e^{-w_1} w_{5,3}}{\sqrt{2}}
   \\
 0 & 0 & 0 & 0 & 0 & e^{-w_2} & -\frac{e^{-w_1} w_3}{\sqrt{2}} \\
 0 & 0 & 0 & 0 & 0 & 0 & e^{-w_1} \\
\end{array}
\right)}\nonumber\\
&& \text{where} \nonumber\\
&&w_5\cdot w_6 \equiv \sum_{i=1}^3 w_{5,i}\,w_{6,i} \quad; \quad
w_5\cdot w_5 \equiv \sum_{i=1}^3 w_{5,i}^2 \quad ; \quad w_6\cdot w_6 \equiv \sum_{i=1}^3 w_{6,i}^2\nonumber\\
&& \mathcal{A} \equiv \frac{1}{8} \left(-\sqrt{2} \, w_6\cdot w_6\,
   e^{w_2} w_3-4\, w_5\cdot w_6+4 \sqrt{2} e^{-w_2} w_4\right) \nonumber\\
&& \mathcal{B} \equiv -\frac{1}{4} e^{-w_1} \left(w_5\cdot w_5+2 w_3
   \,w_4\right) \nonumber\\
&&\mathcal{C}_i \equiv \, \frac{1}{2} \left(\sqrt{2} w_{5,i}+e^{w_2} w_3 w_{6,i}\right)
\end{eqnarray}
\subsection{The spinor representation $\mathrm{Spin(2,5)}$ of $\mathrm{SO(2,5)}$ and the immersion of the subgroup $\mathrm{Spin(2,3)} \sim \mathrm{Sp(4,\mathbb{R})}$}
\label{spinosa25}
In this section I develop the spinor representation of $\mathrm{SO(2,6)}$ in order to identify the immersion the subgroup $\mathrm{Spin(2,3)}$ and of its discrete subgroup 
$\Delta_{32,8}$.
\subsubsection{Gamma matrices for $\so(2,5)$ and the spin group $\mathrm{Spin(2,5)}$}
\label{spin25secta}
The next step in my construction is the definition of a gamma matrix basis for the $\so(2,5)$ Lie algebra. We need a  representation of the Clifford Algebra:
\begin{equation}\label{gammacce}
  \left\{ {\Gamma \mathrm{H}}^a \, , {\Gamma \mathrm{H}}^b\right\}\, = \,  2 \, \eta_t^{a,b} \times \mathbf{1} \quad ; \quad a,b\, = \, 1,\dots,7
\end{equation}
and it turns out that the minimal dimension is $8$. For the compact real section of the same Lie algebra ($\so(7)$) we can find an $8$-dimensional real representation of the Clifford algebra. In constructing the basis we are careful in tensoring the already derived gamma matrices of $\so(2,3)$ which facilitates and simplifies the embedding of the spin group $\mathrm{Spin(2,3)}\sim \mathrm{Sp(4,\mathbb{R})}$ into $\mathrm{Spin(2,5)}$.
\par
Let me introduce the  Pauli matrices:
\begin{equation}\label{sigmotte}
  {\sigma}_1 \, = \,\left(
                          \begin{array}{cc}
                            0 & 1 \\
                            1 & 0 \\
                          \end{array}
                        \right) \quad ; \quad
 {\sigma}_2 \, = \,\left(
                          \begin{array}{cc}
                            0 & - \mathit{i} \\
                           \mathit{i} & 0 \\
                          \end{array}
                        \right) \quad ; \quad
 {\sigma}_3 \, = \,\left(
                          \begin{array}{cc}
                            1 & 0 \\
                            0 & -1 \\
                          \end{array}
                        \right)                                              
\end{equation}
The appropriate basis of gamma matrices is the following one\footnote{In the underlying MATHEMATICA code the array of the below defined gamma matrices is named \textbf{$\boldsymbol{\Gamma}$H}.}:
\begin{alignat}{7}\label{gammacche}
  {\Gamma \mathrm{H}}^1 & \quad = \quad & \sigma_3\otimes \Gamma_1 &\quad  ; \quad & {\Gamma \mathrm{H}}^2 & \quad = \quad & \sigma_3\otimes \Gamma_2 \nonumber\\
  {\Gamma \mathrm{H}}^4 & \quad = \quad &\sigma_3\otimes \Gamma_3 &\quad  ; \quad &{\Gamma \mathrm{H}}^6 & \quad = \quad & \sigma_3\otimes \Gamma_4  \nonumber\\
  {\Gamma \mathrm{H}}^7& \quad = \quad &\sigma_3\otimes \Gamma_5 &\quad  ; \quad &  {\Gamma \mathrm{H}}^5  & \quad = \quad & \sigma_1\otimes \mathbf{1}_{4\times4}\nonumber\\
 {\Gamma \mathrm{H}}^3 & \quad = \quad & \sigma_2\otimes \mathbf{1}_{4\times4}  &\quad  ; \quad & & &  \\
\end{alignat}
The explicit numerical form of these $8\times 8$ matrices is displayed in eq.s(\ref{gamacco1}-\ref{gamacco7}) of appendix \ref{complimentispinoriali}.
\par
Furthermore the following antisymmetric matrix:
\begin{equation}\label{coniugiodicharga}
  \mathbb{C}_Y\, \equiv \, {\fontsize{7.0}{7.3} \left(
\begin{array}{cccc|cccc}
 0 & 0 & 1 & 0 & 0 & 0 & 0 & 0 \\
 0 & 0 & 0 & 1 & 0 & 0 & 0 & 0 \\
 -1 & 0 & 0 & 0 & 0 & 0 & 0 & 0 \\
 0 & -1 & 0 & 0 & 0 & 0 & 0 & 0 \\
 \hline
 0 & 0 & 0 & 0 & 0 & 0 & 1 & 0 \\
 0 & 0 & 0 & 0 & 0 & 0 & 0 & 1 \\
 0 & 0 & 0 & 0 & -1 & 0 & 0 & 0 \\
 0 & 0 & 0 & 0 & 0 & -1 & 0 & 0 \\
\end{array}
\right) }
\end{equation}
is the charge conjugation matrix in the sense that:
\begin{equation}\label{fratellominore}
  {\Gamma \mathrm{H}}^\dagger_a \, = \, - \, \mathbb{C}_Y \, {\Gamma \mathrm{H}}_a \,  \mathbb{C}_Y  \quad ; \quad a=1,\dots , 8
\end{equation}
\par
In a completely analogous way to what was done in eq.(\ref{commnitau}) for the case of the Lie algebra $\so(2,3)\simeq\sym(4,\mathbb{R})$, a basis of generators  for the Lie algebra $\so(2,5)\simeq\mathrm{spin}(2,5)$ is provided by the following $21$ matrices:
\begin{equation}\label{commaraba}
  \tau^{a,b}_{(2,5)} \quad \text{with $a>b$} \quad ; \quad \tau^{a,b}_{(2,5)} \, \equiv \, \ft{1}{4} \left[{\Gamma \mathrm{H}}^a \, , \, {\Gamma \mathrm{H}}^b \right] \quad ; \quad a,b\,=\, 1,\dots, 7
\end{equation}
Utilizing the same alignment routine mentioned in section \ref{spin23idsp4} we can find the basis of generators $J^A_{[2,5]s}\in\mathrm{spin}(2,5)$ perfectly aligned with generators $J^A_{[2,5]v}\in\so(2,5)$, as defined in eq.s(\ref{vecrep25}-\ref{geioni}) and satisfying the Lie algebra with the same structure constants. We obtain the following result:
\begin{equation}\label{finzioKK}
\mathbb{K} \ni XK \, = \, \underbrace{ \sum^{10}_{a=1} k_a \,J^a_{[2,5]s}}_{\mathbb{K}} \, = \,
 \left(
   \begin{array}{c||c}
     A_{\mathbb{K}}^{s(2,5)} & B_{\mathbb{K}}^{s(2,5)} \\
     \hline\hline
     \left(B_{\mathbb{K}}^{s(2,5)}\right)^\dag & A_{\mathbb{K}}^{s(2,5)} \\
   \end{array}
 \right)
\end{equation}
where the blocks $A_{\mathbb{K}}^{s(2,5)},B_{\mathbb{K}}^{s(2,5)}$ are displayed below: 
\begin{equation}\label{furbetto1}
  A_{\mathbb{K}}^{s(2,5)} \, = \, \left(
\begin{array}{cccc}
 \frac{k_1}{2 \sqrt{2}}+\frac{k_2}{2 \sqrt{2}} & -\frac{k_9}{2 \sqrt{2}} &
   \frac{k_4}{2} & -\frac{k_6}{2 \sqrt{2}} \\
 -\frac{k_9}{2 \sqrt{2}} & \frac{k_1}{2 \sqrt{2}}-\frac{k_2}{2 \sqrt{2}} &
   -\frac{k_6}{2 \sqrt{2}} & -\frac{k_3}{2} \\
 \frac{k_4}{2} & -\frac{k_6}{2 \sqrt{2}} & -\frac{k_1}{2 \sqrt{2}}-\frac{k_2}{2
   \sqrt{2}} & \frac{k_9}{2 \sqrt{2}} \\
 -\frac{k_6}{2 \sqrt{2}} & -\frac{k_3}{2} & \frac{k_9}{2 \sqrt{2}} & \frac{k_2}{2
   \sqrt{2}}-\frac{k_1}{2 \sqrt{2}} \\
\end{array}
\right)
\end{equation}
\begin{equation}\label{furbetto2}
  B_{\mathbb{K}}^{s(2,5)} \, = \, \left(
\begin{array}{cccc}
 0 & \frac{k_{10}}{2 \sqrt{2}}-\frac{i k_8}{2 \sqrt{2}} & 0 & \frac{k_7}{2
   \sqrt{2}}-\frac{i k_5}{2 \sqrt{2}} \\
 -\frac{k_{10}}{2 \sqrt{2}}+\frac{i k_8}{2 \sqrt{2}} & 0 & -\frac{k_7}{2
   \sqrt{2}}+\frac{i k_5}{2 \sqrt{2}} & 0 \\
 0 & \frac{k_7}{2 \sqrt{2}}-\frac{i k_5}{2 \sqrt{2}} & 0 & -\frac{k_{10}}{2
   \sqrt{2}}+\frac{i k_8}{2 \sqrt{2}} \\
 -\frac{k_7}{2 \sqrt{2}}+\frac{i k_5}{2 \sqrt{2}} & 0 & \frac{k_{10}}{2
   \sqrt{2}}-\frac{i k_8}{2 \sqrt{2}} & 0 \\
\end{array}
\right)
\end{equation}
Similarly we have
\begin{equation}\label{finzioHH}
\mathbb{H} \ni XH \, = \, \underbrace{ \sum^{11}_{i=1} h_a \,J^{10+i}_{[2,5]s}}_{\mathbb{H}} =
 \left(
   \begin{array}{c||c}
     A_{\mathbb{H}}^{s(2,5)} & B_{\mathbb{H}}^{s(2,5)} \\
     \hline\hline
     -\left(B_{\mathbb{H}}^{s(2,5)}\right)^\star & \left(A_{\mathbb{H}}^{s(2,5)}\right)^\star \\
   \end{array}
 \right)
\end{equation}
where the blocks $A_{\mathbb{H}}^{s(2,5)},B_{\mathbb{H}}^{s(2,5)}$ are displayed below:
\begin{equation}\label{stupido1}
  A_{\mathbb{H}}^{s(2,5)} \, = \, \left(
\begin{array}{cccc}
 -\frac{i h_4}{2 \sqrt{2}} & -\frac{h_7}{2 \sqrt{2}} & \frac{h_2}{2
   \sqrt{2}}-\frac{h_1}{2 \sqrt{2}} & -\frac{h_{10}}{2 \sqrt{2}} \\
 \frac{h_7}{2 \sqrt{2}} & -\frac{i h_4}{2 \sqrt{2}} & -\frac{h_{10}}{2 \sqrt{2}} &
   -\frac{h_1}{2 \sqrt{2}}-\frac{h_2}{2 \sqrt{2}} \\
 \frac{h_1}{2 \sqrt{2}}-\frac{h_2}{2 \sqrt{2}} & \frac{h_{10}}{2 \sqrt{2}} &
   -\frac{i h_4}{2 \sqrt{2}} & -\frac{h_7}{2 \sqrt{2}} \\
 \frac{h_{10}}{2 \sqrt{2}} & \frac{h_1}{2 \sqrt{2}}+\frac{h_2}{2 \sqrt{2}} &
   \frac{h_7}{2 \sqrt{2}} & -\frac{i h_4}{2 \sqrt{2}} \\
\end{array}
\right)
\end{equation}
\begin{equation}\label{stupido2}
  B_{\mathbb{H}}^{s(2,5)} \, = \, \left(
\begin{array}{cccc}
 \frac{h_3}{2 \sqrt{2}}+\frac{i h_5}{2 \sqrt{2}} & \frac{h_6}{2 \sqrt{2}}-\frac{i
   h_8}{2 \sqrt{2}} & 0 & \frac{h_9}{2 \sqrt{2}}-\frac{i h_{11}}{2 \sqrt{2}} \\
 \frac{h_6}{2 \sqrt{2}}-\frac{i h_8}{2 \sqrt{2}} & -\frac{h_3}{2 \sqrt{2}}-\frac{i
   h_5}{2 \sqrt{2}} & -\frac{h_9}{2 \sqrt{2}}+\frac{i h_{11}}{2 \sqrt{2}} & 0 \\
 0 & -\frac{h_9}{2 \sqrt{2}}+\frac{i h_{11}}{2 \sqrt{2}} & \frac{h_3}{2
   \sqrt{2}}+\frac{i h_5}{2 \sqrt{2}} & \frac{h_6}{2 \sqrt{2}}-\frac{i h_8}{2
   \sqrt{2}} \\
 \frac{h_9}{2 \sqrt{2}}-\frac{i h_{11}}{2 \sqrt{2}} & 0 & \frac{h_6}{2
   \sqrt{2}}-\frac{i h_8}{2 \sqrt{2}} & -\frac{h_3}{2 \sqrt{2}}-\frac{i h_5}{2
   \sqrt{2}} \\
\end{array}
\right)
\end{equation} 
\par
In force of eq.(\ref{fratellominore}), both $XK$ and $XH$, satisfy the condition:
\begin{eqnarray}
\label{ferrotranviere}
 XK^\dagger \mathbb{C}_Y\, + \, \mathbb{C}_Y XK &=& 0 \nonumber\\
  XH^\dagger \mathbb{C}_Y\, + \, \mathbb{C}_Y XH &=& 0 
\end{eqnarray}
which implies:
\begin{equation}\label{gromildo}
  \exp[X^\dagger] \, \mathbb{C}_Y \, \exp[X] \, = \, \mathbb{C}_Y  \quad ; \quad \forall X \, \in \, \mathrm{spin}(2,5)
\end{equation}
namely the spin group Spin(2,5) leaves the antisymmetric charge conjugation matrix invariant. 
\par
The aligned basis of generators of the $\so(2,5)$ Lie algebra in the $8\times 8$ spinor representation are named $J^A_{[2,5]s}$ in the main text and are named \textbf{spinAlg25} in the underlying MATHEMATICA code.
\subsubsection{The solvable Lie algebra $Solv_{(2,5)}$ and the solvable coset representative in the spinor representation}
The last item that we need is the explicit form of the solvable Lie algebra generators $T^a_{[2,5]s}$ in the spinor representation.
\par
We find\footnote{The spinor solvable Lie algebra generator, aligned with their vector counterparts are encoded in the array 
\textbf{TSO25s} in the underlying MATHEMATICA codes.}
\begin{equation}\label{trukko}
  Solv_{[2,5]s}\ni X \,  = \, \sum_{a=1}^{10} \, s_a \,T^a_{[2,5]s} \, = \, \left(
                           \begin{array}{c||c}
                             A_{sol} & B_{sol} \\
                             \hline \hline
                             -\left(B_{sol}\right)^\star &  A_{sol} \\
                           \end{array}
                         \right)
\end{equation}
where
\begin{equation}\label{sollus}
  X \, = \, \left(
\begin{array}{cccc||cccc}
 \frac{s_1}{2}+\frac{s_2}{2} & -\frac{s_9}{2} & \frac{s_4}{\sqrt{2}} &
   -\frac{s_6}{2} & 0 & \frac{s_{10}}{2}-\frac{i s_8}{2} & 0 &
   \frac{s_7}{2}-\frac{i s_5}{2} \\
 0 & \frac{s_1}{2}-\frac{s_2}{2} & -\frac{s_6}{2} & -\frac{s_3}{\sqrt{2}} & 0 & 0 &
   -\frac{s_7}{2}+\frac{i s_5}{2} & 0 \\
 0 & 0 & -\frac{s_1}{2}-\frac{s_2}{2} & 0 & 0 & 0 & 0 & 0 \\
 0 & 0 & \frac{s_9}{2} & \frac{s_2}{2}-\frac{s_1}{2} & 0 & 0 &
   \frac{s_{10}}{2}-\frac{i s_8}{2} & 0 \\
   \hline \hline
 0 & -\frac{s_{10}}{2}-\frac{i s_8}{2} & 0 & -\frac{s_7}{2}-\frac{i s_5}{2} &
   \frac{s_1}{2}+\frac{s_2}{2} & -\frac{s_9}{2} & \frac{s_4}{\sqrt{2}} &
   -\frac{s_6}{2} \\
 0 & 0 & \frac{s_7}{2}+\frac{i s_5}{2} & 0 & 0 & \frac{s_1}{2}-\frac{s_2}{2} &
   -\frac{s_6}{2} & -\frac{s_3}{\sqrt{2}} \\
 0 & 0 & 0 & 0 & 0 & 0 & -\frac{s_1}{2}-\frac{s_2}{2} & 0 \\
 0 & 0 & -\frac{s_{10}}{2}-\frac{i s_8}{2} & 0 & 0 & 0 & \frac{s_9}{2} &
   \frac{s_2}{2}-\frac{s_1}{2} \\
\end{array}
\right)
\end{equation}
and the blocks $ A_{sol}, B_{sol}$ are easily readable from eq.(\ref{sollus}).
From eq.s (\ref{trukko}-\ref{sollus}) one easily reconstructs the explicit form of the 10 generators of the solvable Lie algebra considering the matrix coefficients of each parameter $s_a$. This allows to write the explicit form of the solvable coset representative in the spinor representation.
\par
Following the same choice of the exponential map as in eq.(\ref{Ls23}) we write:
\begin{equation}\label{Ls25}
  \mathbb{L}_{2,5|s}(\mathbf{w})\, \equiv \, \underbrace{\exp\left[w_3\,T^3_{[2,5]s}+w_4\,T^4_{[2,5]s}+
  \sum_{\alpha=1}^{3}w_{5,\alpha} \,T^{5,\alpha}_{[2,5]s}\right]}_{\text{exp. max. ab. ideal}}\cdot\underbrace{\exp\left[w_1\,T^1_{[2,5]s}+
  w_2\,T^2_{[2,5]s}\right]}_{\text{exp of n.c. Cartan subalg.}}\cdot\exp\left[\sum_{\alpha=1}^3 w_{6,\alpha} \,T^{6,\alpha}_{[2,5]s}\right]
\end{equation}
where we have renamed:
\begin{equation}\label{carnatigrana}
  T^{5,\alpha}_{[2,5]s} \equiv T^{5+\alpha-1}_{[2,5]s} \quad ; \quad 
   T^{6,\alpha}_{[2,6]s}\equiv T^{7+\alpha}_{[2,6]s} \quad ; \quad \alpha=1,\dots , 3
\end{equation}
The result has the form:
\begin{equation}\label{Ls25blocchi}
  \mathbb{L}_{2,5|s}(\mathbf{w})\, = \,
  \left(
  \begin{array}{c||c}
  \mathcal{A}_{s}  &  \mathcal{B}_{s}  \\
  \hline\hline
  -\mathcal{B}_{s}^\star & \mathcal{A}_{s}^\star\\
  \end{array}
  \right)
\end{equation}
and the two $4\times 4$ blocks $\mathcal{A}_{s}$,$\mathcal{B}_{s}$  are shown below:
\begin{eqnarray}\label{fibrillato1}
 && \mathcal{A}_{s} \, = \, \nonumber\\
&& {\fontsize{10.0}{10.3} \left(
\begin{array}{cccc}
 e^{\frac{1}{2} \left(w_1+w_2\right)} & -\frac{1}{2} e^{\frac{1}{2}
   \left(w_1+w_2\right)} w_{6,2} & \mathcal{F} & -\frac{1}{2} e^{\frac{1}{2} \left(w_2-w_1\right)}
   w_{5,2} \\
 0 & e^{\frac{1}{2} \left(w_1-w_2\right)} & -\frac{1}{4} e^{\frac{1}{2}
   \left(-w_1-w_2\right)} \left(2 w_{5,2}+\sqrt{2} e^{w_2} w_3 w_{6,2}\right) &
   -\frac{e^{\frac{1}{2} \left(w_2-w_1\right)} w_3}{\sqrt{2}} \\
 0 & 0 & e^{\frac{1}{2} \left(-w_1-w_2\right)} & 0 \\
 0 & 0 & \frac{1}{2} e^{\frac{1}{2} \left(w_2-w_1\right)} w_{6,2} & e^{\frac{1}{2}
   \left(w_2-w_1\right)} \\
\end{array}
\right)} \nonumber\\
&&\mathcal{F}\, = \, \frac{1}{4} e^{\frac{1}{2}
   \left(-w_1-w_2\right)} \left(2 \sqrt{2} w_4-e^{w_2} \left(w_{5,2}
   w_{6,2}+w_{5,1} \left(w_{6,1}-i w_{6,3}\right)+w_{5,3} \left(w_{6,3}+i
   w_{6,1}\right)\right)\right)
\end{eqnarray}
\begin{eqnarray}\label{fibrillato2}
 && \mathcal{B}_{s} \, = \, \nonumber\\
&& {\fontsize{9.0}{9.3} \left(
\begin{array}{cccc}
 0 & \frac{1}{2} e^{\frac{1}{2} \left(w_1+w_2\right)} \left(w_{6,3}-i
   w_{6,1}\right) & \frac{1}{4} e^{\frac{1}{2} \left(w_2-w_1\right)}
   \left(\left(w_{5,3}-i w_{5,1}\right) w_{6,2}+i w_{5,2} \left(w_{6,1}+i
   w_{6,3}\right)\right) & \frac{1}{2} e^{\frac{1}{2} \left(w_2-w_1\right)}
   \left(w_{5,3}-i w_{5,1}\right) \\
 0 & 0 & \frac{1}{4} e^{\frac{1}{2} \left(-w_1-w_2\right)} \left(2 i w_{5,1}-2
   w_{5,3}+i \sqrt{2} e^{w_2} w_3 \left(w_{6,1}+i w_{6,3}\right)\right) & 0 \\
 0 & 0 & 0 & 0 \\
 0 & 0 & \frac{1}{2} e^{\frac{1}{2} \left(w_2-w_1\right)} \left(w_{6,3}-i
   w_{6,1}\right) & 0 \\
\end{array}
\right)} \nonumber\\
\end{eqnarray}
\subsection{Complements on the Lie Algebra $\mathrm{SO(2,5)}$
and its spinor representation $\mathrm{Spin(2,5)}$.}
\label{complimentispinoriali}
 Within the Tits Satake Universality Class (\ref{Cvmanigoldi}) we have chosen the explicit case $q=3$ as the appropriate input layer that admits $\mathrm{SO(3)}$ as Tits Satake subgroup.
 The  symmetric space $\mathcal{M}^{[2,3]}_{CV}$ has dimension 10, which, therefore, is also the dimension of the corresponding solvable group $\mathcal{S}_{[2,5]}$ and of the corresponding solvable Lie algebra $Solv_{[2,5]}$ as shown in the main text and in the previous appendix. 
 \subsubsection{The explicit form of the ${\Gamma \mathrm{H}}$ matrices}
 \begin{equation}\label{gamacco1}
   {\Gamma \mathrm{H}}^1\,= \,\left(
\begin{array}{cccc|cccc}
 0 & 0 & 0 & \sqrt{2} & 0 & 0 & 0 & 0 \\
 0 & 0 & -\sqrt{2} & 0 & 0 & 0 & 0 & 0 \\
 0 & 0 & 0 & 0 & 0 & 0 & 0 & 0 \\
 0 & 0 & 0 & 0 & 0 & 0 & 0 & 0 \\
 \hline
 0 & 0 & 0 & 0 & 0 & 0 & 0 & -\sqrt{2} \\
 0 & 0 & 0 & 0 & 0 & 0 & \sqrt{2} & 0 \\
 0 & 0 & 0 & 0 & 0 & 0 & 0 & 0 \\
 0 & 0 & 0 & 0 & 0 & 0 & 0 & 0 \\
\end{array}
\right)
 \end{equation}
 \begin{equation}\label{gamacco2}
   {\Gamma \mathrm{H}}^2\,= \,\left(
\begin{array}{cccc|cccc}
 0 & \sqrt{2} & 0 & 0 & 0 & 0 & 0 & 0 \\
 0 & 0 & 0 & 0 & 0 & 0 & 0 & 0 \\
 0 & 0 & 0 & 0 & 0 & 0 & 0 & 0 \\
 0 & 0 & \sqrt{2} & 0 & 0 & 0 & 0 & 0 \\
 \hline
 0 & 0 & 0 & 0 & 0 & -\sqrt{2} & 0 & 0 \\
 0 & 0 & 0 & 0 & 0 & 0 & 0 & 0 \\
 0 & 0 & 0 & 0 & 0 & 0 & 0 & 0 \\
 0 & 0 & 0 & 0 & 0 & 0 & -\sqrt{2} & 0 \\
\end{array}
\right)
 \end{equation}  
 \begin{equation}\label{gamacco3}
   {\Gamma \mathrm{H}}^3\,= \,\left(
\begin{array}{cccc|cccc}
 0 & 0 & 0 & 0 & -i & 0 & 0 & 0 \\
 0 & 0 & 0 & 0 & 0 & -i & 0 & 0 \\
 0 & 0 & 0 & 0 & 0 & 0 & -i & 0 \\
 0 & 0 & 0 & 0 & 0 & 0 & 0 & -i \\
 \hline
 i & 0 & 0 & 0 & 0 & 0 & 0 & 0 \\
 0 & i & 0 & 0 & 0 & 0 & 0 & 0 \\
 0 & 0 & i & 0 & 0 & 0 & 0 & 0 \\
 0 & 0 & 0 & i & 0 & 0 & 0 & 0 \\
\end{array}
\right)
 \end{equation}  
 \begin{equation}\label{gamacco4}
   {\Gamma \mathrm{H}}^4\,= \,\left(
\begin{array}{cccc|cccc}
 1 & 0 & 0 & 0 & 0 & 0 & 0 & 0 \\
 0 & -1 & 0 & 0 & 0 & 0 & 0 & 0 \\
 0 & 0 & 1 & 0 & 0 & 0 & 0 & 0 \\
 0 & 0 & 0 & -1 & 0 & 0 & 0 & 0 \\
 \hline
 0 & 0 & 0 & 0 & -1 & 0 & 0 & 0 \\
 0 & 0 & 0 & 0 & 0 & 1 & 0 & 0 \\
 0 & 0 & 0 & 0 & 0 & 0 & -1 & 0 \\
 0 & 0 & 0 & 0 & 0 & 0 & 0 & 1 \\
\end{array}
\right)
 \end{equation} 
\begin{equation}\label{gamacco5}
   {\Gamma \mathrm{H}}^5\,= \,\left(
\begin{array}{cccc|cccc}
 0 & 0 & 0 & 0 & 1 & 0 & 0 & 0 \\
 0 & 0 & 0 & 0 & 0 & 1 & 0 & 0 \\
 0 & 0 & 0 & 0 & 0 & 0 & 1 & 0 \\
 0 & 0 & 0 & 0 & 0 & 0 & 0 & 1 \\
 \hline
 1 & 0 & 0 & 0 & 0 & 0 & 0 & 0 \\
 0 & 1 & 0 & 0 & 0 & 0 & 0 & 0 \\
 0 & 0 & 1 & 0 & 0 & 0 & 0 & 0 \\
 0 & 0 & 0 & 1 & 0 & 0 & 0 & 0 \\
\end{array}
\right)
 \end{equation} 
\begin{equation}\label{gamacco6}
   {\Gamma \mathrm{H}}^6\,= \,\left(
\begin{array}{cccc|cccc}
 0 & 0 & 0 & 0 & 0 & 0 & 0 & 0 \\
 \sqrt{2} & 0 & 0 & 0 & 0 & 0 & 0 & 0 \\
 0 & 0 & 0 & \sqrt{2} & 0 & 0 & 0 & 0 \\
 0 & 0 & 0 & 0 & 0 & 0 & 0 & 0 \\
 \hline
 0 & 0 & 0 & 0 & 0 & 0 & 0 & 0 \\
 0 & 0 & 0 & 0 & -\sqrt{2} & 0 & 0 & 0 \\
 0 & 0 & 0 & 0 & 0 & 0 & 0 & -\sqrt{2} \\
 0 & 0 & 0 & 0 & 0 & 0 & 0 & 0 \\
\end{array}
\right)
 \end{equation} 
 \begin{equation}\label{gamacco7}
   {\Gamma \mathrm{H}}^7\,= \,\left(
\begin{array}{cccc|cccc}
 0 & 0 & 0 & 0 & 0 & 0 & 0 & 0 \\
 0 & 0 & 0 & 0 & 0 & 0 & 0 & 0 \\
 0 & -\sqrt{2} & 0 & 0 & 0 & 0 & 0 & 0 \\
 \sqrt{2} & 0 & 0 & 0 & 0 & 0 & 0 & 0 \\
 \hline
 0 & 0 & 0 & 0 & 0 & 0 & 0 & 0 \\
 0 & 0 & 0 & 0 & 0 & 0 & 0 & 0 \\
 0 & 0 & 0 & 0 & 0 & \sqrt{2} & 0 & 0 \\
 0 & 0 & 0 & 0 & -\sqrt{2} & 0 & 0 & 0 \\
\end{array}
\right)
 \end{equation}
\newpage
\section{$J$-representations and tensor products}
\label{Jtensora}
As I stressed in the main text of the present paper, one essential ingredient of any C-TS CaHNN is an effective and ready to use algorithm to cope with the following two needs:
\begin{enumerate}
  \item Generate the explicit embedding of the standard $\mathrm{SO(3)}$ Lie algebra into $\mathrm{SO(2J+1)}$ for all integer positive values of $J$. In other words construct explicitly the spin $J\in \mathbb{N}$ representation of the rotation group in terms of orthogonal matrices. Obviously, as explained in the main text, $\mathrm{SO(2J+1)}$ is the Paint Group for the symmetric space mentioned in eq.(\ref{totcaseA}).
  \item Given two vectors $\mathbf{X}$, $\mathbf{Y}$, the first $(2J_1+1)$-dimensional, transforming in an explicitly given $J_1$-representation of $\mathrm{SO(3)}$ with generators $J^A_{1,2,3}$, the second  $(2J_2+1)$-dimensional, transforming in an explicitly given $J_2$-representation of $\mathrm{SO(3)}$ with generators $J^B_{1,2,3}$, construct the tensor product of the two representations and provide its explicit decomposition into irreps:
      \begin{equation}\label{bertolino}
        J_3 \, = \, J_1+J_2,J_1+J_2-1,\dots, |J_1-J_2|
      \end{equation}     
\end{enumerate}
These two needs (building blocks) of any explicit C-TS CaHNN, are satisfied, in the Mathematica Code \textbf{CVPlatformxx.nb} and  utility \textbf{ConvoTSCaHNNProj.nb} by the two routines:
\begin{enumerate}
  \item \textbf{paintso3embed[J]}. The input of this routine is an integer number $J\geq 1$. The output is a list of
      three $(2J+1)\times(2J+1)$ matrices $L_{1,2,3}$ closing the $\mathrm{SO(3)}$ Lie algebra:
      $$\left[L_1,L_2\right] \, = \, L_3 \quad ;\quad\left[L_2,L_3\right] \, = \, L_1\quad ;\quad\left[L_3,L_1\right] \, = \, L_2$$
  \item \textbf{tensorando2[XX, YY, J1, J2, JA, JB]}. The inputs of this routine are four, an array \textbf{XX} of length $2J_1+1$  and an array \textbf{YY} of length $2J_2+1$, that are two data, respectively transforming in the $J_1$ and $J_2$ representations, whose generators are provided in the two arrays, each composed of three matrices, respectively named \textbf{JA} and
      \textbf{JB}.  The additional inputs are the integers $J_1$ and $J_2$ that are provided only for consistency checks. The Output of this routine named \textbf{Outputto} is an array of length:
      $$J_1+J_2-\left| J_1-J_2\right| +1$$
      each of its entry being on its turn an array of two entries.  The first is the data vector in the $J$-irrep component of the tensor product, while the second entry contains the list of the three $(2J+1)\times(2J+1)$ matrices $J_1,J_2,J_3$ closing the $\mathrm{SO(3)}$ Lie algebra that acts on such irreducible data vector.
      \end{enumerate}
\subsection{Example $J_1 = 1,J_2=2$}
\label{exemplumjeyoso}
Running \textbf{paintso3embed[J]} with $J=1$ we obtain the standard generators of $\mathrm{SO(3)}$ in the fundamental defining 3-dimensional representation:
\begin{eqnarray}\label{JAgennis}
  J^A_1 &=& \left(
\begin{array}{ccc}
 0 & 0 & 1 \\
 0 & 0 & 0 \\
 -1 & 0 & 0 \\
\end{array}
\right) \quad ; \quad J^A_2 \, = \, \left(
\begin{array}{ccc}
 0 & 0 & 0 \\
 0 & 0 & -1 \\
 0 & 1 & 0 \\
\end{array}
\right)\quad ; \quad J^A_3 \, = \, \left(
\begin{array}{ccc}
 0 & 1 & 0 \\
 -1 & 0 & 0 \\
 0 & 0 & 0 \\
\end{array}
\right)
\end{eqnarray}
Then, running \textbf{paintso3embed[J]} with $J=2$, we obtain the standard generators of $\mathrm{SO(3)}$ in the spin $J=2$ 5-dimensional representation:
\begin{eqnarray}
\label{JBgennis}
  J^B_1 &=& \left(
\begin{array}{ccccc}
 0 & 0 & 1 & 0 & 0 \\
 0 & 0 & 0 & 1 & 0 \\
 -1 & 0 & 0 & 0 & \sqrt{3} \\
 0 & -1 & 0 & 0 & 0 \\
 0 & 0 & -\sqrt{3} & 0 & 0 \\
\end{array}
\right) \quad ; \quad J^B_2 \, = \, \left(
\begin{array}{ccccc}
 0 & 0 & 0 & 1 & 0 \\
 0 & 0 & -1 & 0 & 0 \\
 0 & 1 & 0 & 0 & 0 \\
 -1 & 0 & 0 & 0 & -\sqrt{3} \\
 0 & 0 & 0 & \sqrt{3} & 0 \\
\end{array}
\right)\nonumber\\
  J^B_3 &=& \left(
\begin{array}{ccccc}
 0 & 2 & 0 & 0 & 0 \\
 -2 & 0 & 0 & 0 & 0 \\
 0 & 0 & 0 & 1 & 0 \\
 0 & 0 & -1 & 0 & 0 \\
 0 & 0 & 0 & 0 & 0 \\
\end{array}
\right) 
\end{eqnarray}
As we see in both case $A,B$ the third generator $J_3$ is in skew diagonal form and the eigenvalues of the hermitian $\mathit{J}^{her}_3=\mathit{i}\, J_3$ are immediately read-off $\pm 1,0$ for the $J=1$ case and $\pm 2, \pm 1, 0$ in the $J=2$ case.
\par
Next let us introduce two data vectors:
\begin{equation}\label{frondibengo}
  \mathbf{X}\, =\, \{x_1,\, x_2,\, x_3\} \quad ; \quad 
   \mathbf{y}\, =\, \{y_1,\, y_2,\, y_3\, y_4,\, y_5\}
\end{equation}
and let us run the routine \textbf{tensorando2[X, Y, 1, 2, JA, JB]} with the previously generated inputs. The OutPut is made of three addends:
\paragraph{The $J=3$ component.} The data vector in the $J=3$ representation is the following:
\begin{equation}\label{j3datavec}
 ( \mathbf{X} \bigotimes \mathbf{Y} )_{J=3} \, = \, \left(
\begin{array}{c}
 \frac{x_1 y_1-x_2 y_2}{\sqrt{2}} \\
 \frac{x_2 y_1+x_1 y_2}{\sqrt{2}} \\
 -\frac{x_3 y_2+x_2 y_3+x_1 y_4}{\sqrt{3}} \\
 \frac{x_3 y_1+x_1 y_3-x_2 y_4}{\sqrt{3}} \\
 \frac{\sqrt{3} \left(4 x_3 y_3-x_2 y_2\right)+x_1 \left(6 y_5-\sqrt{3}
   y_1\right)}{3 \sqrt{10}} \\
 \frac{\sqrt{3} \left(4 x_3 y_4-x_1 y_2\right)+x_2 \left(\sqrt{3} y_1+6
   y_5\right)}{3 \sqrt{10}} \\
 -\frac{x_1 y_3+x_2 y_4-\sqrt{3} x_3 y_5}{\sqrt{5}} \\
\end{array}
\right)
\end{equation}
and the generators of $\mathrm{SO(3)}$ acting on the $J=3$ component (\ref{j3datavec}) are:
\begin{eqnarray}
\label{j3gennisprod}
  J_1^{[3]} &=& \left(
\begin{array}{ccccccc}
 0 & 0 & 0 & \sqrt{\frac{3}{2}} & 0 & 0 & 0 \\
 0 & 0 & -\sqrt{\frac{3}{2}} & 0 & 0 & 0 & 0 \\
 0 & \sqrt{\frac{3}{2}} & 0 & 0 & 0 & -\sqrt{\frac{5}{2}} & 0 \\
 -\sqrt{\frac{3}{2}} & 0 & 0 & 0 & \sqrt{\frac{5}{2}} & 0 & 0 \\
 0 & 0 & 0 & -\sqrt{\frac{5}{2}} & 0 & 0 & \sqrt{6} \\
 0 & 0 & \sqrt{\frac{5}{2}} & 0 & 0 & 0 & 0 \\
 0 & 0 & 0 & 0 & -\sqrt{6} & 0 & 0 \\
\end{array}
\right)\nonumber\\
 J_2^{[3]} & = & \left(
\begin{array}{ccccccc}
 0 & 0 & -\sqrt{\frac{3}{2}} & 0 & 0 & 0 & 0 \\
 0 & 0 & 0 & -\sqrt{\frac{3}{2}} & 0 & 0 & 0 \\
 \sqrt{\frac{3}{2}} & 0 & 0 & 0 & \sqrt{\frac{5}{2}} & 0 & 0 \\
 0 & \sqrt{\frac{3}{2}} & 0 & 0 & 0 & \sqrt{\frac{5}{2}} & 0 \\
 0 & 0 & -\sqrt{\frac{5}{2}} & 0 & 0 & 0 & 0 \\
 0 & 0 & 0 & -\sqrt{\frac{5}{2}} & 0 & 0 & -\sqrt{6} \\
 0 & 0 & 0 & 0 & 0 & \sqrt{6} & 0 \\
\end{array}
\right)\\
  J_3^{[3]} &=& \left(
\begin{array}{ccccccc}
 0 & 3 & 0 & 0 & 0 & 0 & 0 \\
 -3 & 0 & 0 & 0 & 0 & 0 & 0 \\
 0 & 0 & 0 & 2 & 0 & 0 & 0 \\
 0 & 0 & -2 & 0 & 0 & 0 & 0 \\
 0 & 0 & 0 & 0 & 0 & 1 & 0 \\
 0 & 0 & 0 & 0 & -1 & 0 & 0 \\
 0 & 0 & 0 & 0 & 0 & 0 & 0 \\
\end{array}
\right) 
\end{eqnarray}
\paragraph{The $J=2$ component.} The data vector in the $J=2$ representation is the following:
\begin{equation}\label{j2datavec}
 ( \mathbf{X} \bigotimes \mathbf{Y} )_{J=2} \, = \, \left(
\begin{array}{c}
 \frac{-2 x_3 y_1+x_1 y_3-x_2 y_4}{\sqrt{6}} \\
 \frac{-2 x_3 y_2+x_2 y_3+x_1 y_4}{\sqrt{6}} \\
 \frac{1}{6} \left(\sqrt{6} \left(x_1 y_2-x_3 y_4\right)+x_2 \left(3 \sqrt{2}
   y_5-\sqrt{6} y_1\right)\right) \\
 \frac{x_3 y_3-x_2 y_2}{\sqrt{6}}-\frac{1}{6} x_1 \left(\sqrt{6} y_1+3 \sqrt{2}
   y_5\right) \\
 \frac{x_2 y_3-x_1 y_4}{\sqrt{2}} \\
\end{array}
\right)
\end{equation}
and the generators of $\mathrm{SO(3)}$ acting on the $J=2$ component (\ref{j2datavec}) are:
\begin{eqnarray}
\label{j2gennisprod}
  J_1^{[2]} &=& \left(
\begin{array}{ccccc}
 0 & 0 & 0 & -1 & 0 \\
 0 & 0 & 1 & 0 & 0 \\
 0 & -1 & 0 & 0 & -\sqrt{3} \\
 1 & 0 & 0 & 0 & 0 \\
 0 & 0 & \sqrt{3} & 0 & 0 \\
\end{array}
\right)\nonumber\\
 J_2^{[2]} & = & \left(
\begin{array}{ccccc}
 0 & 0 & 1 & 0 & 0 \\
 0 & 0 & 0 & 1 & 0 \\
 -1 & 0 & 0 & 0 & 0 \\
 0 & -1 & 0 & 0 & \sqrt{3} \\
 0 & 0 & 0 & -\sqrt{3} & 0 \\
\end{array}
\right) \nonumber\\
  J_3^{[3]} &=& \left(
\begin{array}{ccccc}
 0 & 2 & 0 & 0 & 0 \\
 -2 & 0 & 0 & 0 & 0 \\
 0 & 0 & 0 & 1 & 0 \\
 0 & 0 & -1 & 0 & 0 \\
 0 & 0 & 0 & 0 & 0 \\
\end{array}
\right)
\end{eqnarray}
\paragraph{The $J=1$ component.} The data vector in the $J=1$ representation is the following:
\begin{equation}\label{j1datavec}
 ( \mathbf{X} \bigotimes \mathbf{Y} )_{J=1} \, = \, \left(
\begin{array}{c}
 \frac{x_2 \left(\sqrt{3} y_1+y_5\right)-\sqrt{3} \left(x_1 y_2+x_3
   y_4\right)}{\sqrt{10}} \\
 \frac{\sqrt{3} \left(x_2 y_2+x_3 y_3\right)+x_1 \left(\sqrt{3}
   y_1-y_5\right)}{\sqrt{10}} \\
 \frac{\sqrt{3} x_1 y_3+\sqrt{3} x_2 y_4+2 x_3 y_5}{\sqrt{10}} \\
\end{array}
\right)
\end{equation}
and the generators of $\mathrm{SO(3)}$ acting on the $J=1$ component (\ref{j1datavec}) are:
\begin{eqnarray}
\label{j1gennisprod}
  J_1^{[1]} &=& \left(
\begin{array}{ccc}
 0 & 0 & 0 \\
 0 & 0 & 1 \\
 0 & -1 & 0 \\
\end{array}
\right)\nonumber\\
 J_2^{[1]} & = & \left(
\begin{array}{ccc}
 0 & 0 & 1 \\
 0 & 0 & 0 \\
 -1 & 0 & 0 \\
\end{array}
\right) \nonumber\\
  J_3^{[1]} &=& \left(
\begin{array}{ccc}
 0 & 1 & 0 \\
 -1 & 0 & 0 \\
 0 & 0 & 0 \\
\end{array}
\right)
\end{eqnarray}
In line with the discussion of section \ref{sbrodolando} the use of the above algorithm can be manifolded.
\par
In the simplest case one can think of the vector $\mathbf{X}$=$\boldsymbol{\mathfrak{p}}(m,n)$ as the vector of pixels at location $(m+r,n+s)$ and of the vector $Y$=$\boldsymbol{\mathfrak{q}}(m,n)$ as the vector of filters at location $(m,n)$, yet both $\mathbf{X}$ and $\mathbf{Y}$ can be a mixture of pixels and filters. Indeed one can first consider a second hidden layer obtained from the tensor product of the pixel vector with itself, decompose it in $J=2$, $J=1$, $J=0$ representations and then apply filters to each of these components. The results can be fed once again into other tensor products and new filters can be applied (see fig.\ref{schemoide}).
\newpage      
\section{A precise algorithm to convert the symmetric gauge into the solvable one.}
\label{sashalgorithm}
As I discussed in section \ref{sbrodolando}, both for the explicit construction of simple $r=2$ CaHNNs \cite{r2paperone},
and for devising C-TS CaHNNs according with the theory presented in the present paper, it is quite important to be able to go back and forth from the symmetric to the solvable gauge. Indeed we need to implement on the solvable coordinates,  whereto data are linearly injected, the non linear effect of isometry transformations chosen inside the compact subgroup, that, instead, are  better dealt with in the symmetric Cartan gauge. Fortunately, apart from the Cholesky Crout algorithm, which numerically works very well, yet is of difficult implementation at the formal level, due to the repeated square roots involved in its stages, there exists another fully algebraic algorithm, that is poorly known in the literature and was found and published more than twenty years by A. Sorin and me. In the next subsection \ref{zurlina} I briefly recall its definition. 
\par 
In the Mathematica code \textbf{CVPlatformxx.nb} two specialized routines have been introduced:
\begin{description}
    \item[\textbf{symgenb[Y]}] This routine constructs a symmetric coset representative for $ \mathrm{SO(2,2+p)/SO(2)\times SO(p)}$ parameterized by a $(2+p)\times 2$ matrix $\mathbf{Y}$\footnote{In the new paper \cite{vocabolario} that will appear very  soon since it is presently in the final stage of its preparation, the general construction of a symmetric coset representative is considered from the point of view of its specific form in the case of rank 2 cosets and special algorithms not involving eigenvalue determinations are presented, mentioning the parallel insertion into the Mathematica Platform \textbf{CVPlatform.nb} of corresponding new routines.}
    \item[\textbf{varpi[SY]}] This routine, receiving as an input a symmetric coset representative $\mathbf{SY}=\mathbb{L}_K$ constructs its upper triangular equivalent according with the algorithm explained in subsection \ref{zurlina}
  \end{description}
\subsection{Algebraic transformation from the symmetric to the solvable gauge}
\label{zurlina}
Let us consider any one of the classical symmetric spaces $\mathrm{U/H}$ and in particular the tower of CV manifolds eq.(\ref{totcaseA}) with which we are concerned in this paper. 
Consider next the two options for a coset representative both in the triangular basis\footnote{In the new paper \cite{vocabolario}
the problem of the two way transformations between the Cartan and solvable gauges is treated in detail presenting closed form expressions for both transformations. As it is stressed in \cite{vocabolario} in the Mathematica Platform \textbf{CVPlatform.nb}, besides the routine \textbf{varpi[SY]} an inverse routine \textbf{Ivarpi[Sol]} is being added that performs the inverse algorithm. }:
\begin{description}
  \item[\textbf{Symmetric Gauge})] In the symmetric gauge, or Cartan parameterization, the coset representative $\mathbb{L}_K(\Phi)$ depending on whatever set of convenient parameters $\Phi$ is an element of the group $\mathrm{U}$, namely satisfies the condition:    
      \begin{equation}\label{carnevalevenezia}
        \mathbb{L}_K^T(\Phi)\, \eta_t \,  \mathbb{L}_K(\Phi) \, = \, \eta_t
      \end{equation}
     where $\eta_t$ is the invariant $\mathrm{SO(r,r+p)}$ metric of the triangular basis (as, for instance in eq.(\ref{et25}) and it is also symmetric as a matrix:
      \begin{equation}\label{carnevaleviareggio}
        \mathbb{L}_K^T(\Phi)\, = \, \mathbb{L}_K(\Phi) 
      \end{equation}
      Typically $\mathbb{L}_K(\Phi)$ can be obtained as the matrix exponential of elements of the $\mathbb{\mathbb{K}}$ orthogonal subspace in the Cartan decomposition:
     \begin{equation}\label{carnevaleriomaggiore}
        \mathbb{U}\, = \, \mathbb{K} \oplus \mathbb{H} 
      \end{equation}
  \item[\textbf{Solvable Gauge})] In the solvable gauge the coset representative $\mathbb{L}(\boldsymbol{W})$
      depending on whatever set of convenient parameters $\boldsymbol{W}$ (the solvable coordinates) is also a group element, namely satisfies the condition:
      \begin{equation}\label{carnevalevenezia2}
        \mathbb{L}_{\mathbf{s}}^T(\boldsymbol{W})\, \eta_t \,  \mathbb{L}_{\mathbf{s}}(\boldsymbol{W}) \, = \, \eta_t
      \end{equation}
      yet, instead of being symmetric, it is upper triangular, namely it satisfies the condition:
     \begin{equation}\label{carnevaleviareggio}
        \mathbb{L}(\boldsymbol{W})\, = \, \mathbb{L}_{\mathbf{s}|>}(\boldsymbol{W}) 
      \end{equation} 
\end{description}
The very useful and highly non trivial point is that, independently from the parameterization of $\mathbb{L}_K(\Phi)$ in terms of its own parameters $\Phi$ and of $\mathbb{L}_\mathbf{s}(\boldsymbol{W})$
in terms of its own solvable coordinates $\boldsymbol{W}$, there exist a finite algebraic algorithm that expresses   $\mathbb{L}_\mathbf{s}$ in terms of the matrix elements of $\mathbb{L}_K$ in such a way that the obtained upper triangular $\mathbb{L}_\mathbf{s}$ is in the same lateral class as $\mathbb{L}_K$, that is the following relation holds true:
\begin{equation}\label{cribbio}
     \mathbb{L}_{\mathbf{s}}\left[\mathbb{L}_K\right] \, \mathcal{Q}[\mathbb{L}_K] \, = \, \mathbb{L}_K \quad ; \quad \mathcal{Q}[\mathbb{L}_K] \, \in \, \underbrace{\mathrm{H}}_{\text{max. comp. subgroup}} \,\subset \,\mathrm{U}
 \end{equation} 
The new upper triangular coset representative fulfilling eq.(\ref{cribbio}):
\begin{equation}\label{graffo}
    \mathbb{L}_{\mathbf{s}}[\mathbb{L}_K] \, = \, \left(\begin{array}{ccccc}
                                  \mathbb{L}^{s}_{1,1}(\mathbb{L}_K) & \mathbb{L}^{s}_{1,2}(\mathbb{L}_K) & \cdots &\mathbb{L}^{s}_{1,n-1}(\mathbb{L}_K)  & \mathbb{L}^{s}_{1,n}(\mathbb{L}_K) \\
                                  0& \mathbb{L}^{s}_{2,2}(\mathbb{L}_K)& \cdots & \mathbb{L}^{s}_{2,n-1}(\mathbb{L}_K)  & \mathbb{L}^{s}_{2,n}(\mathbb{L}_K)  \\
                                  0 & 0 & \mathbb{L}^{s}_{3,3}(\mathbb{L}_K) & \cdots & \mathbb{L}^{s}_{3,n}(\mathbb{L}_K)  \\
                                  \vdots & \ldots & 0 &\cdots & \vdots \\
                                  0 & 0& \cdots & 0 & \mathbb{L}^{s}_{n,n}(\mathbb{L}_K)
                                \end{array}
     \right)
 \end{equation}
depends \textbf{only algebraically} on the matrix entries of $\mathbb{L}_K$. It should be stressed that in the existing mathematical and physical literature, this  transition from the
symmetric to the solvable gauge, which is very important both for the  construction of simple and convolutional TS neural networks is mostly unknown.
\par
The universal and very elegant solution of such a problem was found, as we already mentioned, from a different perspective,
by the two of us about 20 years ago in \cite{FreSorin2006}. It was presented in \cite{barlucco1,barlucco3,nostrasaga3,nostrasaga4,nostrog22}
and it is reviewed in the book \cite{advancio} at page 302. We must also emphasize that with respect to the original  version
\cite{FreSorin2006}, that is absolutely correct, in the later paper \cite{barlucco1} and, as a consequence, also in the book \cite{advancio} a typographical error was introduced that is the following one. The $\mathcal{Y}$ matrix appearing in the formulae reported below is 
\begin{equation}\label{erroro}
  \mathcal{Y} \, = \, \mathbb{L}_K^{-2}
\end{equation}
and not just $\mathcal{Y} \, = \, \mathbb{L}_K$ as in \cite{barlucco1} and \cite{advancio}.
\par
Utilizing the correct definition (\ref{erroro}) and defining the  the following determinants:
\begin{equation}\label{DktN}
    \mathfrak{D}_{i}(\mathcal{Y}) \, := \, \mbox{Det} \, \left ( \begin{array}{ccc}
    \mathcal{Y}_{1,1}  & \dots & \mathcal{Y}_{1,i} \\
    \vdots & \vdots & \vdots \\
    \mathcal{Y}_{i,1}  & \dots & \mathcal{Y}_{i,i}
    \end{array}\right)  \, , \quad
    \mathfrak{D}_{0}(\mathcal{Y}):=1 \,
    \end{equation}
the matrix elements of the inverse of the upper triangular coset representative satisfying both equations
(\ref{graffo}) and (\ref{cribbio}) are given by the following expressions:
\begin{eqnarray}
\left(\mathbb{L}_{\mathbf{s}}(\mathcal{Y})^{-1}\right)_{ij}
 &\equiv&\frac{1}{\sqrt{\mathfrak{D}_i(\mathcal{Y})\mathfrak{D}_{i-1}(\mathcal{Y})}}
 \mathrm{Det}\left(\begin{array}{cccc} \mathcal{Y}_{1,1} &\dots
&\mathcal{Y}_{1,i-1} &
 \mathcal{Y}  _{1,j}\\
\vdots&\vdots&\vdots&\vdots\\
\mathcal{Y}_{i,1} &\dots &
\mathcal{Y}_{i,i-1} &  \mathcal{Y}  _{i,j}\\
\end{array}\right)\nonumber\\
\label{solutioncosetrepr}
\end{eqnarray}
The final result (\ref{graffo}) is obtained inverting the matrix
$\mathbb{L}_{\mathbf{s}}(\mathcal{Y})^{-1}$ constructed as in eq.(\ref{solutioncosetrepr}) and then replacing the correct value (\ref{erroro}) for the object $\mathcal{Y}$.
\par
Let us name $\varpi$ the algorithm that, starting from the symmetric coset representative $\mathbb{L}_K$, constructs the solvable gauge coset representative $\mathbb{L}_{\mathit{s}}(\mathbb{L}_K)$:
\begin{equation}\label{varpidefin}
  \varpi\quad : \quad \mathbb{L}_K \longrightarrow \mathbb{L}_{\mathit{s}}[\mathbb{L}_K]
\end{equation}
\par
Now that the inverse map $\varpi^{-1}$ has been found \cite{vocabolario}, which allows the explicit construction of the non linear representation of the compact subgroup $\mathrm{H}$ group on the solvable Lie group, the next step is an in depth analysis of the convolutional C-TS networks equivariance in presence of additional non linearities from $\mathrm{H}$.


\newpage 
\begin{thebibliography}{10}

\bibitem{pgtstheory}
U.~{B}ruzzo, P.~G. {F}r\'e, and M.~Trigiante, ``The {P}aint {G}roup {T}its
  {S}atake {T}heory of {H}yperbolic {S}ymmetric {S}paces: the distance
  function, paint invariants and discrete subgroups,'' {\em Fortschritte der
  Physik}, vol.~74, issue 10, p.~e70159, 2026.
\newblock arxiv:\href{https://arxiv.org/abs/2503.07626}{2503.07626} ;
  \url{https://doi.org/10.1002/prop.70159}.

\bibitem{geotermico}
P.~G. Fr\'e, A.~S. Sorin, and M.~Trigiante, ``{T}hermodynamics {\`a} la
  {S}ouriau on {K}\"ahler {N}on {C}ompact {S}ymmetric {S}paces for {C}artan
  {N}eural {N}etworks,'' {\em Entropy}, vol.~28, pp.~365--468, 2026.
\newblock \url{https://doi.org/10.3390/e28040365}, preprint on ArXiv
  \url{https://arxiv.org/abs/2512.16772}.

\bibitem{secondtemperature}
P.~Fr\'e, A.~S. Sorin, and M.~Trigiante, ``The macroscopic {K}aehler metric of
  {G}eometric {T}hermodynamics versus the microscopic one on the {E}vent
  {M}anifold: {E}xact {P}artition {F}unctions on {CV} manifolds. {E}xtended
  {S}ouriau temperatures and spontaneous magnetizations,'' {\em Fortschritte
  der Physik}, vol.~74, issue 10, p.~e70160, 2026.
\newblock \url{https://arxiv.org/abs/2606.09438} ;
  \url{https://doi.org/10.1002/prop.70160}.

\bibitem{terzatemperatura}
P.~Fr\'e, A.~S. Sorin, and M.~Trigiante, ``{G}eneral {P}roperties of the
  {T}hermo-{M}etric for cv event manifolds and the magnetization combinatorial
  scheme,'' {\em International Journal of Modern Physics A, to appear}, 2026.
\newblock \url{https://arxiv.org/abs/2607.24342v1}.

\bibitem{homononsymmetric}
P.~Fr\'e, M.~Trigiante, and A.~Van~Proeyen, ``{H}omogeneous {N}on {S}ymmetric
  {S}pecial {K}\"ahler {G}eometries as {B}roken {I}sometry {M}etrics on
  {S}ymmetric {CV} {K}\"ahler manifolds: a new tool for $r=2$ {C}a{HNN}s,''
  {\em ArXiv}, 2026.
\newblock \url{https://arxiv.org/abs/2609.23395}.

\bibitem{preciso}
P.~Fr\'e, ``{A} {P}recis on the {D}efinition and {T}heory of
  {C}artan-{H}adamard {N}eural {N}etworks,'' {\em ArXiv}, 2026.
\newblock to appear soon.

\bibitem{TSnaviga}
P.~G. {F}r\'e, F.~{M}ilanesio, M.~{S}antoro, and G.~{S}anguinetti,
  ``{N}avigation through {N}on {C}ompact {S}ymmetric {S}paces: a mathematical
  perspective on {C}artan {N}eural {N}etworks,'' {\em Journal of Geometry and
  Physics}, vol.~224, p.~105804, 2026.
\newblock On ArXiv \url{https://arxiv.org/abs/2507.16871}.

\bibitem{naviga}
P.~G. {F}r\'e, F.~{M}ilanesio, M.~{S}antoro, and G.~{S}anguinetti, ``{C}artan
  {N}etworks: {G}roup theoretical {H}yperbolic {D}eep {L}earning,'' {\em
  ArXiv}, 2025.
\newblock arxiv:\href{https://arxiv.org/abs/2505.24353v1}{2505.24353v1}.

\bibitem{francesi1}
M.~{N}ickel and D.~{K}iela, ``{P}oincar\'e {E}mbeddings for {L}earning
  {H}ierarchical {R}epresentations,'' in {\em Advances in {Neural}
  {Information} {Processing} {Systems}} (I.~Guyon, U.~V. Luxburg, S.~Bengio,
  H.~Wallach, R.~Fergus, S.~Vishwanathan, and R.~Garnett, eds.), vol.~30,
  Curran Associates, Inc., 2017.
\newblock
  \url{https://papers.nips.cc/paper_files/paper/2017/hash/59dfa2df42d9e3d41f5b02bfc32229dd-Abstract.html}.

\bibitem{francesi2}
M.~Nickel and D.~Kiela, ``Learning continuous hierarchies in the {L}orentz
  model of hyperbolic geometry,'' in {\em Proceedings of the 35th International
  Conference on Machine Learning} (J.~Dy and A.~Krause, eds.), vol.~80,
  pp.~3779--3788, PMLR, 2018.
\newblock \url{https://proceedings.mlr.press/v80/nickel18a.html}.

\bibitem{r2paperone}
P.~Fr\'e, R.~Noris, M.~Oyarzo, A.~Sorin, and M.~Trigiante, ``{E}xplicit
  {C}onstruction of {C}artan {H}adamard {N}eural {N}etworks with layers in the
  {C}alabi-{V}esentini {T}its-{S}atake tower,''
\newblock paper in preparation.

\bibitem{tassellandum}
P.~{F}r\'e, M.~{M}ilanesio, {F}.~{O}yarzo, M.~{S}antoro, and M.~{T}rigiante,
  ``{T}essellation {G}roups, {H}armonic {A}nalysis on {N}on {C}ompact
  {S}ymmetric {S}paces and the {H}eat kernel in view of {C}artan
  {C}onvolutional {N}eural {N}etworks,'' {\em Forscritte der Physik}, 2025.
\newblock published: \url{https://doi.org/10.1002/prop.70099}, on ArXiv
  \url{https://arxiv.org/abs/2508.16015v1}.

\bibitem{gianno1}
E.~{J}aynes, ``{I}nformation {T}heory and {S}tatistical {M}echanics,'' {\em
  Physical Review}, vol.~106 (4), pp.~620--630, 1957.

\bibitem{gianno2}
E.~{J}aynes, ``{I}nformation {T}heory and {S}tatistical {M}echanics ii,'' {\em
  Physical Review}, vol.~108 (2), pp.~171--190, 1957.

\bibitem{lychaginlecture}
V.~Lychagin, ``{C}ontact {G}eometry, {M}easurement and {T}hermodynamics,'' in
  {\em Nonlinear PDEs, Their Geometry, and Applications. Proceedings of the
  Wisla 18 Summer School}, pp.~3--54, Springer Nature, 2019.
\newblock
  doi:\href{https://doi.org/10.1007/978-3-030-17031-8_1}{10.1007/978-3-030-17031-8\_1}.

\bibitem{ludaed}
V.~Lychagin and M.~Roop, ``Phase transitions in filtration of real gases,''
  {\em ArXiv/1903.00276}, 2019.
\newblock arxiv:\href{https://arxiv.org/abs/1903.00276}{1903.00276}.

\bibitem{ludaed2}
V.~{L}ychagin and M.~{R}oop, ``Steady filtration of {P}eng-{R}obinson gas in a
  porous medium,'' {\em ArXiv/1903.00276}, 2019.
\newblock arxiv:\href{https://arxiv.org/abs/1904.08387}{1904.08387}.

\bibitem{Lychagin_2020}
V.~Lychagin and M.~Roop, ``On higher order structures in thermodynamics,'' {\em
  Entropy}, vol.~22, p.~1147, Oct. 2020.
\newblock arxiv:\href{https://arxiv.org/abs/2009.02077}{2009.02077}.

\bibitem{Kushner_2020}
A.~Kushner, V.~Lychagin, and M.~Roop, ``Optimal thermodynamic processes for
  gases,'' {\em Entropy}, vol.~22, p.~448, Apr. 2020.
\newblock arxiv:\href{https://arxiv.org/abs/2003.01984}{2003.01984}.

\bibitem{Ruppeiner_2010}
G.~Ruppeiner, ``Thermodynamic curvature measures interactions,'' {\em American
  Journal of Physics}, vol.~78, no.~11, pp.~1170--1180, 2010.
\newblock doi:\href{https://doi.org/10.1119/1.3459936}{10.1119/1.3459936}.

\bibitem{Ruppeiner_2012}
G.~Ruppeiner, ``Thermodynamic curvature from the critical point to the triple
  point,'' {\em Physical Review E}, vol.~86, no.~2, 2012.
\newblock
  doi:\href{https://doi.org/10.1103/PhysRevE.86.021130}{10.1103/PhysRevE.86.021130}.

\bibitem{Ruppeiner_2012b}
G.~Ruppeiner, A.~Sahay, T.~Sarkar, and G.~Sengupta, ``Thermodynamic geometry,
  phase transitions, and the {W}idom line,'' {\em Physical Review E}, vol.~86,
  no.~5, 2012.
\newblock
  doi:\href{https://doi.org/10.1103/PhysRevE.86.052103}{10.1103/PhysRevE.86.052103}.

\bibitem{Ruppeiner_2013}
G.~Ruppeiner, ``Thermodynamic curvature: pure fluids to black holes,'' {\em
  Journal of Physics: Conference Series}, vol.~410, p.~012138, 2013.
\newblock
  doi:\href{https://doi.org/10.1103/PhysRevE.86.052103}{10.1103/PhysRevE.86.052103}.

\bibitem{ruppoRdiag}
G.~Ruppeiner, P.~Mausbach, and H.-O. May, ``Thermodynamic {R}-diagrams reveal
  solid-like fluid states,'' {\em Physics Letters A}, vol.~379, no.~7,
  pp.~646--649, 2015.
\newblock
  doi:\href{https://doi.org/10.1016/j.physleta.2014.12.021}{10.1016/j.physleta.2014.12.021}.

\bibitem{Ruppeiner_2020}
G.~Ruppeiner and A.~Seftas, ``Thermodynamic {C}urvature of the {B}inary van der
  {W}aals {F}luid,'' {\em Entropy}, vol.~22, no.~11, p.~1208, 2020.
\newblock doi:\href{https://doi.org/10.3390/e22111208}{10.3390/e22111208}.

\bibitem{souriaub1}
J.~Souriau, {\em {S}tructure des {S}ystèmes {D}ynamiques}.
\newblock Dunod: Paris, France, 1969.

\bibitem{souriaub2}
J.~Souriau, ``{M}écanique statistique, groupes de {L}ie et cosmologie,'' in
  {\em Colloque International du CNRS Géométrie Symplectique et Physique
  Mathématique}, 1974.
\newblock Souriau, J.M., Ed.; CNRS: Marseille, France.

\bibitem{barbarpapad4}
F.~Barbaresco, {\em {J}ean-{M}arie {S}ouriau’s {S}ymplectic {M}odel of
  {S}tatistical {P}hysics: {P}apers on {L}ie {G}roups {T}hermodynamics - {Q}uod
  {E}rat {D}emonstrandum.}, vol.~361.
\newblock Springer Proceedings in Mathematics \& Statistics, 2021.
\newblock In: Barbaresco, F., Nielsen, F. (eds) Geometric Structures of
  Statistical Physics, Information Geometry, and Learning. SPIGL 2020.
  \url{https://doi.org/10.1007/978-3-030-77957-3_2}.

\bibitem{marlentropia}
C.~M. {M}arle, ``{F}rom {T}ools in {S}ymplectic and {P}oisson {G}eometry to
  {S}ouriau’s {T}heories of {S}tatistical {M}echanics and {T}hermodynamics,''
  {\em Entropy}, vol.~18, no.~10, p.~370, 2016.
\newblock \url{https://www.mdpi.com/1099-4300/18/10/370}.

\bibitem{caldobarbaresco}
F.~{B}arbaresco, ``{G}eometric {T}heory of {H}eat from {S}ouriau {L}ie {G}roups
  {T}hermodynamics and {K}oszul {H}essian {G}eometry: Applications in
  {I}nformation {G}eometry for {E}xponential {F}amilies,'' {\em Entropy},
  vol.~18, no.~11, 2016.
\newblock \url{https://www.mdpi.com/1099-4300/18/11/386}.

\bibitem{barbaresco2}
F.~Barbaresco, ``Lie {G}roup {M}achine {L}earning and {G}ibbs {D}ensity on
  {P}oincar{\'e} {U}nit {D}isk from {S}ouriau {L}ie {G}roup {T}hermodynamics
  and {SU(1,1)} {C}oadjoint {O}rbits,'' in {\em Geometric Science of
  Information} (F.~Nielsen and F.~Barbaresco, eds.), (Cham), pp.~157--170,
  Springer International Publishing, 2019.
\newblock \url{https://dl.acm.org/doi/10.1007/978-3-030-26980-7_17}.

\bibitem{barbaresco3}
F.~Barbaresco, ``{G}aussian {D}istributions on the {S}pace of {S}ymmetric
  {P}ositive {D}efinite {M}atrices from {S}ouriau's {G}ibbs {S}tate for
  {S}iegel {D}omains by {C}oadjoint {O}rbit and {M}oment {M}ap,'' in {\em
  Geometric Science of Information} (F.~Nielsen and F.~Barbaresco, eds.),
  pp.~245--255, Springer International Publishing, 2021.
\newblock \url{https://doi.org/10.1007/978-3-030-80209-7_28}.

\bibitem{marlegibbs}
C.-M. {M}arle, ``{O}n {G}ibbs states of mechanical systems with symmetries,''
  {\em ArXiv}, 2021.
\newblock \url{https://arxiv.org/abs/2012.00582}.

\bibitem{barbarpapad1}
F.~Barbaresco, ``{J}ean-{M}arie {S}ouriau’s {S}ymplectic {F}oliation {M}odel
  of {S}adi {C}arnot’s {T}hermodynamics,'' {\em Entropy}, vol.~27, p.~509,
  2025.
\newblock \url{https://doi.org/10.3390/e27050509}, PDF:
  \url{https://www.mdpi.com/1099-4300/27/5/509/pdf?version=1747042071}.

\bibitem{barbarpapad2}
F.~Barbaresco, ``{D}ebreu’s 3-{W}ebs and {A}ffinely {F}lat {B}i-{L}agrangian
  {M}anifolds {L}inks with {T}ransverse {S}ymplectic {F}oliation of
  {S}ouriau’s {D}issipative {L}ie {G}roup {T}hermodynamics,'' in {\em Lecture
  Notes in Computer Science, vol 16034. Springer, Cham.}, 2026.
\newblock In: Nielsen, F., Barbaresco, F. (eds) Geometric Science of
  Information. GSI 2025. \url{https://doi.org/10.1007/978-3-032-03921-7_32}.

\bibitem{barbarpapad3}
F.~Barbaresco, ``{S}ymplectic {F}oliation {T}ransverse {S}tructure and
  {L}ibermann {F}oliation of {H}eat {T}heory and {I}nformation {G}eometry,'' in
  {\em Lecture Notes in Computer Science 14072}, p.~152–164, 2023.
\newblock In Geometric Science of Information GSI’23, Proceedings of the 6th
  International Conference, St. Malo, France, 30 August–1 September 2023;
  Nielsen, F., Barbaresco, F., Eds.; Springer: Berlin, Germany.

\bibitem{nebbo}
K.-H. NEEB, ``{A} classification of coadjoint orbits carrying {G}ibbs
  ensembles,'' {\em ArXiv}, 2026.
\newblock \url{https://arxiv.org/pdf/2601.04934}.

\bibitem{bronsteinwishfirst}
J.~Masci, D.~Boscaini, M.~M. Bronstein, and P.~Vandergheynst, ``{G}eodesic
  {C}onvolutional {N}eural {N}etworks on {R}iemannian {M}anifolds,'' in {\em
  2015 IEEE International Conference on Computer Vision Workshop (ICCVW)},
  pp.~832--840, 2015.

\bibitem{CNNinvent}
Y.~LeCun, B.~Boser, J.~S. Denker, D.~Henderson, R.~E. Howard, W.~Hubbard, and
  L.~D. Jackel, ``{B}ackpropagation applied to handwritten zip code
  recognition,'' {\em Neural Computation}, vol.~1, p.~541–551, 1989.

\bibitem{cohen2016group}
T.~S. Cohen and M.~Welling, ``Group equivariant convolutional networks,'' {\em
  arXiv}, 2016.
\newblock \url{https://arxiv.org/abs/1602.07576}.

\bibitem{cohen2020generalthe}
T.~Cohen, M.~Geiger, and M.~Weiler, ``A {G}eneral {T}heory of {E}quivariant
  {CNN}s on {H}omogeneous {S}paces,'' {\em arXiv}, 2020.
\newblock \url{https://arxiv.org/abs/1811.02017}.

\bibitem{Aronsson2022}
J.~Aronsson, ``{H}omogeneous vector bundles and {G}-equivariant convolutional
  neural networks,'' {\em Sampling Theory, Signal Processing, and Data
  Analysis}, vol.~20, July 2022.
\newblock \url{http://dx.doi.org/10.1007/s43670-022-00029-3}.

\bibitem{kondor2018genera}
R.~Kondor and S.~Trivedi, ``{O}n the {G}eneralization of {E}quivariance and
  {C}onvolution in {N}eural {N}etworks to the {A}ction of {C}ompact {G}roups,''
  {\em arXiv}, 2018.
\newblock \url{https://arxiv.org/abs/1802.03690}.

\bibitem{kondor2018clebsch}
R.~Kondor, Z.~Lin, and S.~Trivedi, ``{C}lebsch-{G}ordan {N}ets: a {F}ully
  {F}ourier {S}pace {S}pherical {C}onvolutional {N}eural {N}etwork,'' {\em
  arXiv}, 2018.
\newblock \url{https://arxiv.org/abs/1806.09231}.

\bibitem{learningso3equivariant}
C.~Esteves, C.~Allen-Blanchette, A.~Makadia, and K.~Daniilidis, ``{L}earning
  {SO(3)} {E}quivariant {R}epresentations with {S}pherical {CNN}s,'' {\em
  arXiv}, 2018.
\newblock \url{https://arxiv.org/abs/1711.06721}.

\bibitem{fre2023book}
P.~G. {F}r{\'e}, {\em {D}iscrete, {F}inite and {L}ie {G}roups}.
\newblock Berlin, Boston: De Gruyter, 2023.
\newblock
  doi:\href{https://doi.org/10.1515/9783111201535}{10.1515/9783111201535}.

\bibitem{mcculloch_logical_1943}
W.~S. McCulloch and W.~Pitts, ``A logical calculus of the ideas immanent in
  nervous activity,'' {\em Bull. Math. Biophys.}, vol.~5, no.~4, pp.~115--133,
  1943.

\bibitem{cimicerosa}
F.~{R}osenblatt, ``The perceptron: A probabilistic model for information
  storage and organization in the brain,'' {\em Psychological Review},
  vol.~v65, No. 6, pp.~386--408, 1958.
\newblock Cornell Aeronautical Laboratory.

\bibitem{castdauriafre}
L.~Castellani, R.~D'Auria, and P.~G. Fr\'e, {\em Supergravity and superstrings:
  A Geometric perspective. Vol. 1,2,3.}
\newblock World Scientific, Singapore, 1991.
\newblock doi:\href{https://doi.org/10.1142/0224}{10.1142/0224}.

\bibitem{gualto}
L.~Gualtieri, {\em Harmonic analysis and superconformal gauge theories in three
  dimensions from the AdS/CFT correspondence}.
\newblock PhD thesis, Department of Physics, University of Torino.
\newblock Ph. D. thesis e-Print ArXiv: hep-th 0002116.

\bibitem{noipainted}
P.~Fr{\'e}, F.~Gargiulo, and K.~Rulik, ``Cosmic billiards with painted walls in
  non-maximal supergravities: a worked out example,'' {\em Nuclear Physics B},
  vol.~737, no.~1, pp.~1--48, 2006.
\newblock doi:10.1016/j.nuclphysb.2005.10.023 [hep-th/0507256].

\bibitem{titsusataku}
P.~Fre, F.~Gargiulo, J.~Rosseel, K.~Rulik, M.~Trigiante, and A.~Van~Proeyen,
  ``{Tits-Satake projections of homogeneous special geometries},'' {\em Class.
  Quant. Grav.}, vol.~24, pp.~27--78, 2007.

\bibitem{advancio}
P.~G. Fr{\'e}, {\em {Advances in Geometry and Lie Algebras from Supergravity}}.
\newblock Theoretical and Mathematical Physics book series, Springer, 2018.
\newblock
  doi:\href{https://doi.org/10.1103/PhysRevLett.131.176603}{10.1103/PhysRevLett.131.176603}.

\bibitem{daniwitten}
J.~{G}areth, D.~{W}itten, T.~{H}astie, and R.~{T}ibshirani, {\em {A}n
  {I}ntroduction to {S}tatistical {L}earning}.
\newblock Springer, 2021.

\bibitem{barlucco1}
P.~G. Fr\'e and A.~Sorin, ``The integration algorithm for nilpotent orbits of
  $g/h^\star$ lax systems: for extremal black holes.'' 2009.

\bibitem{barlucco3}
P.~G. Fr\'e and A.~Sorin, ``Supergravity black holes and billiards and
  liouville integrable structure of dual borel algebras,'' {\em JHEP 03},
  p.~066, 2010.

\bibitem{nostrasaga3}
W.~Chemissany, P.~Fr\'e, and A.~Sorin, ``The integration algorithm of lax
  equation for both generic lax matrices and generic initial conditions,'' {\em
  Nucl. Phys.}, vol.~B 833, p.~220, 2010.

\bibitem{nostrasaga4}
W.~Chemissany, P.~Fre, J.~Rosseel, A.~Sorin, M.~Trigiante, and T.~Van~Riet,
  ``Black holes in supergravity and integrability,'' {\em JHEP}, vol.~1009,
  p.~080, 2010.

\bibitem{nostrog22}
P.~Fr\`e, A.~Sorin, and M.~Trigiante, ``Integrability of supergravity black
  holes and new tensor classifiers of regular and nilpotent orbits,'' {\em
  JHEP}, vol.~1204, p.~015, 2012.
\bibitem{vocabolario}

P.~Fr\`e, A.~Sorin, ``The Mathematical Skeleton of $r=2$ CaHNNs. From the symmetric to the solvable gauge and back, plus solvable Lie algebra homomorphic maps. All algebraic without eigensolvers'' {\em
  ArXiv}, paper in preparation to appear very soon.
\end{thebibliography}
\end{document}